%% file: sqrt-qn-draft1.tex
\documentclass[11pt]{article}

\input{preamble.tex}
\usepackage{fullpage}

\begin{document}
\title{Decomposition tableaux and square root queer crystals revisited}
\author{
Eric Marberg \\
Department of Mathematics \\
Hong Kong University of Science and Technology \\
{\tt eric.marberg@gmail.com}
}

\date{}

\maketitle

\begin{abstract}
We continue our study of square root crystals, focusing on the categories associated to queer Lie superalgebras. Square root queer crystals have been investigated previously, but only in the regular setting. We introduce a more general abstract definition and identify a corresponding tensor product,
notions of upper and lower regularity, and squaring functors that recover ordinary queer crystals. Our tensor product is new even in the classical case, but reduces to the standard definition for regular objects. We then resolve some conjectures about the most interesting examples of square root queer crystals, provided by families of set-valued decomposition tableaux of a fixed shape. Specifically, we prove that these crystals are connected and have K-theoretic Schur P-functions as characters. We then show that the crystals form a directed system whose limit gives a square root version of a construction of Salisbury and Scrimshaw. The character of the direct limit has a simple product expression that is the natural K-theoretic analogue of the character formula for the classical limit crystal.
\end{abstract}

\tableofcontents

\section{Introduction}

Prior joint work with Tong \cite{MT} introduced two crystal structures
on \defn{set-valued decomposition tableaux}. The second of these, which was closely based on 
an earlier construction of Yu \cite{Yu} for unshifted tableaux, led us to define
the notions of \defn{square root crystals} for $\gl_n$ and for the queer
Lie superalgebra $\q_n$. Several of our conjectures concerning square root $\gl_n$-crystals
were proved in \cite{MTY}. Further results on square root $\gl_n$-crystals appear in the recent paper \cite{MS}.

 This article returns to the queer case.
We prove some remaining conjectures from \cite{MT} about the connectedness, highest weights, and characters of our set-valued decomposition tableau crystals. We also study a direct
limit of these objects, generalizing
a construction in \cite{SalScr}. 
The last result requires us to develop a more general theory of square root $\q_n$-crystals than was considered in \cite{MT}.

\subsection{Set-valued decomposition tableaux}

Fix an integer $n\geq 2$ and let $[n]=\{1,2,\ldots,n\}$.
 Grantcharov, Jung, Kang, Kashiwara, and Kim
\cite{GJKKK,GJKKK15} defined crystal bases for representations of the quantum
group $U_q(\q_n)$.
The \defn{$\q_n$-crystals} corresponding to these bases 
are certain directed graphs with
$\ZZ^n$-weighted vertices and edges labeled by the index set
$I=\bigl\{\bar 1,1,2,\ldots,n-1\bigr\}.$
The edges of these graphs may be encoded as crystal operators $e_i$ and $f_i$, where $e_i c=b$
and $f_i b=c$ whenever $b\xrightarrow{i}c$ is an edge.
For example,
the \defn{standard $\q_n$-crystal} $\BB_n$
 corresponding to the vector representation of $U_q(\q_n)$ \cite[Ex.~1.7]{GJKKK} is 
\[
    \begin{tikzpicture}[xscale=1.8, yscale=1,>=latex,baseline=(z.base)]
    \node at (0,0.0) (z) {};
      \node at (0,0) (T0) {${1}$};
      \node at (1,0) (T1) {${2}$};
      \node at (2,0) (T2) {${3}$};
      \node at (3,0) (T3) {${\cdots}$};
      \node at (4,0) (T4) {${n}$};
      \draw[->,thick]  (T0.20) -- (T1.160) node[midway,above,scale=0.75] {$ 1$};
      \draw[->,darkred,thick]  (T0.340) -- (T1.200) node[midway,below,scale=0.75] {$\overline1$};
      \draw[->,thick]  (T1) -- (T2) node[midway,above,scale=0.75] {$ 2$};
      \draw[->,thick]  (T2) -- (T3) node[midway,above,scale=0.75] {$ 3$};
      \draw[->,thick]  (T3) -- (T4) node[midway,above,scale=0.75] {$ {n-1}$};
     \end{tikzpicture}.
     \]    
     
There is a tensor product for $\q_n$-crystals, and the connected components
of the tensor powers of $\BB_n$ have a nice classification
\cite{GJKKK}. The isomorphism classes of these components are indexed by
\defn{strict partitions} $\lambda=(\lambda_1>\lambda_2>\dots>\lambda_k>0)$
with length $\ell(\lambda):=k\leq n$. 
Each connected component of $\BB_n^{\otimes m}$
is determined up to isomorphism by its 
 unique
\defn{highest weight element} (see Definition~\ref{hw-def}). The weight of this element is a strict partition $\lambda$ with $\ell(\lambda)\leq n$ and the character of the component is the
\defn{Schur $P$-polynomial} $P_\lambda(x_1,x_2,\ldots,x_n)$.

A model for the $\q_n$-crystal with highest weight $\lambda$ is given in \cite{GJKKK} by the set
$\DTab_n(\lambda)$ of \defn{decomposition tableaux} of shape $\lambda$
with entries in $[n]$. 
Such tableaux are fillings of the   diagram
\[
\SD_\lambda = \bigl\{ (i,i+j-1) \in \PP\times \PP : i\leq \ell(\lambda)\text{ and }1\leq j \leq \lambda_i\bigr\}
\]
 in which the $i$th row $\rho_i$ is a \defn{hook
word}, meaning a positive integer sequence $a_1\geq\cdots\geq a_k<a_{k+1}<\cdots<a_m$
for some $k\in[m]$. It is also required that $\rho_i$ be a hook subword of maximal
length in $\rho_{i+1}\rho_i$ whenever $1\leq i<\ell(\lambda)$. Alternatively, one can define decomposition tableaux by the avoidance of certain patterns of entries in consecutive rows; see Section~\ref{dtab-sect}.

Let $\SetDTab_n(\lambda)$ be the set of fillings of $\SD_\lambda$
by nonempty subsets of $[n]$ whose \defn{distributions} all belong to
$\DTab_n(\lambda)$. A distribution is obtained by replacing each set by
one of its elements. For example, if $n\geq 5$ and $\lambda=(3,2)$
then
 \[
 \ytableausetup{boxsize = 0.75cm}
\begin{ytableau}
\none & 1 & 3 \\
5 & 3 & 4  
\end{ytableau}
\quand
\begin{ytableau}
\none & 2 & 3 \\
4 & 3 & 2  
\end{ytableau}
 \]
 are 2 of the 12 distributions of 
 \[
 \begin{ytableau}
\none & 12 & 3 \\
45 & 3 & 234  
\end{ytableau} \in \SetDTab_n(\lambda).
\]
We draw these and other tableaux in French notation, so that row indices increase  bottom-to-top.

In this work we study \defn{square root $\q_n$-crystals} (henceforth abbreviated as \defn{$\sqqn$-crystals}), which are a certain ``$K$-theoretic'' generalization of $\q_n$-crystals. These objects are again directed graphs with edges labeled by $I$ but with slightly different axioms.
In fact, both $\q_n$- and $\sqqn$-crystals can be viewed as instances of a single definition depending on a parameter $N \in \{1,2\}$. Section~\ref{sect2} presents the relevant definitions in detail.

The standard object $\SS_n$ for our category of $\sqqn$-crystals has
as its elements the nonempty subsets of $ [n]$. Each edge
$i\xrightarrow{i}i+1$ of $\BB_n$ gives rise to the paths in $\SS_n$ of the form
\[
 S\sqcup\{i\}\xrightarrow{i}S\sqcup\{i,i+1\}
 \xrightarrow{i}S\sqcup\{i+1\}
 \qquad\text{for }S\subseteq[n]\setminus\{i,i+1\},
\]
and the $\bar 1$-edges are copies of the $1$-edges. Thus one recovers
$\BB_n$  from $\SS_n$ by squaring the crystal operators and restricting to elements that are singletons.

More generally, after identifying a tableau with the tensor product of its
entries read in the reverse row reading order (from right to left starting with the bottom row), we have
\[
 \DTab_n(\lambda)\subseteq\BB_n^{\otimes|\lambda|}
 \qquand
 \SetDTab_n(\lambda)\subseteq\SS_n^{\otimes|\lambda|}
 \qquad\text{where }\textstyle |\lambda|=\sum_{1\leq i \leq \ell(\lambda)} \lambda_i.
\]
The first inclusion is how the $\q_n$-crystal structure on $ \DTab_n(\lambda)$ is defined in \cite{GJKKK}.
Following \cite{MT}, we use the second inclusion to define a $\sqqn$-crystal on $\SetDTab_n(\lambda)$.

The $\sqqn$-crystals $\SetDTab_n(\lambda)$ were previously studied in \cite{MT} but some basic questions about their properties were unresolved.
Our main results 
here give answers to several of these questions. For example, we prove
 \cite[Conjs.~4.21 and 4.24]{MT} as the following theorem:

\begin{theorem*}[{See Theorem~\ref{connected-thm}}]
The $\sqqn$-crystal $\SetDTab_n(\lambda)$ is connected and has a
unique highest weight element, which is the highest weight element
$\Thighest_\lambda$ of $\DTab_n(\lambda)$.
\end{theorem*}

One obtains $\Thighest_\lambda$ by left-justifying the rows of the
shifted diagram, writing in each box the number of boxes weakly above
it in the same column, and then shifting the rows back to their original
positions. For example, when $\lambda=(6,4,2,1)$ this gives 
\[
\ytab{
1 \\
 2 & 1 \\ 
 3 & 2 & 1 & 1 \\
4 & 3 & 2 & 2 & 1 & 1
}
\qquad\leadsto\qquad
\Thighest_{\lambda} = \ytab{
\none & \none & \none & 1 \\
\none & \none & 2 & 1 \\ 
\none & 3 & 2 & 1 & 1 \\
4 & 3 & 2 & 2 & 1 & 1
}
.\]

We prove the preceding result largely by following the methods in \cite{GHPS}, extended to set-valued words.
The key step is to
extend one direction of a criterion of Gillespie, Hawkes,
Poh, and Schilling \cite[Prop.~2.9]{GHPS} for the vanishing of certain auxiliary crystal raising operators $e_{\bar i}$ (see Proposition~\ref{main-prop}).
Since square root crystal graphs can have directed cycles, it takes some
work to show that each component of $\SetDTab_n(\lambda)$ always has a highest weight element, so
that uniqueness implies connectedness. We do this in Theorem~\ref{sn-thm}.

\subsection{K-theoretic Schur \texorpdfstring{$P$}{P}-functions}

Let $\beta,x_1,x_2,\ldots$ be commuting variables. For a set-valued
tableau $T$ let $|T|$ be the sum of the sizes of its entries and write
$x^T=\prod_i x_i^{a_i}$ where $a_i$ counts the boxes containing $i$.
The \defn{character} of the crystal in the preceding theorem is the polynomial
\be\label{ch-intro-eq}\textstyle
 \ch(\SetDTab_n(\lambda))=
 \sum_{T\in\SetDTab_n(\lambda)}\beta^{|T|-|\lambda|}x^T.
\ee
Setting $\beta=0$ gives $P_\lambda(x_1,x_2,\ldots,x_n)$. Cho and Ikeda
conjectured that the full sum is the \defn{$K$-theoretic Schur $P$-polynomial}
$\GP_\lambda(x_1,x_2,\ldots,x_n)$ from \cite{IK}.
This prediction was stated as \cite[Conj.~3.2]{MT} and verified for $\ell(\lambda)\leq 1$ in \cite[Ex.~1.14]{MTY}.

There is a better-known combinatorial formula for $\GP_\lambda(x_1,x_2,\dots,x_n)$,
which has
the same form as the right side of \eqref{ch-intro-eq}
but with $\SetDTab_n(\lambda)$ replaced by the set
$\SetShTab_n(\lambda)$ of \defn{(semistandard) set-valued marked shifted tableaux}
\cite[Thm.~9.1]{IK}. These are fillings of $\SD_\lambda$ by nonempty subsets of
$\{1'<1<2'<2<\cdots<n'<n\}$ whose distributions are weakly increasing
from left to right and bottom to top, with
no repeated primed numbers in a row, no repeated unprimed numbers in a
column, and no primes on the main diagonal. Here $i$ and $i'$ both
contribute a factor of $x_i$ to $x^T$.

Our next main theorem confirms Cho and Ikeda's conjecture.

\begin{theorem*}[{See Theorem~\ref{gp-thm} and Corollary~\ref{gp-char-cor}}]
There is a weight-preserving bijection
\[\SetDTab_n(\lambda)\to\SetShTab_n(\lambda).\]
Consequently $\ch(\SetDTab_n(\lambda))=\GP_\lambda(x_1,x_2,\ldots,x_n)$.
\end{theorem*}

Together with \cite[Cor.~1.13]{MTY}, this theorem also proves
\cite[Conjs.~4.38 and 4.39]{MT}, which asserts that the expansion of $\GP_\lambda$ into
\defn{symmetric Grothendieck polynomials} has a summand
$\beta^{|\mu|-|\lambda|}G_\mu$ for each $T\in\SetDTab_n(\lambda)$ of
content $\mu$ with $e_iT=0$ for all $i\in[n-1]$.

Our bijection
is 
essentially just the \defn{shifted Hecke insertion algorithm}
of Patrias and Pylyavskyy \cite{PP} (see also \cite{HKPWZZ,Mins}).
More precisely, the idea is to represent a set-valued decomposition tableau $T$
as a decreasing biword, apply a semistandard version of shifted Hecke insertion, and then toggle the non-diagonal primes on the recording tableau.
To get a bijection from this process, we need to show that 
as $n$ and $T$ vary with $\lambda$ fixed,
the 
corresponding insertion tableau is a constant $U_\lambda$.
When $T \in \DTab_n(\lambda)$ is not set-valued,  this fact
holds by work of Serrano \cite{Serrano}, and in general $U_\lambda$ turns out to be the \defn{special recording tableau} from \cite[Def.~2.2]{Serrano}.

\subsection{Abstract queer crystals}

The examples of $\q_n$- and $\sqqn$-crystals studied in most prior 
work \cite{GJKKK,Mbumps,MT} have a certain \defn{regularity} property 
(called \defn{seminormality} in \cite{BumpSchilling}).
For our remaining results we need to work with more general types of queer
crystals. In particular, we would like to translate the weights in a queer
crystal by tensoring with a one-element crystal, as one does for
abstract Kashiwara crystals \cite{Kas93}.

The usual rule for applying either $e_{\bar 1}$ or
$f_{\bar 1}$ to an element $b\otimes c$ of such a tensor product is to act on $b$ if either of the first
two coordinates of $\weight(b)$ is nonzero, and on $c$ otherwise.
This is equivalent in the preceding examples to acting on $b$ if
$e_{\bar 1}b\neq \zero$ or $f_{\bar 1}b\neq \zero$. The two tests already disagree if $b$ belongs to a
one-element crystal of weight $(1,0,\ldots,0)$. The first test would
make both $\bar1$-operators identically zero on the tensor product,
regardless of the second factor.

Our solution is to introduce two new statistics $\varepsilon_{\bar 1}$
and $\varphi_{\bar 1}$ and have both $\bar1$-operators act on the first factor
of $b\otimes c$ precisely when $\varepsilon_{\bar 1}(b)>\varphi_{\bar 1}(c)$.
On $\SetDTab_n(\lambda)$ we take $\varphi_{\bar 1}=0$
and let $\varepsilon_{\bar 1}(T)$ be the number of boxes containing
$1$ or $2$, counting a box containing both numbers just once.
These statistics are constant on $\bar 1$-strings.

Section~\ref{sect2}  gives an associative tensor
product for the extended categories of $\q_n$- and $\sqqn$-crystals involving these new statistics (Theorem~\ref{tensor-thm0}).
We recover the usual tensor product rule for $\q_n$-crystals that are \defn{regular} in the sense of
 Section~\ref{reg-sect}.

Squaring the crystal operators gives a functor $\sqF$ from
$\sqqn$-crystals to $\q_n$-crystals that need not preserve regularity.
Let $\sqF_0$ also discard elements of nonzero \defn{defect}, which for
a tableau $T$ of shape $\lambda$ is the difference $|T|-|\lambda|$. This functor
preserves regularity and commutes with tensor products of regular
crystals. In particular,
$\sqF_0(\SetDTab_n(\lambda))=\DTab_n(\lambda)$.

\subsection{Direct limits}

Salisbury and Scrimshaw \cite{SalScr} define a $\q_n$-analogue
of Kashiwara's crystal $\cB(-\infty)$ by taking a direct limit of the
crystals $\DTab_n(\lambda)$ with shifted weights. We can give
a square root version of their construction. The analogous object for
$\sqgln$-crystals is studied in \cite{MS}.

Let $w_0$ be the permutation reversing the coordinates of $\ZZ^n$ and
let $\cT_\nu$ be a one-element crystal of weight $\nu$ as in Example~\ref{qc-ex2}.
Given strict partitions $\lambda$ and $\mu$ with at most $n$ parts,
we have an embedding of $\sqqn$-crystals
\[
 \SetDTab_n(\lambda)\otimes\cT_{-w_0\lambda}
 \ \longrightarrow\
 \SetDTab_n(\lambda+\mu)\otimes\cT_{-w_0(\lambda+\mu)}.
\]
This is given by prepending $\mu_i$ copies of $\{n+1-i\}$ to row $i$ of the relevant tableau for
each $i\in[n]$. These maps form a directed system (Theorem~\ref{dir-thm})
whose limit is denoted $\SetDTab_n(-\infty)$.

As in \cite{SalScr}, each element of the limit has a unique \defn{dual marginally large}
representative, meaning a set-valued decomposition tableau in which
the number of initial boxes in row $i$ with entry $\{n+1-i\}$ is one
more than the length of row $i+1$. For example, such tableaux include
\[
\ytab{
\none &  \none & *(gray!25)1 \\
\none & *(gray!25)2 & *(gray!25)2 & 1 \\
*(gray!25)3 & *(gray!25)3 & *(gray!25)3 & *(gray!25)3 & 2 & 1 & 13}
\qquand
\ytab{\none & \none &*(gray!25) 1 \\
\none & *(gray!25)2 & *(gray!25)2 \\ 
*(gray!25)3 & *(gray!25)3 & *(gray!25)3 }.
\]
The initial boxes just described are shaded. See Figure~\ref{fig:q3dmlt} for part of the crystal graph.

Let $L_\lambda$ be the tableau of shape $\lambda$ with entry
$\{n+1-i\}$ in every box of row $i$. All such tableaux represent the
class of the empty tableau, which we denote as $L_{-\infty}\in \SetDTab_n(-\infty)$. Our last introductory theorem involves a second one-element crystal
$\cR^\vee_\nu=\{r^\vee_\nu\}$, which also appears in \cite{SalScr}; see Example~\ref{R-ex}. 


\begin{theorem*}[See Proposition~\ref{raising-limit-prop} and Theorems~\ref{recovery-thm} and \ref{ch-thm}]
The $\sqqn$-crystal $\SetDTab_n(-\infty)$ is connected and lower regular,
with character
\[
 \ch(\SetDTab_n(-\infty))=
 \prod_{1\leq b<a\leq n}\frac{x_a\oplus x_b}{x_a\ominus x_b}
 \qquad\text{where }\begin{cases} x\oplus y := x + y + \beta xy, \\
 x\ominus y := (x-y)/(1+\beta y).
 \end{cases}
\]
Moreover, for each strict partition $\lambda$ with $\ell(\lambda)\leq n$,
one recovers the $\sqqn$-crystal $\SetDTab_n(\lambda)$ up to 
isomorphism as 
 the connected
component of $L_{-\infty}\otimes r^\vee_{w_0\lambda}$ in
$\SetDTab_n(-\infty)\otimes\cR^\vee_{w_0\lambda}$.
\end{theorem*}

Applying $\sqF_0$ to the theorem recovers the character formula in \cite[Prop.~3.15]{SalScr} and slightly strengthens
\cite[Thm.~3.21]{SalScr}, which requires $\ell(\lambda)\geq n-1$.

\subsection*{Acknowledgements}

The work was partially supported by Hong Kong RGC grant 16304625. 
The author thanks Joel Lewis and Travis Scrimshaw for useful discussions.

\subsection*{Statement on AI Use}

When writing this article, the author used GPT-6.3 Astra
 for proofreading and verifying mathematical correctness, as well as for identifying proofs of some results, improving exposition,
 and generating figures.
Any relevant AI-generated material has been carefully reviewed by the human author before being incorporated into the manuscript.

\section{Queer crystals}\label{sect2}

This section develops a general theory of square root queer crystals.
We adopt the following conventions throughout.
Let $\ZZ$ be the set of all integers and $\NN$ the set of nonnegative integers. For any $k \in \NN$ let $[k] = \{ i \in \ZZ : 0 < i \leq k\}$.

Fix an integer $n\geq 2$ and 
let $\ZZ\oplus \ZZ^n$ 
be the free abelian group with basis $\e_0,\e_1,\e_2,\dots,\e_n$.
We identify $\ZZ^n$ with the subgroup spanned by $\e_1,\e_2,\dots,\e_n$. Write $\langle\cdot,\cdot\rangle$ for the bilinear form on $\ZZ\oplus \ZZ^n$ that has $\langle \e_i,\e_j\rangle = \delta_{ij}$.
Next, consider the set of symbols $I = \bigl\{\bar1 ,1,2,\dots,n-1\bigr\}$ and define
\[ \Ieven =\bigl\{1,2,\dots,n-1\bigr\}\qquand \Iodd=\bigl\{\bar 1\bigr\}.\]

\subsection{Basic definitions}
A \defn{pointed set} is a set $\cB$ with an extra element $\zero\notin \cB$.

\begin{definition} 
\label{quasicrystal-def}
A \defn{queer quasicrystal} is a pointed set $\cB$ 
with maps
\[
\weight  :  \cB\to \ZZ\oplus\ZZ^n
,
\quad
e_i,f_i  :  \cB\sqcup \{\zero\} \to \cB \sqcup \{\zero\},
\quand
\varepsilon_i,\varphi_i  :  \cB \to \{-\infty\}\sqcup \tfrac{1}{2}\ZZ\]
for all $i \in I$, satisfying the following axioms:
\ben
\item[(Q0)]  $e_i \zero = f_i \zero = \zero$
and $\varepsilon_{\bar 1}(b),\varphi_{\bar 1}(b) \in \{-\infty\}\sqcup\ZZ$ for all $b \in \cB$.
\item[(Q1)] If $b \in \cB$ then $\varepsilon_i(b) = -\infty$ if and only if $\varphi_i(b)=-\infty$, in which case $e_i b = f_i b=\zero$.

\item[(Q2)] If $b,c \in \cB$ then $e_i b=  c$ if and only if $f_i c=b$,
in which case 
\bei
\item[(a)] 
$
\varepsilon_i(b) +\varphi_i(b) = \varepsilon_i(c) + \varphi_i(c)
$ when $i \in \Ieven$;

\item[(b)] $\varepsilon_i(b) =\varepsilon_i(c)$ and 
$ \varphi_i(b)  =\varphi_i(c)$
 when $i \in \Iodd$.
\eei

\item[(Q3)] For each index $i \in \{3,4,\dots,n-1\}$:
\bei
\item[(a)] $e_{\bar 1}$ and $f_{\bar 1}$ commute with $e_i$ and $f_i$;
\item[(b)] $e_{\bar 1}$ and $f_{\bar 1}$ preserve $\varepsilon_i$ and $\varphi_i$;
\item[(c)] $e_i$ and $f_i$ preserve $\varepsilon_{\bar 1}$ and $\varphi_{\bar 1}$.
\eei
\een
Here, a map $g : \cB\sqcup \{\zero\} \to \cB\sqcup\{\zero\}$ \defn{preserves}  $\eta : \cB \to X$ if $\eta(gb) = \eta(b)$ whenever $b \in \cB$ has $gb\neq \zero$.
\end{definition}

This definition places no restriction on the \defn{weight function} $\weight : \cB\to\ZZ\oplus\ZZ^n$. Queer quasicrystals
 primarily serve as a useful ``parent class'' for our two versions of \defn{queer crystals} introduced below.

Before getting to crystals, it is convenient to review some relevant terminology.
Assume $\cB$ is a queer quasicrystal. Then the maps  $e_i$ and $f_i$ encode a directed graph with vertex set $\cB$, to be called the \defn{crystal graph},
with an edge $b \xrightarrow{i} c$ whenever $b,c \in \cB$ and $i \in I$ satisfy $ f_i b=c$.
We say that $\cB$ is \defn{connected} if its crystal graph is weakly connected. 

A \defn{full subcrystal} is any union of connected components,
where a \defn{connected component} means a weakly connected component of the crystal graph.
If one omits all edges except those indexed by 
a single index $i  \in I$, then the crystal graph of $\cB$ becomes a disjoint union of directed paths and cycles. We refer to the components in this modified graph as the \defn{$i$-strings} of $\cB$.
Once we specialize to queer crystals below,
it will be clear that all $i$-strings are directed paths.

\begin{definition}\label{morphism-def} A \defn{morphism} $\cB \to\cC$ of queer quasicrystals is a map of sets 
\[ \Psi : \cB \sqcup \{\zero\} \to \cC\sqcup\{\zero\}\]
satisfying $\Psi(\zero) = \zero$ and the following conditions for all $b \in \cB$ with $\Psi(b)\neq \zero$:
\ben
\item[(M1)]  $\weight\bigl(\Psi(b)\bigr) = \weight(b)$, and
if $i \in I$ then 
$\varepsilon_i\bigl(\Psi(b)\bigr)=\varepsilon_i(b)$ and 
$\varphi_i\bigl(\Psi(b)\bigr)=\varphi_i(b)$.
\item[(M2)] If $i \in I$ is such that $\Psi(e_ib)\neq \zero$ then $e_i \Psi(b) = \Psi(e_ib)$.
\item[(M3)] If $i \in I$ is such that $\Psi(f_ib)\neq \zero$ then $f_i \Psi(b) = \Psi(f_ib)$.
\een
A morphism is \defn{strict} if $e_i \circ \Psi = \Psi\circ e_i$ and 
$f_i \circ \Psi = \Psi\circ f_i$ for all $i \in I$. A morphism is an \defn{embedding} if it is injective as a map of sets. A morphism is an \defn{isomorphism} if it is strict and bijective as a map of sets, in which case the inverse map is also a morphism.
\end{definition}

Notice that a strict embedding is an isomorphism onto its image,
unlike an embedding in general.
We mention two basic examples of queer quasicrystals that will play a role later.
\begin{example}\label{qc-ex1}
The \defn{trivial crystal} is the one-element quasicrystal $\one = \{\varnothing\}$ with
\[
\weight(\varnothing) = 0,
\qquad
e_i \varnothing=f_i\varnothing=\zero,
\qquand
\varepsilon_i(\varnothing) = \varphi_i(\varnothing) = 0
\qquad\text{for all }i \in I.\]
\end{example}

\begin{example}\label{qc-ex2}
For each $\lambda\in  \ZZ^n\subsetneq \ZZ\oplus\ZZ^n$, let $
\cT_{\lambda} = \{t_{\lambda}\}
$
be the one-element quasicrystal
with
\[
\weight(t_\lambda) = \lambda,
\qquad
e_i t_\lambda=f_it_\lambda=\zero,
\qquand
\varepsilon_i(t_\lambda) = \varphi_i(t_\lambda) = -\infty
\qquad\text{for all }i \in I.\]
\end{example}

Define $\alpha_i=\alpha_i^\vee = \e_i -\e_{i+1}$ for $i \in \Ieven$
and let $\alpha_{\bar 1} = \e_1-\e_2$ and $\alpha_{\bar 1}^\vee = -\e_1-\e_{2}$.

\begin{definition} 
\label{crystal-def}
A \defn{$\q_n$-crystal} is a queer quasicrystal $\cB$
such that:
\ben
\item[(C0)] If $b \in \cB$ then  $\weight(b) \in \ZZ^n$ 
and $\varepsilon_i(b),\varphi_i(b) \in \{-\infty\}\sqcup \ZZ$ for all $i \in I$.

\item[(C1)] If $i \in \Ieven$ and $b \in \cB$ then $\varphi_i(b) = \varepsilon_i(b) + \langle \weight(b), \alpha^\vee_i\rangle$.

\item[(C2)] If $i \in I$ and $b \in \cB$ have $e_ib\neq \zero$ then $\weight(e_ib) = \weight(b) + \alpha_i$.

\item[(C3)] Every $\bar 1$-string in $\cB$ is finite.
\een
A \defn{morphism} of $\q_n$-crystals is any queer quasicrystal morphism.
\end{definition}

This definition originates in work of Grantcharov, Jung, Kang,
Kashiwara, and Kim
\cite{GJKK10,GJKKK,GJKKK15} which develops a theory of crystal bases for integrable representations of the \defn{queer Lie superalgebra} $\q_n$. The version here is slightly different than the definitions used 
in prior work \cite{Mbumps,MS0,MT0,MT1,MT,SalScr}, but coincides in the \defn{regular} case discussed below.
Forgetting the maps $e_{\bar 1}$, $f_{\bar 1}$, $\varepsilon_{\bar 1}$, $\varphi_{\bar 1}$  recovers the classical notion of a \defn{$\gl_n$-crystal}; see \cite[\S2]{BumpSchilling}.

\begin{remark}
The main novelty in our definition is its use 
of the $\varepsilon_{\bar 1}$ and $\varphi_{\bar 1}$ statistics.
In prior definitions of $\q_n$-crystals, these statistics are either undefined or required to measure the length of the $\bar 1$-string through a given element.
We also drop the frequent requirement that the weight components $\langle \weight(b), \e_i\rangle$ all be nonnegative.
This is already done implicitly in \cite{SalScr} (despite the accidentally included condition \cite[Definition 2.2(1)]{SalScr}; consider \cite[Fig.~3.1]{SalScr}).
\end{remark}

Both $\one$ and $\cT_\lambda$ from Examples~\ref{qc-ex1} and \ref{qc-ex2} are $\q_n$-crystals. Here is a less trivial example:

\begin{example}\label{standard-q-ex}
The \defn{standard $\q_n$-crystal} $\BB_n = \{1,2,3,\dots,n\}$ has
crystal graph and weight map
\[
    \begin{tikzpicture}[xscale=1.8, yscale=1,>=latex,baseline=(z.base)]
    \node at (0,0.0) (z) {};
      \node at (0,0) (T0) {${1}$};
      \node at (1,0) (T1) {${2}$};
      \node at (2,0) (T2) {${3}$};
      \node at (3,0) (T3) {${\cdots}$};
      \node at (4,0) (T4) {${n}$};
      \draw[->,thick]  (T0.20) -- (T1.160) node[midway,above,scale=0.75] {$ 1$};
      \draw[->,darkred,thick]  (T0.340) -- (T1.200) node[midway,below,scale=0.75] {$\overline1$};
      \draw[->,thick]  (T1) -- (T2) node[midway,above,scale=0.75] {$ 2$};
      \draw[->,thick]  (T2) -- (T3) node[midway,above,scale=0.75] {$ 3$};
      \draw[->,thick]  (T3) -- (T4) node[midway,above,scale=0.75] {$ {n-1}$};
     \end{tikzpicture}
  \quad\text{with }\weight(a)=\e_a.
  \]
  The remaining statistics are $\varepsilon_{\bar1}(a) =|\{1,2\}\cap\{a\}|$ and $\varphi_{\bar1}(a) =0$ along with
  \[\varepsilon_i(a) = |\{i+1\}\cap \{a\}|\quand \varphi_i(a) = |\{i\}\cap \{a\}|\quad\text{for $i \in \Ieven$.}\] 
\end{example}

The following ``square root'' of Definition~\ref{crystal-def}
is our primary subject of interest.

\begin{definition} 
\label{sq-crystal-def}
A \defn{$\sqqn$-crystal} is a queer quasicrystal $\cB$
with the following properties:
\ben

\item[(S1)] If $i \in \Ieven$ and $b \in \cB$ then $\varphi_i(b) = \varepsilon_i(b) + \langle \weight(b), \alpha^\vee_i\rangle$.

\item[(S2)] If $i \in \Ieven$ and $b \in\cB$ have $e_ib\neq \zero$ then
$
\weight(e_ib) = \weight(b) + \begin{cases} 
\e_i-\e_{0}  &\text{if $\varepsilon_i(b) \in \ZZ$,} \\
 \e_{0}-\e_{i+1}   &\text{if $\varepsilon_i(b) \notin \ZZ$}.
\end{cases}
$

\item[(S3)] Every $\bar1$-string $b_0\xrightarrow{\bar 1} b_1 \xrightarrow{\bar 1}\cdots \xrightarrow{\bar1}b_k$ in $\cB$ is finite with even length $k \in 2\NN$, and 
\[
\weight(e_{\bar 1}b_{j})=\weight(b_{j-1})  = \weight(b_j) + 
\begin{cases}
\e_1-\e_0& \text{if $j\in [k]$ is even} \\
\e_0-\e_2 &\text{if $j \in [k]$ is odd}.
\end{cases}
\]

\een
A \defn{morphism} of $\sqqn$-crystals is a queer quasicrystal morphism $\Psi : \cB\to \cC$ satisfying  
\ben
\item[(M4)] If $i \in I$ and $b \in \cB$ have $\Psi(b)\neq \zero$ and $\Psi(e_i^2b)\neq \zero$ then $ \Psi(e_ib) \neq \zero$.

\item[(M5)] If $i \in I$ and $b \in \cB$ have $\Psi(b)\neq \zero$ and $\Psi(f_i^2b)\neq \zero$ then $\Psi(f_ib)\neq \zero$.
\een
\end{definition}

Notice that axioms (M4) and (M5) are equivalent. We have stated both for symmetry. These extra conditions hold automatically if $\Psi$ is an embedding.
Definition~\ref{sq-crystal-def} modifies and generalizes \cite[Def.~4.2]{MT}.
We believe it is the most natural queer analogue of the general notion of an \defn{abstract square root crystal} considered in \cite{MS}.

Both $\q_n$-crystals and $\sqqn$-crystals form categories.
The extra morphism axioms for $\sqqn$-crystals
are based on \cite[Def.~2.12]{MS} and ensure the existence of 
a   squaring functor from $\sqqn$-crystals to $\q_n$-crystals (see Section~\ref{squaring-sect}).
They also make the obvious forgetful functor from $\sqqn$-crystals to $\sqgln$-crystals from \cite{MS} well-defined.

It is clear from the axioms that a $\q_n$-crystal is also a $\sqqn$-crystal precisely when its crystal graph
has no edges, as in the case of 
 $\one$ and $\cT_\lambda$. The following is the $\sqqn$-version of Example~\ref{standard-q-ex}.

\begin{example}\label{SS-ex}
The \defn{standard $\sqqn$-crystal} $\SS_n$ consists of all nonempty subsets $S\subseteq [n]$,
with 
\[\textstyle\weight(S) =(1-|S|)\e_0+ \sum_{i \in S} \e_i \in  \ZZ\oplus\ZZ^n.\]
Let $i \in \Ieven$. Then the relevant crystal operators are  
\[ \ba e_iS &= \begin{cases}
S\sqcup \{i\}&\text{if }S\cap \{i,i+1\} = \{i+1\}, \\
S\setminus \{i+1\}&\text{if }S\cap \{i,i+1\} = \{i,i+1\}, \\
\zero&\text{otherwise},
\end{cases}
&\quad e_{\bar 1}S = e_1S,
\\[-12pt]\\
f_iS &= \begin{cases}
S\sqcup \{i+1\}&\text{if }S\cap \{i,i+1\} = \{i\}, \\
S\setminus \{i\}&\text{if }S\cap \{i,i+1\} = \{i,i+1\}, \\
\zero&\text{otherwise},
\end{cases}
&\quad f_{\bar 1}S = f_1S,
\ea
\]
and the other statistics are given by
\[
\ba
\varepsilon_i(S) &= \begin{cases}
1&\text{if }S \cap \{i,i+1\} = \{i+1\},\\
\frac{1}{2}&\text{if }S \cap \{i,i+1\} = \{i,i+1\},\\
0&\text{otherwise},
\end{cases} 
&\quad \varepsilon_{\bar 1}(S)& =\begin{cases} 1 &\text{if }S\cap \{1,2\}\neq\varnothing, \\ 0&\text{otherwise},\end{cases}
\\[-12pt]\\
\varphi_i(S) &= \begin{cases}
1&\text{if }S \cap \{i,i+1\} = \{i\},\\
\frac{1}{2}&\text{if }S \cap \{i,i+1\} = \{i,i+1\},\\
0&\text{otherwise},
\end{cases}
&\quad \varphi_{\bar 1}(S) &=0.
\ea
\]
\end{example}

Our notions of $\q_n$- and $\sqqn$-crystals can be viewed as instances of one general definition.
Define $ \alpha_i^{(0:1)}= \e_i-\e_{i+1}$ along with 
$ \alpha_i^{(0:2)} = \e_i-\e_0$ and  $\alpha_i^{(1:2)}= \e_0-\e_{i+1} $.
In the following statement, whose straightforward proof is omitted, we set $\sqrt[1]{\q_n}=\q_n$ and $\sqrt[2]{\q_n}=\sqqn$.
 
\begin{proposition}\label{G-prop}
A queer quasicrystal
$\cB$ is a $\sqrt[N]{\q_n}$-crystal for $N \in\{1,2\}$ if and only if:
\ben
\item[(G0)]  If $b \in \cB$ then  $\varepsilon_i(b),\varphi_i(b) \in \{-\infty\}\sqcup \frac{1}{N}\ZZ$ for all $i \in \Ieven$,
and $\langle \weight(b) , \e_0\rangle=0$ if $N=1$.

\item[(G1)] If $i \in \Ieven$ and $b \in \cB$ then $\varphi_i(b) = \varepsilon_i(b) + \langle \weight(b), \alpha^\vee_i\rangle$.

\item[(G2)] If $i \in \Ieven$ and $b \in\cB$ have $e_ib\neq \zero$ then
$
\weight(e_ib) = \weight(b) + \alpha_i^{(M:N)}
$
for $M=\lceil\varepsilon_i(b)\rceil - \lfloor \varepsilon_i(b)\rfloor$.

\item[(G3)] Every $\bar1$-string $b_0
 \xrightarrow{\bar 1}\cdots \xrightarrow{\bar1}b_k$ in $\cB$  has finite length $k\in \NN$ with $k\equiv 0 \modu N)$ and 
\[
\weight(e_{\bar 1}b_{j}) =\weight(b_{j-1}) = \weight(b_j) +
\begin{cases} 
\alpha_1^{(0:N)} &\text{if $j\in[k]$ has $j\equiv 0\modu N)$},
\\[-12pt]\\
\alpha_1^{(1:N)} &\text{if $j\in[k]$ has $j\not\equiv 0\modu N)$}.
\end{cases}
\]
\een

\end{proposition}

\begin{corollary}\label{step-cor}
Suppose $N \in \{1,2\}$ and $\cB$ is a $\sqrt[N]{\q_n}$-crystal. Then for all $i \in \Ieven$ and $b \in \cB$:
\ben
\item[(a)] If $e_i b \neq \zero$ then $\varepsilon_i(e_ib) = \varepsilon_i(b) -\frac{1}{N}$ and $\varphi_i(e_ib) = \varphi_i(b)+\frac{1}{N}$.

\item[(b)] If $f_i b \neq \zero$ then $\varepsilon_i(f_ib) = \varepsilon_i(b) +\frac{1}{N}$ and $\varphi_i(f_ib) = \varphi_i(b)-\frac{1}{N}$.
\een
\end{corollary}
\begin{proof}
Part (a) follows by
solving the system of equations
$\varphi_i(e_ib) +\varepsilon_i(e_ib)  =\varphi_i(b)+\varepsilon_i(b) $ 
and
\[
\varphi_i(e_ib) -\varepsilon_i(e_ib)  = \langle \weight(e_ib), \alpha^\vee_i\rangle= \langle \weight(b)+\alpha^{(M:N)}_i, \alpha^\vee_i\rangle=\langle \weight(b), \alpha^\vee_i\rangle + \tfrac{2}{N} = \varphi_i(b) -\varepsilon_i(b)+\tfrac{2}{N}.\]
Part (b) follows similarly.
\end{proof}

\subsection{Regularity}\label{reg-sect}

A classical Kashiwara crystal $\cB$ is \defn{regular} (also called \defn{seminormal} \cite{BumpSchilling}) if its statistics $\varepsilon_i$ and $\varphi_i$ 
coincide with 
the \defn{string length maps} 
 $\strE_i,\strF_i : \cB \to \NN\sqcup\{\infty\}$
defined for $i \in I$ by
\be\label{string-eqs}
\strE_i(b) = \sup\Bigl\{ k \in \NN : e_i^k b\neq \zero\Bigr\}
\quand
\strF_i(b) = \sup\Bigl\{ k \in \NN : f_i^k b\neq \zero\Bigr\}.
\ee
This can only occur if $\strE_i$ and $\strF_i$ take only finite values, in which case   $\strE_{i}(b)  +\strF_{i}(b)$ is the length of the $i$-string through $b \in \cB$.
Regularity is a useful property as it implies a nontrivial symmetry of the crystal's $i$-strings \cite[\S2.5]{BumpSchilling}.

This section introduces a version of regularity 
for \defn{queer crystals}, by which we mean   
$\q_n$- and $\sqqn$-crystals. The ``correct'' definition is a little unexpected, but follows naturally if we first consider the one-sided notions of \defn{upper and lower regularity}.

Suppose $\cB$ is a queer crystal. Define the \defn{defect} and \defn{gap} of an element $b \in \cB$ to be
\be
\defect(b)= - \langle \weight(b), \e_0 \rangle \in \ZZ
\qquand
\gap(b) =  \langle \weight(b),\e_1+\e_2 \rangle - \varepsilon_{\bar1}(b)\in\ZZ \sqcup\{+\infty\}.
\ee
These statistics are both identically zero when $\cB=\BB_n$. If $\cB=\SS_n$ then a set $\varnothing\neq S\subseteq[n]$
has $\defect(S) = |S|-1$, while $\gap(S) \in \{0,1\}$ is nonzero if and only if $\{1,2\}\subseteq S$.

\begin{definition}\label{quasi-regular-def}
A queer crystal $\cB$ is \defn{quasi-regular} if the following conditions hold:
\ben
\item[(R1)] If $b\in \cB$ then $0 \leq \gap(b) \leq \defect(b)$ and $\varphi_{\bar 1}(b)=0\leq \varepsilon_{\bar 1}(b)$.

\item[(R2)] Each $\bar1$-string $b_0  \xrightarrow{\bar 1}b_1  \xrightarrow{\bar 1}\cdots \xrightarrow{\bar1}b_k$ in $\cB$ has
\[
\varepsilon_{\bar 1}(b_0) = 0\text{ if $k=0$}
\qquand
\weight(b_0)-\weight(b_k) =\e_1-\e_2\text{ if $k>0$}.
\]
\een
\end{definition}

For crystals whose elements
all have trivial defects (e.g., $\q_n$-crystals), condition (R1) implies that 
$\varepsilon_{\bar 1}$ and $\varphi_{\bar 1}$ have the formulas
$\varepsilon_{\bar 1}(b) = -\bigl\langle \weight(b),\alpha^\vee_{\bar 1}\bigr\rangle=\bigl\langle \weight(b),\e_1+\e_2\bigr\rangle$ and $\varphi_{\bar 1}(b)=0$,
which are uniquely determined by the weight map.
There are non-isomorphic $\sqqn$-crystals, however, which 
are \defn{regular} in the sense of the following definition
but   differ only in their values of $\varepsilon_{\bar 1}$.

\begin{definition}\label{sn-def}
A queer crystal $\cB$ is \defn{upper regular} if it is quasi-regular and satisfies:
\ben
\item[(U1)] If $i \in \Ieven $ and $b\in \cB$ then $\varepsilon_i(b)\geq 0$, with equality if and only if $e_ib=\zero$.

\item[(U2)] If $b\in \cB$ then $\varepsilon_{\bar 1}(b) \geq\langle\weight(b),\e_1\rangle$. 
\een
A queer crystal $\cB$ is \defn{lower regular} if it is quasi-regular and satisfies:
\ben
\item[(L1)]  If $i \in \Ieven $ and $b\in \cB$ then $\varphi_i(b)\geq 0$, with equality if and only if $f_ib=\zero$.
 
\item[(L2)] If $b\in \cB$ then  $\varepsilon_{\bar 1}(b) \geq\langle\weight(b),\e_2\rangle$.

 \een
A queer crystal is \defn{regular} if it is both upper and lower regular.
\end{definition}

\begin{example}
Both $\BB_n$ and $\SS_n$ are regular (as $\q_n$- and $\sqqn$-crystals, respectively).
The queer crystal $\One$ from Example~\ref{qc-ex1} is also regular.
\end{example}

Several conditions in the preceding definitions have useful reformulations.
 
\begin{lemma}\label{sn-lem}
Let $N \in \{1,2\}$ and
suppose $\cB$ is a $\sqrt[N]{\q_n}$-crystal.
\ben
\item[(a)] Condition (R2) 
holds if and only if 
for all $b \in \cB$ one has 
\[\strE_{\bar1}(b)+\strF_{\bar 1}(b)\in \{0,N\}
\qquand
\varepsilon_{\bar 1}(b)= 0
\text{ if }\strE_{\bar1}(b)+\strF_{\bar 1}(b)=0.
\]

\item[(b)] Condition (U1) 
holds if and only if $\varepsilon_i(b) = \frac{1}{N}\strE_i(b) <\infty$ for all $i \in \Ieven$ and $b\in \cB$.

\item[(c)] Condition (L1) 
holds if and only if 
$\varphi_i(b) = \frac{1}{N}\strF_i(b)<\infty$ for all $i \in \Ieven$ and $b\in \cB$.
\een
\end{lemma}

\begin{proof}
For part (a), suppose $b_0\xrightarrow{\bar 1} b_1 \xrightarrow{\bar 1}\cdots \xrightarrow{\bar1}b_k$ is the $\bar 1$-string containing $b\in\cB$. 
Then by definition $k = \strE_{\bar1}(b)+\strF_{\bar 1}(b)$ and
since $\varepsilon_{\bar 1}$ is constant on $\bar 1$-strings we have $\varepsilon_{\bar 1}(b) = \varepsilon_{\bar 1}(b_0)$. 
Condition (G3) in
Proposition~\ref{G-prop} implies that $\weight(b_0) -\weight(b_k)= \frac{k}{N} (\e_1-\e_2)$.
Thus, if (R2) holds then $k\in \{0,N\}$ and $\varepsilon_{\bar 1}(b)= 0$ if $k=0$, and if the latter properties both hold then so does (R2).
Parts (b) and (c) follow by induction on the relevant statistic using Corollary~\ref{step-cor}.
\end{proof}

If $\cB$ is a queer crystal whose
$i$-strings are finite for some $i \in I$, then
let $\sigma_i $ 
be the involution of $\cB\sqcup\{\zero\}$ that reverses each $i$-string and sends $\zero\mapsto\zero$.
The symmetric group $S_n$ of permutations of $[n]$ 
 acts $\ZZ$-linearly on $\ZZ\oplus \ZZ^n$ 
by the formula $w \e_i = \e_{w(i)}$ 
under the convention that $w(0)=0$.
Let $s_i = (i,i+1) \in S_n$ be the adjacent transposition swapping $i \in[n-1]$ with $i+1$.

\begin{proposition}\label{weight-sn-prop}
Suppose $\cB$ is a queer crystal with an element $b \in \cB$.
\ben
\item[(a)] If $\cB$ is upper regular then $\langle \weight(b),\e_0\rangle \leq 0\leq \langle \weight(b),\e_2\rangle$.
\item[(b)] If $\cB$ is lower regular then $\langle \weight(b),\e_0\rangle \leq 0\leq \langle \weight(b),\e_1\rangle$.
\item[(c)] If $\cB$ is regular then $\weight(\sigma_i b) = s_i \weight(b)$ for all $i \in \Ieven$ and $\weight(b) \in (-\NN)\oplus \NN^n$.

\item[(d)] If $\cB$ is regular and $b \in \cB$, then $\varepsilon_{\bar 1}(b)=0$
if and only if $\langle \weight(b),\e_1\rangle = \langle \weight(b),\e_2\rangle=0$.
\een
\end{proposition}

\begin{proof}
The first inequality in (a) follows from   $\defect(b)\geq 0$. If $\cB$ is upper regular then $\langle \weight(b),\e_1\rangle \leq \varepsilon_{\bar 1}(b) \leq \langle \weight(b),\e_1+\e_2\rangle$ since $\gap(b) \geq 0$, so $ \langle \weight(b),\e_2\rangle\geq 0$.
Part (b) follows similarly.

Finally, suppose $\cB$ is regular. Then all $i$-strings are finite,  
and $\weight(\sigma_i b) = s_i \weight(b)$ holds for $i \in[n-1]$
by (G2) in Proposition~\ref{G-prop} combined with (U1) and (L1).
This identity, given part (a), implies that $\langle \weight(b),\e_0\rangle \leq 0\leq \langle \weight(b),\e_j\rangle$ for all $j \in[n]$. This proves part (c).

Part (d) holds since  if $\varepsilon_{\bar 1}(b)=0$ then $
\langle \weight(b),\e_i\rangle\leq 0 \leq  \langle \weight(b),\e_i\rangle$ for $i \in \{1,2\}$ by (U2), (L2), (a), and (b),
while if $\langle \weight(b),\e_1\rangle=\langle \weight(b),\e_2\rangle=0$
then $0\leq \varepsilon_{\bar 1}(b) =- \gap(b) \leq 0$.
\end{proof}

The following corollary is clear from Lemma~\ref{sn-lem} and Proposition~\ref{weight-sn-prop}.
This statement shows that regular $\q_n$-crystals $\cB$ are the same as the (seminormal) $\q_n$-crystals specified in \cite[Def.~2.2]{Mbumps}.

\begin{corollary}\label{q-sn-cor}
A $\q_n$-crystal $\cB$ is regular if and only if the following conditions hold:
\ben
\item[(a)] If $b \in \cB$ then $\weight(b) \in \NN^n$, 
$\varepsilon_{\bar 1}(b) = \langle \weight(b), \e_1+\e_2\rangle$, and $\varphi_{\bar 1}(b)=0$.

\item[(b)] If $i \in \Ieven$ then $\varepsilon_i = \strE_i$ and $\varphi_i=\strF_i$.

\item[(c)] If $b \in \cB$ then $\strE_{\bar 1}(b) + \strF_{\bar 1}(b) \leq 1$, with equality if $\langle \weight(b),\e_1\rangle \neq 0$ or $\langle \weight(b),\e_2\rangle\neq 0$.

\een
\end{corollary}

This result and the simplicity of conditions (R1), (R2), (U1), (U2), (L1), and (L2) make our definition of regularity quite appealing.
 The condensed formulation of this property for $\sqqn$-crystals
 below (in particular, the inequality \eqref{sn-ineq-eq}) might seem unnatural without this motivation.

\begin{corollary}\label{sqqn-sn-cor}
A $\sqqn$-crystal $\cB$ is regular if and only if the following conditions hold:
\ben
\item[(a)] If $b \in \cB$ then $\weight(b) \in (-\NN)\oplus \NN^n$
and, writing $\weight(b)_i =\langle \weight(b),\e_i\rangle$, one has
\be\label{sn-ineq-eq}\varphi_{\bar 1}(b)=0\leq 
\weight(b)_1+\weight(b)_2 - \varepsilon_{\bar 1}(b) 
\leq \min\Bigl\{ \weight(b)_1,\, \weight(b)_2,\, \defect(b) \Bigr\}.\ee

\item[(b)] If $i \in \Ieven$ then $\varepsilon_i = \frac{1}{2}\strE_i$ and $\varphi_i=\frac{1}{2}\strF_i$.

\item[(c)] If $b \in \cB$ then $\strE_{\bar1}(b)+\strF_{\bar 1}(b)\in \{0,2\}$,
with $\weight(b)_1 = \weight(b)_2= 0$ if the sum is zero.

\een
\end{corollary}

\begin{proof}
First assume that (a), (b), and (c) hold for a $\sqqn$-crystal $\cB$.
Then (a) implies that 
$0 \leq \gap(b) \leq \defect(b)$ 
as well as $\varepsilon_{\bar 1}(b) \geq \weight(b)_i\geq 0$ for $i \in \{1,2\}$. Thus (R1), (U2), and (L2) hold. 
By Lemma~\ref{sn-lem},  condition (b) implies (U1) and (L1) and condition (c) plus \eqref{sn-ineq-eq} implies (R2). Thus $\cB$ is regular.

Conversely, suppose $\cB$ is a regular $\sqqn$-crystal.
Then (R1), (U2), and (L2) imply \eqref{sn-ineq-eq},
so (a) holds by Proposition~\ref{weight-sn-prop}.
Parts (b) and (c) follow from 
Lemma~\ref{sn-lem} and \eqref{sn-ineq-eq}.
\end{proof}

Let $\beta,x_1,x_2,\dots,x_n$ be commuting variables.
Given $w =\sum_{i=0}^n w_i \e_i \in \ZZ\oplus \ZZ^n$, let 
\[ x^w = \beta^{-w_0} x_1^{w_1} \cdots x_n^{w_n} \in \ZZ[\beta^{\pm1},x_1^{\pm1},x_2^{\pm1},\dots,x_n^{\pm1}].
\]
The \defn{character} of a queer crystal $\cB$
with $|\weight^{-1}(v)|<\infty$ for all $v \in \ZZ\oplus\ZZ^n$ 
 is the power series
\be \textstyle \ch(\cB) = \sum_{b \in \cB} x^{\weight(b)}\in \ZZ\llbracket\beta^{\pm1},x_1^{\pm1},x_2^{\pm1},\dots,x_n^{\pm1}\rrbracket.
\ee
Let $\Lambda_0\subseteq \ZZ[x_1,x_2,\dots,x_n]$ and $\Lambda_\beta\subseteq \ZZ[\beta][x_1,x_2,\dots,x_n]$
be the subrings of polynomials invariant under all permutations of the $x$-variables. Then consider the smaller subrings 
\[
\ba
\Gamma_0 &= \Bigl\{ f \in \Lambda_0 : f(t,-t,x_3,\dots,x_n) = f(0,0,x_3,\dots,x_n)\Bigr\},
\\
\Gamma_\beta &= \Bigl\{ f \in \Lambda_\beta : f(t,\tfrac{-t}{1+\beta t},x_3,\dots,x_n) = f(0,0,x_3,\dots,x_n)\Bigr\},
\ea
\]
whose elements are called \defn{supersymmetric} and \defn{$K$-supersymmetric}, respectively. 

\begin{theorem}\label{sn-char-thm}
Suppose $\cB$ is a finite queer quasicrystal.
\ben
\item[(a)] If $\cB$ is a regular $\q_n$-crystal then $\ch(\cB) \in \Gamma_0$.

\item[(b)] If $\cB$ is a regular $\sqqn$-crystal then $\ch(\cB) \in \Gamma_\beta$.
\een
\end{theorem}

\begin{proof}
Corollary~\ref{q-sn-cor} shows that our notion of a regular $\q_n$-crystal  coincides with \cite[Def.~2.2]{Mbumps}, so part (a) holds by \cite[Prop.~2.5]{Mbumps}. Similarly, Corollary~\ref{sqqn-sn-cor} shows that our regular $\sqqn$-crystals become \defn{regular $\sqgln$-crystals} in the sense of \cite{MS} if we forget all odd crystal operators and statistics, so the characters of any  such finite crystals are in $\Lambda_\beta$ by \cite[Prop.~2.15]{MS}.

Suppose $\cB$ is a finite regular $\sqqn$-crystal with character $f=\ch(\cB)$.
Let $\cX$ be the set of $b \in \cB$ with $\strE_{\bar1}(b)  +\strF_{\bar1}(b)=0$, and let $\cY$ 
be the set of $b \in \cB\setminus \cX$ with $\strE_{\bar1}(b) =2$.
Define 
\[
\textstyle 
g = \sum_{b \in \cX} x^{\weight(b)} \in \ZZ[\beta][x_1,\dots,x_n]
\quand 
h = \sum_{b \in \cY} x^{\weight(b)} \in \ZZ[\beta][x_1,\dots,x_n].
\]
Then by condition (S3) in Definition~\ref{sq-crystal-def} and Corollary~\ref{sqqn-sn-cor}(c), we have $g \in \ZZ[\beta][x_3,\dots,x_n]$ and
\[ f= g + (1 + \beta x_1 + x_1x_2^{-1})h = g + (x_1 + x_2+\beta x_1x_2)\tilde h\qquad\text{for $\tilde h = x_2^{-1} h$.}\]
Every $b \in \cY$ must have $\langle \weight(b), \e_2\rangle >0 $ since $\weight(e_{\bar 1}^2b) \in (-\NN)\oplus \NN^n$. Thus $\tilde h \in \ZZ[\beta][x_1,\dots,x_n]$ 
and we have 
$f(t,\tfrac{-t}{1+\beta t},x_3,\dots,x_n) = g  = f(0,0,x_3,\dots,x_n)$,
which means that $\ch(\cB) \in \Gamma_\beta$.
\end{proof}

\subsection{Highest weight elements}

The usual way of defining \defn{highest weight elements}
in a crystal \cite[\S2.2]{BumpSchilling} is to require all $e_i$ operators to vanish. For queer crystals, there are often multiple elements in a connected component that satisfy this condition. (The same phenomenon occurs for crystals associated to the Lie superalgebra $\gl_{m|n}$ \cite{BKK}.) Thus, in the queer setting, a stricter version of highest weight elements is useful.

Suppose $\cB$ is a queer crystal whose $i$-strings are finite for all $i \in \Ieven$.
For $1<i<n$,  
 define
\[e_{\overline i}: \cB\sqcup\{\zero\} \to \cB \sqcup\{\zero\}\] 
by the formula
\be
\label{sq-bar-i-eq} 
\ba
e_{\overline i} &=  (\sigma_{i-1}   \sigma_i)    \cdots  (\sigma_2 \sigma_3) (\sigma_1 \sigma_2) e_{\overline 1} (\sigma_2 \sigma _1) (\sigma_3 \sigma_2) \cdots (\sigma_i   \sigma_{i-1}) \\&=
  (\sigma_{i-1}   \sigma_i) e_{\overline{i-1}} (\sigma_i   \sigma_{i-1}).
  \ea
\ee
For $\q_n$-crystals, the following definition is identical to \cite[Def.~1.12]{GJKKK}.

\begin{definition}\label{hw-def}
Suppose $\cB$ is a queer crystal whose $i$-strings are finite for all $i \in \Ieven$.
An element $b\in\cB$ is \defn{highest weight}
if $e_i (b) =e_{\overline i}(b)= 0$ for all $i \in \Ieven$.
\end{definition}

For each $i \in \{2,3,\dots,n-1\}$ let $\tau _i  =  \sigma_{i-1}   \sigma_i    \cdots  \sigma_2 \sigma_3\sigma_1 \sigma_2 : \cB\sqcup\{\zero\} \to \cB \sqcup\{\zero\}$
where $\tau_1=\id$.
Then  
$
e_{\overline i} = \tau_i e_{\overline 1} \tau_i^{-1}
$
 for all $i \in \Ieven$
and we likewise define 
\be\label{sq-bar-i-fq}
f_{\overline i} = \tau_i f_{\overline 1} \tau_i^{-1} : \cB\sqcup\{\zero\} \to \cB \sqcup\{\zero\}.
\ee
The maps $e_{\overline i}$ and $f_{\overline i}$ are partial inverses in the sense if $b,c \in \cB$ then 
\[
e_{\overline i}b=c
\quad\text{if and only if}\quad
b=f_{\overline i}c.
\]
Define $\strE_{\bar i}$ and $\strF_{\bar i}$ for $1<i<n$ by \eqref{string-eqs} with all instances of $i$ changed to $\overline i$.

\begin{lemma}\label{barbar-lem}
Suppose $N \in \{1,2\}$ and $\cB$ is a regular $\sqrt[N]{q_n}$-crystal. Let $i \in \Ieven$ and $b \in \cB$.
\ben

\item[(a)] One has $\strE_{\bar i}(b)+\strF_{\bar i}(b)\in \{0,N\}$,
with $\langle \weight(b),\e_i\rangle =\langle \weight(b),\e_{i+1}\rangle= 0$ if  
the sum is zero.

\item[(b)] If $e_{\bar i}b \neq \zero$ then $\weight(e_{\bar i}b) = \weight(b) + \begin{cases}
\e_i -\e_{i+1} &\text{if }\strE_{\bar i}(b)=N=1\\
\e_i -\e_0 &\text{if }\strE_{\bar i}(b) =N=2 \\
\e_0 -\e_{i+1} &\text{otherwise}.  
\end{cases}$

\een
\end{lemma}

\begin{proof}
Using the identities $
\strE_{\bar i}(b) = \strE_{\bar 1}(\tau_i^{-1} b) 
$,
$
\strF_{\bar i}(b) = \strF_{\bar 1}(\tau_i^{-1} b) 
$,
and 
$\weight(\sigma_i b) = s_i \weight(b)$,
we deduce
part (a)   from Corollaries~\ref{q-sn-cor} and ~\ref{sqqn-sn-cor}. Part (b) follows similarly using axiom (G3) in Proposition~\ref{G-prop}.
\end{proof}

Define the \defn{shape} of an element $b \in \cB$ to be
\be
\ba
\sh(b) &= \weight(b) + \defect(b)\e_0 =
\textstyle \sum_{i=1}^n \langle \weight(b),\e_i\rangle\e_i \in \ZZ^n.
\ea
\ee
We say that a vector $\lambda=\lambda_1\e_1+ \lambda_2\e_2 + \dots +\lambda_n\e_n \in \ZZ^n$ is a \defn{partition} if $\lambda_1\geq \lambda_2 \geq \dots \geq \lambda_n \geq 0$.
Such a partition is \defn{strict} if its nonzero components  are strictly decreasing.

We sometimes also refer to integer lists $\lambda=(\lambda_1,\lambda_2,\lambda_3,\dots)$ with $\lambda_1 \geq \lambda_2\geq\lambda_3\geq \dots \geq 0$ and $|\lambda|:=\sum_i \lambda_i \in \NN$ as \defn{partitions}. 
The zero vector $0$ and empty list $\emptyset$ represent the same partition under this 
convention. Let $\ell(\lambda)$ be the largest index $i$ with $\lambda_i>0$, or zero if this does not exist.
We set $\lambda_i =0$ for all $i > \ell(\lambda)$.

\begin{theorem}\label{sn-thm}
Suppose $\cB$ is a regular queer crystal.
 Then the shape of any highest weight element of $\cB$ is a partition. 
Moreover,  each connected component of $\cB$ has at least one highest weight element whose shape is a strict partition. 
\end{theorem}

\begin{proof}
Let $\cB$ be a connected regular $\sqrt[N]{\q_n}$-crystal for $N \in \{1,2\}$.
If $b \in \cB$ has $\sh(b)_i < \sh(b)_{i+1}$ for some $i \in [n-1]$,
then $\strE_i(b) = \strF_i(b) - N\langle \weight(b), \alpha_i^\vee\rangle \geq \sh(b)_{i+1}-\sh(b)_{i}>0$ so $b$ is not highest weight.
Thus the shape of any highest weight element is a partition.
 
Define $\height(b) = \sum_{k=1}^n k \langle \weight(b),  \e_k\rangle$ for $b \in \cB$.
Since the weights of all elements in $\cB$ belong to $(-\NN)\oplus \NN^n$, this gives a map
$\height : \cB \to \NN$.
We can therefore choose $w \in \cB$ such that $\height(w)$ is minimal.
We argue that $w$ is highest weight. 
If not, we could find some $j \in [n-1]$ and $i \in \left\{\bar j, j\right\}$ 
with $e_i w \neq \zero$.
Since $\cB$ is regular, 
some element $b \in \{ e_i w, e_i^2w\}$ is nonzero with
 $\height(b) < \height(w)$, contradicting our minimality assumption.

Thus $w$ is a highest weight element. We claim that its shape is a strict partition. If not, there is some $i \in [n-1]$ with $\weight(w)_i = \weight(w)_{i+1} > 0$.
Then by Lemma~\ref{barbar-lem} we must have $f_{\bar i} w\neq \zero = e_{\bar i} w$, so some element $a \in \bigl\{ f_{\bar i} w, f_{\bar i}^2w\bigr\}$ is nonzero
with $\weight(a) = \weight(w) -\e_i + \e_{i+1}$. This element has $\height(a) > \height(w)$, but the nonzero element $\sigma_i a$ has $\weight(\sigma_i a) = s_i (\weight(w) -\e_{i}+\e_{i+1}) = \weight(w) +\e_i - \e_{i+1}$, giving the contradiction $\height(\sigma_i a) < \height(w)$.
Thus $\sh(w)$ is a strict partition.
\end{proof}

\subsection{Tensor products}

An essential feature of Kashiwara crystals is the existence 
of an associative tensor product \cite[\S2.3]{BumpSchilling}, which corresponds to the
tensor product for modules of an associated quantum group.
Classical $\q_n$-crystals have a tensor product with similar motivations \cite[Thm.~2.7]{GJKKK15}.
Surprisingly, the category of $\sqqn$-crystals also has an
associative tensor product, with exactly the same formula.
This coincidence of tensor product formulas mirrors the situation for $\sqgln$-crystals studied in \cite{MS,MTY}.
 
Given a queer crystal $\cB$, along with an index $i \in I$ and an element $b \in \cB$, define
\be
\weightindex{i}(b) =  \varphi_{\bar 1}(b)-\varepsilon_{\bar 1}(b) \quad\text{if $i=\bar 1$ and $\varepsilon_{\bar 1}(b),\varphi_{\bar 1}(b)\neq -\infty$,}
\ee
and in all other cases,  set
\be
\weightindex{i}(b)= \bigl\langle \weight(b), \alpha_i^\vee\bigr\rangle
=\begin{cases}
-\langle \weight(b),\e_1\rangle - \langle \weight(b), \e_{2}\rangle &\text{if }i=\bar 1\\
\phantom{-}\langle \weight(b),\e_i\rangle - \langle \weight(b),\e_{i+1}\rangle &\text{if }i\neq \bar 1.
\end{cases}
\ee
Note the difference between this notation and our occasional usage of $\weight(b)_i = \langle \weight(b),\e_i\rangle$.
By condition (G1) in Proposition~\ref{G-prop} we always have 
\be\label{weight-i-eq} \weightindex{i}(b) \in \ZZ
\qquand
\varphi_{i}(b) = \varepsilon_{i}(b) + \weightindex{i}(b) \in \tfrac{1}{2}\ZZ\sqcup\{-\infty\}.\ee
 This auxiliary integer is useful for describing our tensor product:

\begin{definition}\label{tensor-def}
Suppose $\cB$ and $\cC$ are both $\q_n$-crystals or both $\sqqn$-crystals. Let $\cB \otimes \cC$ be the pointed set with nonzero elements $b\otimes c$ for $b \in \cB$ and $c\in \cC$, and define 
\[\weight(b\otimes c) = \weight(b) +\weight(c).
\]
For $i \in \Ieven$ let 
\[
\ba
e_i(b\otimes c) &=\begin{cases} 
e_i b \otimes c &\text{if }\varepsilon_i(b) > \varphi_i(c), \\
b\otimes e_i c &\text{if }\varepsilon_i(b) \leq \varphi_i(c),
\end{cases}
\\[-12pt]\\
f_i(b\otimes c) &=\begin{cases} 
f_i b \otimes c &\text{if }\varepsilon_i(b) \geq \varphi_i(c), \\
b\otimes f_i c &\text{if }\varepsilon_i(b) < \varphi_i(c),
\end{cases}
\ea
\qquad\quad
\ba
e_{\bar 1}(b\otimes c) &=\begin{cases} 
e_{\bar 1} b \otimes c &\text{if }\varepsilon_{\bar 1}(b) > \varphi_{\bar 1}(c), \\
b\otimes e_{\bar 1} c &\text{if }\varepsilon_{\bar 1}(b) \leq \varphi_{\bar 1}(c),
\end{cases}
\\[-12pt]\\
f_{\bar 1}(b\otimes c) &=\begin{cases} 
f_{\bar 1} b \otimes c &\text{if }\varepsilon_{\bar 1}(b) > \varphi_{\bar 1}(c), \\
b\otimes f_{\bar 1} c &\text{if }\varepsilon_{\bar 1}(b) \leq \varphi_{\bar 1}(c),
\end{cases}
\ea
\]
where $b\otimes \zero = \zero\otimes c=\zero$
and where all crystal operators send $\zero\mapsto\zero$. Then for each $i \in I$ let
\[
\varepsilon_i(b\otimes c) = \max\Bigl\{\varepsilon_i(c),\varepsilon_i(b)-\weightindex{i}(c)\Bigr\} \quand
\varphi_i(b\otimes c) = \max\Bigl\{\varphi_i(b),\varphi_i(c)+\weightindex{i}(b)\Bigr\}.
\]
Finally, if $\Psi: \cB\to \cB'$ and $\Phi : \cC\to\cC'$ are queer crystal morphisms then let $\Psi\otimes \Phi$ be the map of pointed sets $\cB\otimes \cC \to\cB' \otimes \cC'$ sending $b\otimes c\mapsto \Psi(b)\otimes \Phi(c)$ and $\zero=\zero\otimes \zero \mapsto \zero$.
\end{definition}

For any $i \in I$, the statistics $\varepsilon_i$ and $\varphi_i$ on $\cB\otimes \cC$ may be equivalently defined by the formulas
\be\label{tf-eq1}
\ba
\varepsilon_i(b\otimes c) &= \begin{cases} 
\varepsilon_i(c) + \max\bigl\{0, \varepsilon_i(b) - \varphi_i(c)\bigr\} & \text{if }\varepsilon_i(c),\varphi_i(c)\neq -\infty \\
\varepsilon_i(b) - \bigl\langle\weight(c),\alpha_i^\vee \bigr\rangle&\text{if }\varepsilon_i(c)=\varphi_i(c)= -\infty
\end{cases}
\ea\ee
and
\be\label{tf-eq2}\ba
\varphi_i(b\otimes c) &= \begin{cases} 
\varphi_i(b) + \max\bigl\{0, \varphi_i(c) - \varepsilon_i(b)\bigr\} & \text{if }\varepsilon_i(b), \varphi_i(b)\neq -\infty \\
\varphi_i(c) + \bigl\langle\weight(b),\alpha_i^\vee \bigr\rangle&\text{if }\varepsilon_i(b)= \varphi_i(b)= -\infty.
\end{cases}
\ea
\ee
Some examples of $\cB\otimes \cC$ are shown after Theorem~\ref{tensor-thm0}.

The last part of the following lemma
shows that our tensor product for queer crystals coincides 
in the regular case with the one used in prior references (cf. \cite{GJKKK15,Mbumps,MT,SalScr}).

\begin{lemma}\label{tensor-lem}
Fix $N \in \{1,2\}$. Suppose $\cB$ and $\cC$ are $\sqrt[N]{\q_n}$-crystals with elements $b \in \cB$ and $c \in \cC$.
\ben
\item[(a)] If $ i \in I$ is any index then $\weightindex{i}(b\otimes c) = \weightindex{i}(b) +\weightindex{i}(c)$.

\item[(b)] If $\cB$ and $\cC$ are both quasi-regular then it holds that
\[\ba
\defect(b\otimes c) &= \defect(b) + \defect(c),
\\
\gap(b\otimes c) &= \gap(b) + \gap(c),
\ea
\qquad 
\ba \varepsilon_{\bar1}(b\otimes c) &= \varepsilon_{\bar1}(b) + \varepsilon_{\bar1}(c), 
\\ 
\varphi_{\bar1}(b\otimes c) &= \varphi_{\bar1}(b) + \varphi_{\bar1}(c)=0,
\ea
\]
along with
\[
\strE_{\bar1}(b\otimes c) = \begin{cases}
\strE_{\bar1}(b) &\text{if $\varepsilon_{\bar 1}(b) \neq 0$}, \\
\strE_{\bar1}(c) &\text{if $\varepsilon_{\bar 1}(b) = 0$}, 
\end{cases}
\qquad
\strF_{\bar1}(b\otimes c) = \begin{cases}
\strF_{\bar1}(b) &\text{if $\varepsilon_{\bar 1}(b) \neq 0$} ,\\
\strF_{\bar1}(c) &\text{if $\varepsilon_{\bar 1}(b) = 0$}. 
\end{cases}
\]

\item[(c)] If $\cB$ and $\cC$ are both regular 
and $m(b) = \weight(b)_1\cdot \e_1 + \weight(b)_2\cdot\e_2 \in \ZZ^2$ 
then 
\[
\ba
e_{\bar 1}(b\otimes c) &=\begin{cases} 
b\otimes e_{\bar 1} c &\text{if } m(b)=0,
\\
e_{\bar 1} b \otimes c &\text{otherwise},
\end{cases}
\ea\qquad\ba
f_{\bar 1}(b\otimes c) &=\begin{cases} 
b\otimes f_{\bar 1} c &\text{if }m(b)=0,
\\
f_{\bar 1} b \otimes c &\text{otherwise}.
\end{cases}
\ea
\]

\een
\end{lemma}

\begin{proof}
To prove part (a), notice that 
when $i\neq \bar 1$, or when $i=\bar 1$ and the $\bar 1$-statistics are all $-\infty$ at both $b$ and $c$, the identity follows immediately from $\weight(b\otimes c)=\weight(b)+\weight(c)$.
In the three remaining cases, one has
$
 \weightindex{\bar 1}(b\otimes c) = \varphi_{\bar 1}(b\otimes c)-\varepsilon_{\bar 1}(b\otimes c)  $
 and inspecting \eqref{tf-eq1} and \eqref{tf-eq2} shows that this matches $ \weightindex{i}(b) +\weightindex{i}(c)$.
 
Part (b)
is clear from the definitions since $\varphi_{\bar 1}(b) =0\leq \varepsilon_{\bar 1}(b)$ and $\varphi_{\bar 1}(c) =0\leq \varepsilon_{\bar 1}(c)$. Part (c) holds by the same inequalities combined with Proposition~\ref{weight-sn-prop}(d).
\end{proof}

\begin{theorem}\label{tensor-thm0}
Fix $N \in \{1,2\}$ and suppose $\cB$, $\cC$, and $\cD$ are 
 $\sqrt[N]{\q_n}$-crystals. Then:
 \ben
 \item[(a)] The tensor product $\cB \otimes \cC$ is a $\sqrt[N]{\q_n}$-crystal. Moreover, if $\Psi: \cB\to \cB'$ and $\Phi : \cC\to\cC'$ are morphisms of $\sqrt[N]{\q_n}$-crystals
 then $\Psi\otimes \Phi$ is a morphism in the same category.
\item[(b)] The map $(b\otimes c)\otimes d \mapsto b\otimes(c\otimes d)$ is an isomorphism
$(\cB\otimes\cC)\otimes\cD \xrightarrow{\sim} \cB\otimes(\cC\otimes\cD).$

\item[(c)] The categories of $\q_n$- and $\sqqn$-crystals  are both monoidal with unit  object  $\cT_0$.
\een
\end{theorem}

\begin{proof}
It is clear from the definitions that 
  axiom (Q3) in Definition~\ref{quasicrystal-def} holds for $\cB\otimes \cC$
since it holds for the factors.
If we forget all $\bar 1$-indexed operators and statistics,
then   queer crystals become $\gl_n$- or $\sqgln$-crystals as defined in \cite{MS}, and our tensor product becomes an instance of \cite[Def.~2.18]{MS}. 
\cite[Props.~2.20 and 2.21]{MS} establish the analogue of the current result
for that setting.

Thus, to prove (a), we just need to check the conditions in Definition~\ref{quasicrystal-def} and Proposition~\ref{G-prop}
imposed on $e_{\bar 1}$, $f_{\bar 1}$, $\varepsilon_{\bar 1}$, and $\varphi_{\bar 1}$ for $\cB\otimes \cC$. Then, to prove (b), we just need to show that 
the same maps commute with or are preserved by $(b\otimes c)\otimes d \mapsto b\otimes(c\otimes d)$.

We begin with (a). Since $\weightindex{\bar 1}$ takes integer values on $\cB$ and $\cC$ and
 is constant on $\bar 1$-strings,
it follows that $\varepsilon_{\bar 1}$ and $\varphi_{\bar 1}$ take values in $\ZZ\sqcup\{-\infty\}$ on $\cB\otimes \cC$ and are constant on $\bar 1$-strings. The defining formulas show that $e_{\bar 1}$ and $f_{\bar 1}$ are partial inverses on $\cB\otimes \cC$
 and that (G3) holds in Proposition~\ref{G-prop}. We conclude that $\cB\otimes \cC$ is a $\sqrt[N]{\q_n}$-crystal.
If
$\Psi: \cB\to \cB'$ and $\Phi : \cC\to\cC'$ are $\sqrt[N]{\q_n}$-crystal morphisms then
the conditions in Definition~\ref{morphism-def} clearly
hold for $\Psi\otimes \Phi$. When $N=2$, the extra morphism conditions
in Definition~\ref{sq-crystal-def} hold for $\Psi\otimes \Phi$
since successive $i$-indexed crystal operators act on $b\otimes c$ either twice on one factor or once on each factor.

For part (b), fix $b\in \cB$, $c \in \cC$, and $d\in \cD$. Using Lemma~\ref{tensor-lem}, it is easy to check that 
\[
\varepsilon_{\bar 1}((b\otimes c)\otimes d) =
\varepsilon_{\bar 1}(b\otimes (c\otimes d))
\quand
\varphi_{\bar 1}((b\otimes c)\otimes d) =
\varphi_{\bar 1}(b\otimes (c\otimes d))
.
\]
Similarly, using \eqref{weight-i-eq}, one checks that the factor on which
 $e_{\bar 1}$ and $f_{\bar 1}$ 
both act is the same for $((b\otimes c)\otimes d)$ and $(b\otimes (c\otimes d))$. This completes the proof of (b).
Part (c) is straightforward.
%
%
%
\end{proof}

\begin{example}\label{R-ex}
For each $\lambda\in  \ZZ^n$, let $
\cR^\vee_{\lambda} = \{r^\vee_{\lambda}\}
$
be the one-element queer crystal
with
\[
\weight(r^\vee_\lambda) = \lambda,
\quad
e_i r^\vee_\lambda=f_ir^\vee_\lambda=\zero,
\quad
\varepsilon_i(r^\vee_\lambda)= 0,
\quand
 \varphi_i(r^\vee_\lambda) = \bigl\langle \lambda, \alpha^\vee_i\bigr\rangle
\quad\text{for all }i \in I.\]
Then we have 
$\cR^\vee_\lambda \cong \cT_\lambda \otimes \one$ as $\q_n$- or $\sqqn$-crystals.
\end{example}

\begin{example}
These are the crystal graphs of the $\q_3$-crystal $\BB_3\otimes \BB_3$ and
$\sqrt{\q_2}$-crystal $\SS_2\otimes \SS_2$:
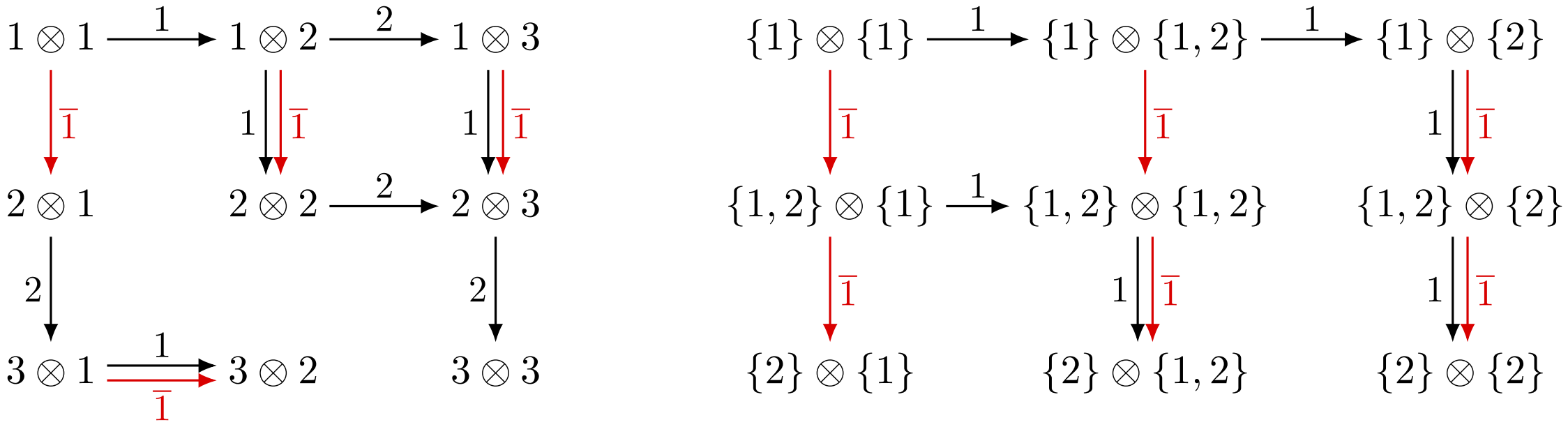
\[
\begin{tikzpicture}[
    x=60pt,y=45pt,baseline=(B22.base),
    vertex/.style={inner xsep=3pt,inner ysep=3pt,
                   text height=8pt,text depth=2.5pt,outer sep=0pt},
    edge label/.style={font=\small,inner sep=2pt},
    even/.style={-{Latex[length=5pt,width=4pt]},line width=.6pt,
                 nodes={edge label}},
    odd/.style={even,red!85!black}
  ]
  \node[vertex] (B11) at (0,2) {$1\otimes 1$};
  \node[vertex] (B12) at (1,2) {$1\otimes 2$};
  \node[vertex] (B13) at (2,2) {$1\otimes 3$};
  \node[vertex] (B21) at (0,1) {$2\otimes 1$};
  \node[vertex] (B22) at (1,1) {$2\otimes 2$};
  \node[vertex] (B23) at (2,1) {$2\otimes 3$};
  \node[vertex] (B31) at (0,0) {$3\otimes 1$};
  \node[vertex] (B32) at (1,0) {$3\otimes 2$};
  \node[vertex] (B33) at (2,0) {$3\otimes 3$};

  \draw[even] (B11) -- node[above] {$1$} (B12);
  \draw[even] (B12) -- node[above] {$2$} (B13);
  \draw[odd]  (B11) -- node[right] {$\overline{1}$} (B21);
  \draw[even] (B22) -- node[above] {$2$} (B23);
  \draw[even] (B21) -- node[left]  {$2$} (B31);
  \draw[even] (B23) -- node[left]  {$2$} (B33);

  \foreach \a/\b in {B12/B22,B13/B23}{
    \draw[even] ([xshift=-2pt]\a.south) -- node[left]  {$1$} ([xshift=-2pt]\b.north);
    \draw[odd]  ([xshift= 2pt]\a.south) -- node[right] {$\overline{1}$} ([xshift= 2pt]\b.north);
  }
  \draw[even] ([yshift= 2pt]B31.east) -- node[above] {$1$} ([yshift= 2pt]B32.west);
  \draw[odd]  ([yshift=-2pt]B31.east) -- node[below] {$\overline{1}$} ([yshift=-2pt]B32.west);
\end{tikzpicture}
\qquad\qquad
\begin{tikzpicture}[
    x=85pt,y=45pt,baseline=(Smm.base),
    vertex/.style={inner xsep=3pt,inner ysep=3pt,
                   text height=8pt,text depth=2.5pt,outer sep=0pt},
    edge label/.style={font=\small,inner sep=2pt},
    even/.style={-{Latex[length=5pt,width=4pt]},line width=.6pt,
                 nodes={edge label}},
    odd/.style={even,red!85!black}
  ]
  \node[vertex] (S11) at (0,2) {$\{1\}\otimes\{1\}$};
  \node[vertex] (S1m) at (1,2) {$\{1\}\otimes\{1,2\}$};
  \node[vertex] (S12) at (2,2) {$\{1\}\otimes\{2\}$};
  \node[vertex] (Sm1) at (0,1) {$\{1,2\}\otimes\{1\}$};
  \node[vertex] (Smm) at (1,1) {$\{1,2\}\otimes\{1,2\}$};
  \node[vertex] (Sm2) at (2,1) {$\{1,2\}\otimes\{2\}$};
  \node[vertex] (S21) at (0,0) {$\{2\}\otimes\{1\}$};
  \node[vertex] (S2m) at (1,0) {$\{2\}\otimes\{1,2\}$};
  \node[vertex] (S22) at (2,0) {$\{2\}\otimes\{2\}$};

  \draw[even] (S11) -- node[above] {$1$} (S1m);
  \draw[even] (S1m) -- node[above] {$1$} (S12);
  \draw[even] (Sm1) -- node[above] {$1$} (Smm);
  \draw[odd]  (S11) -- node[right] {$\overline{1}$} (Sm1);
  \draw[odd]  (Sm1) -- node[right] {$\overline{1}$} (S21);
  \draw[odd]  (S1m) -- node[right] {$\overline{1}$} (Smm);

  \foreach \a/\b in {S12/Sm2,Smm/S2m,Sm2/S22}{
    \draw[even] ([xshift=-2pt]\a.south) -- node[left]  {$1$} ([xshift=-2pt]\b.north);
    \draw[odd]  ([xshift= 2pt]\a.south) -- node[right] {$\overline{1}$} ([xshift= 2pt]\b.north);
  }
\end{tikzpicture}%
\]
\end{example}

\begin{theorem}\label{tensor-thm}
Suppose $N \in \{1,2\}$ and $\cB$ and $\cC$ are 
 $\sqrt[N]{\q_n}$-crystals.
 \ben
 \item[(a)]  If $\cB$, $\cC$  are  quasi-regular then $\cB\otimes \cC$ is quasi-regular.
 
 \item[(b)]  If $\cB$, $\cC$  are  upper regular 
 and $\varphi_i(c)\geq 0$ for all $i \in \Ieven$ and $c \in \cC$ then $\cB\otimes \cC$ is upper regular.

 \item[(c)]  If $\cB$, $\cC$  are  lower regular 
 and $\varepsilon_i(b)\geq 0$ for all $i \in \Ieven$ and $b\in \cB$ then $\cB\otimes \cC$ is lower regular.
 
  \item[(d)] If $\cB$, $\cC$ are regular then $\cB\otimes \cC$ is regular.
 \een
In particular, the categories of regular $\q_n$- and $\sqqn$-crystals  are both monoidal with unit  object   $\one$.
 \end{theorem}

\begin{proof}
Suppose $\cB$ and $\cC$ are both quasi-regular.
Then (R1) holds for $\cB\otimes \cC$ by Lemma~\ref{tensor-lem}(b),
which also implies via Lemma~\ref{sn-lem}(a) that (R2) holds.
Hence $\cB\otimes\cC$ is also quasi-regular.

Assume the conditions in part (b) hold.
Axiom (U2) in Definition~\ref{sn-def} is clear for $\cB\otimes \cC$ from Lemma~\ref{tensor-lem}(b). Fix $i \in \Ieven$, $b\in \cB$, and $c\in \cC$.
 Since $\varphi_i(c)\geq0$, it follows from \eqref{tf-eq1} that
\[
\varepsilon_i(b\otimes c) =  
\varepsilon_i(c) + \max\bigl\{0, \varepsilon_i(b) - \varphi_i(c)\bigr\}
=\begin{cases} 
 \varepsilon_i(c)+\varepsilon_i(b) -\varphi_i(c)
& \text{if }\varepsilon_i(b) > \varphi_i(c)
\\
\varepsilon_i(c)
& \text{if }\varepsilon_i(b) \leq \varphi_i(c).
\end{cases}
\]
If $\varepsilon_i(b) > \varphi_i(c)\geq 0$ then this shows that $\varepsilon_i(b\otimes c)>0$ and we have $e_ib\neq \zero$ as $\cB$ is upper regular. In this case, it follows from the formula for $e_i$ in Definition~\ref{tensor-def} that
$e_i(b\otimes c) = (e_ib)\otimes c \neq \zero$.
If $\varepsilon_i(b) \leq \varphi_i(c)$ then 
it likewise follows that $e_i(b\otimes c)=\zero$ if and only if $e_ic=\zero$,
which holds precisely when $\varepsilon_i(b\otimes c)=\varepsilon_i(c)=0$ since $\cC$ is upper regular.
This confirms axiom (U1) in Definition~\ref{sn-def} for $\cB\otimes \cC$,
so the tensor product is upper regular.

The proof of part (c) is similar, and the rest of the theorem follows from (b) and (c).
\end{proof}

Upper and lower regular queer crystals are not closed under tensor products in general.

\begin{example}
Let $\cX_\pm = \{ b_\pm\}$ where $\weight(b_\pm) = \pm \alpha_1$.
Define
$e_ib_\pm =f_ib_\pm=\zero$ for all $i \in I$ and set $\varepsilon_{\bar 1}(b_\pm) =\varphi_{\bar1}(b_\pm)=0$. For each $i \in \Ieven$ let 
$ \varepsilon_i(b_-)= \varphi_i(b_+)=0$ along with 
\[ 
\varphi_i(b_-)=\varepsilon_i(b_+) = \langle \weight(b_-),\alpha_i^\vee\rangle =  -\langle \weight(b_+),\alpha_i^\vee\rangle
= \langle \e_2-\e_1,\e_i-\e_{i+1}\rangle 
.\]
Then $\cX_\pm$ is both a $\q_n$- and $\sqqn$-crystal,
and $\cX_-$ is upper regular while $\cX_+$ is  lower regular.
The queer crystal $\one$ is regular,
but in $ \one \otimes \cX_-$ we have 
\[ \varepsilon_1(\emptyset \otimes b_-) = 0 +\max\bigl\{ 0, 0- \langle \e_2-\e_1,\e_1-\e_2\rangle \bigr\} = 2\quad\text{while}\quad
e_1(\emptyset \otimes b_-)=\zero,
\]
and in $\cX_+\otimes \one$ we have 
\[ \varphi_1(  b_+\otimes \emptyset) = 0 +\max\bigl\{ 0, 0- \langle \e_2-\e_1,\e_1-\e_2\rangle \bigr\} = 2
\quad\text{while}\quad
f_1(  b_+\otimes \emptyset) =\zero.
\]
Thus $\one \otimes \cX_-$ is not upper regular and 
$\cX_+\otimes \one$ is not lower regular.
\end{example}

\subsection{Squaring functors}\label{squaring-sect}

There are two natural ``squaring'' functors from $\sqqn$-crystals
to $\q_n$-crystals, which motivate our notation.
Given a $\sqqn$-crystal $\cB$,
let $\sqF(\cB)$ be the same set of elements with the modified 
weight function, 
crystal operators,
 and crystal statistics 
 given by 
\be\label{sqF-eq}
\ba
\widehat\weight(b) = \sh(b),
\\
\phantom{e^{(2)}}
\ea
\qquad\quad
\ba
\widehat e_ib &= e_i^2b,
\\
\widehat f_ib &= f_i^2b,
\ea
\quad\qquad
\ba
\widehat\varepsilon_i(b) &= \lfloor \varepsilon_i(b)\rfloor,
\\
\widehat\varphi_i(b) &= \lfloor \varphi_i(b)\rfloor,
\ea
\ee
where we set $\lfloor -\infty\rfloor =-\infty$.
Notice that the floor function is unnecessary for $i=\bar1$.
Also define 
\[
\sqF_0(\cB) = \left\{ b \in \cB : \defect(b) = 0\right\}
\]
where the defect is computed using the original weight map $\weight : \cB\to\ZZ\oplus\ZZ^n$.
If $\Psi : \cB\to\cC$ is a $\sqqn$-crystal morphism, then let 
\[\sqF(\Psi):\sqF(\cB)\to\sqF(\cC)
\qquand
\sqF_0(\Psi):\sqF_0(\cB)\to\sqF_0(\cC)\]
be the maps given by restricting $\Psi$.

\begin{proposition}
Both $\sqF$ and $\sqF_0$ are functors from $\sqqn$-crystals to $\q_n$-crystals,
while $\sqF_0$ is a functor from (respectively, quasi / upper / lower) regular
$\sqqn$-crystals to (respectively, quasi / upper / lower) regular $\q_n$-crystals.
\end{proposition}

\begin{proof}
First suppose $\cB$ is a $\sqqn$-crystal. Then $\sqF(\cB)$ clearly satisfies 
the axioms in Definitions~\ref{quasicrystal-def} and \ref{crystal-def},
so gives a $\q_n$-crystal.
Suppose $\Psi : \cB\to \cC$ is a morphism of $\sqqn$-crystals.
Then $\sqF(\Psi)$ automatically satisfies (M1) in Definition~\ref{morphism-def}. 

To check (M2),
suppose $i \in I$ and $b \in \cB$ are such that $\Psi(b) \neq \zero$
and $\Psi(e_i^2b) \neq \zero$. Then by (M4) in Definition~\ref{sq-crystal-def}, we have $\Psi(e_ib)\neq \zero$ so 
 (M2) implies that
$e_i^2 \Psi(b) = e_i \Psi(e_ib) = \Psi(e_i^2b)$. 
Hence if $\sqF(\Psi)(b) \neq \zero$ and $\sqF(\Psi)(\widehat e_ib) \neq \zero$ then $\widehat e_i\sqF(\Psi)(b)=\sqF(\Psi)(\widehat e_ib)$ as needed.
Axiom (M3) in Definition~\ref{morphism-def} follows similarly.
Thus $\sqF(\Psi)$ is a morphism of $\q_n$-crystals, so $\sqF$ is a functor as it clearly is compatible with morphism composition and preserves identity morphisms.

Since $\sqF_0(\cB)$ is a full $\q_n$-subcrystal of $\sqF(\cB)$
and since crystal morphisms preserve defects, it follows
that $\sqF_0$ is also a functor from $\sqqn$-crystals to $\q_n$-crystals.
It remains to check that this functor preserves quasi / upper / lower regularity. To see this, first note that the inequality $0\leq \gap(b) \leq \defect(b)$ implies that $\varepsilon_{\bar 1}(b) = \langle \weight(b),\e_1+\e_2\rangle$ when $b$ has defect zero. In addition, if $b_0\xrightarrow{\bar 1}b_1 \xrightarrow{\bar 1}b_2$ is a nontrivial $\bar 1$-string, then   $\defect(b_1) =\defect(b_0) +1= \defect(b_2)+1$, so restricting to defect zero elements either removes $b_1$ or all three elements.
From these observations, checking that $\sqF_0$ preserves the relevant axioms in Definitions~\ref{quasi-regular-def} and \ref{sn-def} is straightforward.
\end{proof}

It does not generally hold that $\sqF(\cB\otimes \cC) \cong \sqF(\cB)\otimes \sqF(\cC)$. However:

\begin{proposition}\label{tensor-prop}
Suppose $\cB$ and $\cC$ are $\sqqn$-crystals whose elements all have nonnegative defects. Assume that each crystal satisfies at least one of the axioms (U1) or (L1) in Definition~\ref{sn-def}.
Then $\sqF_0(\cB\otimes \cC) = \sqF_0(\cB) \otimes \sqF_0(\cC)$
as $\q_n$-crystals.
 \end{proposition}
 
 \begin{proof}
 The nonnegative defect condition implies that 
 $\sqF_0(\cB\otimes \cC) = \sqF_0(\cB) \otimes \sqF_0(\cC)$ as sets.
 Fix $i \in \Ieven$.
 Since each crystal satisfies (U1) or (L1), the statistics $\varepsilon_i$ and $\varphi_i$ take only finite values on both crystals. 
 The same hypothesis implies that if an element $b$ of either crystal has defect zero,
 then $\varepsilon_i(b),\varphi_i(b) \in \ZZ$ since otherwise
 at least one of $e_i b$ or $f_i b$ would be nonzero with negative defect,
 which is impossible by the nonnegative defect condition.

Given these observations, it is clear from \eqref{tf-eq1} and \eqref{tf-eq2}
that $\varepsilon_i$ and $\varphi_i$ agree on
$\sqF_0(\cB\otimes \cC)$ and $ \sqF_0(\cB) \otimes \sqF_0(\cC)$,
and are in fact the same as the relevant statistics for $\cB\otimes \cC$
restricted to defect zero elements.
To show that the crystal operators indexed by $i \in \Ieven$ also agree on the two objects, it suffices to check that if $b \in \cB$ and $c \in \cC$ are elements with $\varepsilon_i(b),\varphi_i(c) \in \ZZ$ then 
\[
e_i^2(b\otimes c) =\begin{cases} 
e_i^2 b \otimes c &\text{if }\varepsilon_i(b) > \varphi_i(c) \\
b\otimes e_i^2 c &\text{if }\varepsilon_i(b) \leq \varphi_i(c)
\end{cases}
\quand
f_i^2(b\otimes c) =\begin{cases} 
f_i^2 b \otimes c &\text{if }\varepsilon_i(b) \geq \varphi_i(c) \\
b\otimes f_i^2 c &\text{if }\varepsilon_i(b) < \varphi_i(c).
\end{cases}
\]
This is straightforward using the $N=2$ case of Corollary~\ref{step-cor}.

Since $\varepsilon_{\bar 1}$ and $\varphi_{\bar 1}$ take only values in $\{-\infty\}\sqcup\ZZ$, 
\eqref{tf-eq1} and \eqref{tf-eq2} imply that they agree 
on
$\sqF_0(\cB\otimes \cC)$ and $ \sqF_0(\cB) \otimes \sqF_0(\cC)$
and
are again the same as the relevant statistics for $\cB\otimes \cC$
restricted to defect zero elements.
To verify the agreement of the $\bar 1$-indexed crystal operators, one merely needs to observe that if $b \in \cB$ and $c\in \cC$ then 
\[
e_{\bar 1}^2(b\otimes c) =\begin{cases} 
e_{\bar 1}^2 b \otimes c &\text{if }\varepsilon_{\bar 1}(b) > \varphi_{\bar 1}(c) \\b\otimes e_{\bar 1}^2 c &\text{if }\varepsilon_{\bar 1}(b) \leq \varphi_{\bar 1}(c)
\end{cases}
\quand
f_{\bar 1}^2(b\otimes c) =\begin{cases} 
f_{\bar 1}^2 b \otimes c &\text{if }\varepsilon_{\bar 1}(b) > \varphi_{\bar 1}(c) \\
b\otimes f_{\bar 1}^2 c &\text{if }\varepsilon_{\bar 1}(b) \leq \varphi_{\bar 1}(c)
\end{cases}
\]
since $\varepsilon_{\bar 1}$ and $\varphi_{\bar 1}$ are constant on $\bar 1$-strings. Hence,  $\sqF_0(\cB\otimes \cC) = \sqF_0(\cB) \otimes \sqF_0(\cC)$ as $\q_n$-crystals.
  \end{proof}

\begin{corollary}\label{sqF-cor}
Suppose $\cB$ is an upper or lower regular $\sqqn$-crystal
and $\cC$ is an upper or lower regular $\sqqn$-crystal. 
Then  $\sqF_0(\cB\otimes \cC) = \sqF_0(\cB) \otimes \sqF_0(\cC)$
 as $\q_n$-crystals.
 \end{corollary}

\section{Decomposition tableau crystals}

This section studies a particular family of $\sqqn$-crystals
provided by \defn{set-valued decomposition tableaux} of a fixed shape.
These crystals were first constructed in \cite{MT}, which left open several questions about their properties. We resolve some of these questions. For example, we prove that the crystals are 
connected (Theorem~\ref{connected-thm})
and have $K$-theoretic Schur $P$-functions as 
characters (Corollary~\ref{gp-char-cor}).
We also examine a square root generalization of the limit construction from \cite{SalScr} in Section~\ref{dir-sect}.

\subsection{Set-valued words}\label{svw-sect}

We continue to fix an integer $n\geq 2$. In this section
we also choose $m \in \NN$.
Recall the definition of the standard $\sqqn$-crystal $\SS_n$ 
from Example~\ref{SS-ex}. The tensor power $\SS_n^{\otimes m}$, interpreted as $\One$ when $m=0$,
is a regular $\sqqn$-crystal by Theorem~\ref{tensor-thm}.
Fix an element $S =S_1\otimes S_2\otimes \dots\otimes S_m\in \SS_n^{\otimes m}$. Each $S_i$ is a nonempty subset of $[n]$ and 
so we refer to such tensors as \defn{set-valued words}.

There are explicit formulas (primarily due to Yu \cite{Yu}; see also \cite{MT}) for the crystal operators and statistics on set-valued words, which we now review.
Fix an index $i \in [n-1]$.
 The \defn{$i$-word} of $S$ is the following word composed of ``$\ \{\ $'', ``$\ \}\ $'', and ``$\ -\ $''
characters concatenated together.
Read through the sets $S_j$ in $S$ from left to right.
Then:
\bei
\item Sets containing 
$i$ but not  $i+1$ contribute the single character ``$\ \}\ $''.

\item Sets containing 
$i+1$ but not  $i$ contribute the single character ``$\ \{\ $''.

\item Sets containing 
$i$ and  $i+1$ contribute the three characters ``$\ \}-\{\ $''.

\item Sets containing neither
$i$ nor  $i+1$ contribute the empty word.
\eei

\begin{example}
The element
\[S =\{2,3\}\otimes \{2\}\otimes \{2,3\}\otimes \{3,4\}\otimes \{1\}\otimes \{2\}\otimes \{1\}
\]
has 1-word ``\ $\{\ \{\ \{\ \}\ \{\ \}$\ '',
2-word ``\ $\}-\{\ \}\ \}-\{\ \{\ \}$\ '',
and  3-word ``\ $\}\ \}\ \}-\{$\ ''.
\end{example}

Following \cite{Yu},
we divide the $i$-word into disjoint equivalence classes. 
Ignore
the `` $-$ '' symbols and pair the parentheses `` $\{$ '' with `` $\}$ '' in the usual way. Then we require
that if a left parenthesis `` $\{$ '' is paired with a right parenthesis `` $\}$ '', then these two characters and
everything between them are in the same equivalence class.
We also require that for each `` $\}-\{$ '', these three characters are in the same equivalence class.
For the smallest equivalence relation with these properties,
the resulting equivalence classes
are contiguous sub-words
%
%
with four possible \defn{forms}:
\begin{enumerate}
\item[(a)] A \defn{null form}
has no unpaired `` $\{$ '' or `` $\}$ '' characters,
as in $\text{``$\ \{\ \{\ \}-\{\ \}\ \}-\{\ \}\ $''.}$

\item[(b)] A \defn{left form}
ends with an unpaired `` $\{$ '' and has no other unpaired parentheses, as in \[\text{`` $\{\ \{\ \}\ \}-\{$ ''.}\] 
This class is either `` $\{$ '' or `` $u-\{$ ''
where $u$ is a nonempty null form.

\item[(c)] A   \defn{right form} 
starts with an unpaired `` $\}$ '' and has no other unpaired parentheses,
as in \[\text{`` $\}-\{\ \}-\{\ \}$ ''.}\]
This class is either `` $\}$ '' or `` $\}-u$ ''
where $u$ is a nonempty null form.

\item[(d)] A \defn{combined form} 
starts with an unpaired `` $\}$ ''   and
ends with an unpaired `` $\{$ '' but has no other unpaired parentheses,
as in the example \[\text{`` $\}-\{\ \}-\{\ \{\ \}\ \}-\{$ ''.}\] 
This class is either `` $\}-\{$ '' or `` $\}-u-\{$ ''
where $u$ is a nonempty null form.
\end{enumerate}
We abbreviate the names of these forms as \defn{n-forms}, \defn{l-forms}, \defn{r-forms}, and \defn{c-forms}.
There is always at most one c-form in an $i$-word. If we ignore the n-forms then the $i$-word read left-to-right is a sequence of zero or more r-forms, followed by at most one c-form, followed by zero or more l-forms:
\[
\underbrace{\cdots\quad\}{\color{gray}-u}\quad \}{\color{gray}-u}\quad \}{\color{gray}-u} \quad \cdots}_{\text{zero or more r-forms}}
\qquad
\underbrace{\quad \}{\color{black}-}{\color{gray}u}{\color{gray}-}\{\quad }_{\text{optional  c-form}}
\qquad
\underbrace{\cdots\quad {\color{gray}u-}\{\quad {\color{gray}u-}\{ \quad {\color{gray}u-}\{ \quad \cdots}_{\text{zero or more l-forms}}
\]
where each $u$ is a null form and the gray parts of each form are optional.

Let $L\in\NN$,  $R \in \NN$, and $C\in\{0,1\}$ count the left, right, and combined forms in the $i$-word of $S$.

\begin{proposition}[\cite{Yu}]
\label{sv-e-def}
The element $e_iS \in\SS_n^{\otimes m}\sqcup \{\zero\}$ is obtained from $S$ as follows:
\begin{itemize}
\item[(a)]  If $C=L=0$ then $e_iS = \zero$.

\item[(b)] If $C=0<L$ then
add $i$ to the entry in $S$ giving
``$\ \{\ $'' at the start of the first l-form.

\item[(c)] If $C=1$
then remove $i+1$ from the entry in $S$ that gives the last
``$\ \}-\{\ $'' in the c-form.

\end{itemize}
Moreover, we have  $\varepsilon_i(S)= \frac{1}{2}\strE_i(S) = L+\frac{1}{2} C$.
\end{proposition}

There is a similar \defn{signature rule} for the lowering operators on $\SS_n^{\otimes m}$.

\begin{proposition}[\cite{Yu}]
\label{sv-f-def}
The element $f_iS \in\SS_n^{\otimes m}\sqcup \{\zero\}$ is obtained from $S$ as follows:
\begin{itemize}
\item[(a)]  If $R=C=0$ then $f_iS = \zero$.

\item[(b)] If $C=0<R$ then add $i+1$ to the  
entry in $S$ giving the
`` $\}$ '' at the end of the last r-form.

\item[(c)] If $C=1$  
then remove $i$ from the entry in $S$ that gives the first
``$\}-\{$'' in the c-form.

\end{itemize}
Moreover, we have  $\varphi_i(S) =\frac{1}{2}\strF_i(S)= R+\frac{1}{2}C$.
\end{proposition}

We can compute $e_{\bar 1}S$ and $f_{\bar 1}S$ more easily.

\begin{proposition}[\cite{MT}]\label{e1-prop}
Suppose we can find a  {minimal} index $j \in [m]$  with $\{1,2\}\cap S_j \neq \varnothing$.
\begin{itemize}
\item[(a)]  If $1 \notin S_{j}$ and $2\in S_{j}$ then $\strE_{\overline 1}(S)=2$ and one obtains $e_{\overline 1}S$ from $S$ by adding $1$ to $S_{j}$.

\item[(b)] If $1 \in S_{j}$ and $2 \in S_{j}$ then $\strE_{\overline 1}(S)=1$ and
one obtains $e_{\overline 1}S$ from $S$ by removing $2$ from $S_{j}$.

\end{itemize}
Outside these cases (e.g., when there is no such $j$) we have $\strE_{\overline1}(S)=0$ and $e_{\overline 1}S = \zero$. 
Similarly:
\begin{itemize}
\item[(c)]  If $1 \in S_{j}$ and $2\notin S_{j}$ then 
$\strF_{\overline1}(S) = 2$ and
one obtains $f_{\overline 1}S$ from $S$ by adding $2$ to $S_{j}$.

\item[(d)] If $1 \in S_{j}$ and $2 \in S_{j}$ then 
$\strF_{\overline1}(S) = 1$ and
one obtains $f_{\overline 1}S$ from $S$  by removing $1$ from $S_{j}$.
\end{itemize}
Outside these cases (e.g., when there is no such $j$) we have $\strF_{\overline1}(S)=0$ and $f_{\overline 1}S = \zero$.
\end{proposition}

The following statement is new since our statistics $\varepsilon_{\bar 1}$ and $\varphi_{\bar 1}$
were not considered in \cite{MT,Yu}.

\begin{proposition}\label{e1-prop2}
It holds that $\varepsilon_{\bar1}(S) = \#\{ j\in [m] : S_j \cap\{1,2\}\neq\varnothing\}$ and $\varphi_{\bar 1}(S)=0$.
\end{proposition}

\begin{proof}
This follows from Example~\ref{SS-ex}, which shows that
$\SS_n$ is regular, and Lemma~\ref{tensor-lem}.
\end{proof}

We can identify $\BB_n = \sqF_0(\SS_n)$ by the obvious isomorphism
sending $i \in [n]$ to $\{i\} \subseteq [n]$.
By Corollary~\ref{sqF-cor}, we may then also identify
$\BB_n^{\otimes m} = \sqF_0(\SS_n^{\otimes m}) = \sqF_0(\SS_n)^{\otimes m}$
by viewing the elements of $\BB_n^{\otimes m}$ as the set-valued words 
$S = S_1\otimes S_2\otimes \cdots \otimes S_m$ with $|S_j| = 1$ and $S_j \subseteq [n]$ for all $j \in [m]$. We adopt this convention for the rest of this section.

Gillespie, Hawkes, Poh, and Schilling \cite{GHPS} studied 
the regular $\q_n$-crystal structure on $\BB_n^{\otimes m}$.
Indeed, one can check that the crystal they studied coincides
with $\BB_n^{\otimes m}$ by comparing 
Propositions~\ref{sv-e-def}, \ref{sv-f-def}, and \ref{e1-prop} with \cite[Remarks~2.3 and 2.4]{GHPS}.
The results in \cite{GHPS} give explicit formulas for the extra crystal operators \eqref{sq-bar-i-eq} and \eqref{sq-bar-i-fq}.
 To formally distinguish the $\q_n$-crystal operators of $\BB_n^{\otimes m}$ from the $\sqqn$-crystal operators of $\SS_n^{\otimes m}$,
we denote the former operators as $E_i$ and $F_i$.

\begin{corollary}
\label{comparison-cor}
 Fix $i\in\bigl\{\overline{n-1},\dots,\bar2,\bar 1,1,2,\dots,n-1\bigr\}$.
 Let $S \in \BB_n^{\otimes m} \subseteq \SS_n^{\otimes m}$. Then:
\ben
\item[(a)] We always have $e_i^2 S =  E_i S$, and it holds that $e_i S = \zero$ if and only if $ E_i S=\zero$.
\item[(b)] We always have $f_i^2 S =  F_i S$, and it holds that $f_i S = \zero$ if and only if $ F_i S=\zero$.
\een
 \end{corollary}
 
 \begin{proof}
 First let $i\in \left\{\bar 1,1,2,\dots,n-1\right\}$.
The first claims in (a) and (b) 
hold by definition.
We therefore have $e_i S = \zero$ $\Rightarrow$ $ E_i S=\zero$
 and $f_i S = \zero$ $\Rightarrow$ $ F_i S=\zero$.
 The converse   holds because we can only have
$e_iS \neq \zero = e_i^2S$ (respectively, $f_iS \neq \zero = f_i^2S$)
if $\strE_i(S) = 1$ (respectively, $\strF_i(S) =1$), which is impossible if all $|S_j|=1$.

When $i \in [n-1]$ let $ \Sigma_i$ denote the $i$-string reversal operator for the crystal $\BB_n^{\otimes m}$.
It follows from what we have just shown that $ \sigma_i S =  \Sigma_i S$ when all $|S_j|=1$.
Parts (a) and (b) with $i \in \left\{\overline{n-1},\dots,\overline{2}\right\}$ follow immediately
from this observation combined with 
\cite[Lem.~2.2]{GHPS}.
 \end{proof}

\subsection{Highest weight elements}

Throughout this section, we fix an element $S =S_1\otimes S_2\otimes \dots\otimes S_m\in \SS_n^{\otimes m}$.
We say that $S$ is \defn{$J$-highest weight}
when $J$ is some set of indices if $e_iS=\zero$ for all $i \in J$.

Suppose $i \in \Ieven= [n-1]$. Then we see from Proposition~\ref{sv-e-def} that 
  $e_iS = \zero$ if and only if the $i$-word of $S$
with all null forms removed consists only of r-forms:
\[
\cdots\qquad\}{\color{gray}-u}\phantom{{\color{gray}-\{}}\qquad \}{\color{gray}-u}\phantom{{\color{gray}-\{}}\qquad \}{\color{gray}-u}\phantom{{\color{gray}-\{}} \qquad \cdots.
\]
This occurs precisely when the following condition holds:

\begin{lemma}\label{M-lem}
We have $e_iS=\zero$ if and only if
 the number of `` $\}$ '' characters to the right of any point in the $i$-word of $S$
is at least the number of `` $\{$ '' characters to the right of the same point.
\end{lemma}

Adding $i$ to any set $S_k$ adds $0$ or $1$ to the first number in the lemma and leaves the second number unchanged,
while
 removing $i+1$ from any set $S_k$ leaves the first number unchanged and subtracts $0$ or $1$ from the second 
number. We therefore conclude the following:

\begin{lemma}\label{remove-lem}
Fix $i \in [n-1]$ with $e_iS=\zero$. 
Choose another element $T=T_1\otimes T_2\otimes\cdots\otimes T_m \in \SS_n^{\otimes m}$.
\ben
\item[(a)]  If 
$T_k \cap \{i\} \supseteq S_k \cap \{i\}$ 
and 
$T_k \cap \{i+1\} = S_k \cap \{i+1\}$ for all $k \in [m]$
then $e_iT=\zero$.

\item[(b)] If 
$T_k \cap \{i\} = S_k \cap \{i\}$ 
and 
$T_k \cap \{i+1\} \subseteq S_k \cap \{i+1\}$ for all $k \in [m]$
then $e_iT=\zero$.
\een
Thus, if $T$ is formed from $S$ by adding $i$ to zero or more component sets $S_k$,
or if $T$ is formed from $S$ by removing $i+1$ from zero or more component sets $S_k$,
then $e_iT=\zero$.
\end{lemma}

Now assume $i \in [n-1]$ and $e_iS=\zero$. If $r$ is the number of r-forms in $S$ then $\sigma_i S=f_i^{2r}S$ and the $i$-word of this element with
all null forms removed consists only of l-forms:
\[
\cdots\qquad \phantom{{\color{gray}\}-}}{\color{gray}u-}\{\qquad \phantom{{\color{gray}\}-}}{\color{gray}u-}\{ \qquad \phantom{{\color{gray}\}-}}{\color{gray}u-}\{ \qquad \cdots.
\]
Let $a_1<a_2<\dots<a_r$ 
be the indices $a \in [m]$
such that $i \in S_a$ contributes an unmatched right parenthesis `` $\}$ '' to the $i$-word of $S$.
Then each of these unmatched parentheses belongs to a right form, and we let $b_1<b_2<\dots<b_r$
be the indices $b \in [m]$ of the sets $S_b$ contributing the last character to each of these forms.

\begin{lemma}\label{ab-lem}
If $i \in [n-1]$ and $e_iS=\zero$, then
$\sigma_i S$ is formed from $S$ by removing $i$ from each of $S_{a_1}$, $S_{a_2}$, \dots, $S_{a_r}$
and then adding $i+1$ to each of $S_{b_1}$, $S_{b_2}$, \dots, $S_{b_r}$.
\end{lemma}

\begin{proof}
The element $\sigma_i S$ is formed from $S$ by applying $f_i$
as many times as possible before reaching zero.
Each pair of successive applications of $f_i$ first adds $i+1$ to the end of  the current last right form (creating a combined form), and then removes $i$ from the start of that form. The two steps do not change the other right forms in the intermediate words. After $2r$ steps, there are no more right forms and we have formed $\sigma_i S$ in the way described.
\end{proof}

Combining the last two lemmas implies the following:

\begin{corollary}\label{e-sigma-cor}
Suppose $i,j \in[n-1]$ have $i<j$ and $e_{i}S=e_jS=\zero$. Then $e_i\sigma_jS= e_{j}\sigma_iS=\zero$.
\end{corollary}

\begin{proof}
In this case $\sigma_jS$ (using index $i$) and $\sigma_iS$ (using index $j$) are as in Lemma~\ref{remove-lem}.
\end{proof}

\begin{lemma}\label{sigma-sigma-lem}
If $1<i<n$ and $S$ is $[i]$-highest weight, then $\sigma_{i}\sigma_{i-1} S$ is $[i-1]$-highest weight.
\end{lemma}

\begin{proof}
In this case,
we know that $\sigma_{i-1} S $ is $\{1,2,\dots,i-2,i\}$-highest weight by Corollary~\ref{e-sigma-cor}, so 
the same result implies that $\sigma_{i}\sigma_{i-1} S$ 
is $[i-2]$-highest weight.

Suppose the $(i-1)$-word of $S$ has $r$ right forms and the $i$-word of $S$ has $s$ right forms.
By Lemma~\ref{ab-lem}, in the $(i-1)$-word of $\sigma_{i-1}S$, every right parenthesis `` $ \} $ '' is paired with a left parenthesis
and there are  $r$ unpaired left parentheses `` $\{$ '' that were not present in the $(i-1)$-word of $S$. 
Let $a_1<a_2<\dots<a_r$ be the indices of the sets in $\sigma_{i-1}S$ contributing these unpaired left parentheses.
Then the $i$-word of $\sigma_{i-1}S$ is formed from the $i$-word of $S$ by inserting $r$ right parentheses `` $\}$ ''
contributed by the sets in positions $a_1<a_2<\dots<a_r$.

If a word has only right forms and null forms, then each time we insert a new right parenthesis, one new unpaired `` $\}$ ''
will be created weakly to the right of the inserted position and the result will still have only right forms and null forms. 
Hence, the $i$-word of $\sigma_{i-1}S$ will have $r+s$ unpaired `` $\}$ '' characters in total,
and $r$ of these will be contributed by sets in certain positions $\tilde a_1 < \tilde a_2 <\dots <\tilde a_r$ with $a_j \leq \tilde a_j$ for all $j \in [r]$.

When we apply $\sigma_{i}$ to the $\{i\}$-highest weight element $\sigma_{i-1} S$, the number 
$i$ will be removed from every set contributing an unpaired `` $\}$ '' to the $i$-word of $\sigma_{i-1}S$.
This means that the $(i-1)$-word of $\sigma_{i}\sigma_{i-1} S$ is formed from the $(i-1)$-word of $\sigma_{i-1}S$ 
by removing $r+s$ different `` $\{$ '' characters, and at least $r$ of these removals will occur in positions weakly after
the $r$ unpaired `` $\{$ '' characters in the $(i-1)$-word of $\sigma_{i-1}S$. 
The resulting word thus satisfies the condition in Lemma~\ref{M-lem}, so  $\sigma_{i}\sigma_{i-1} S$ is $\{i-1\}$-highest weight as needed.
\end{proof}

Let $w(S)$ be the word formed by replacing each $S_i$ by its entries listed in increasing order; e.g.:  \[S=\{4,5\}\otimes \{3\}\otimes \{3,6\}\otimes \{1,2\}\otimes \{2\}\otimes \{2,3\}\quad\text{has}\quad w(S) =4533612223.\]
A word $w_1w_2\cdots w_l$ is a \defn{reverse lattice word}
if $\weight(w_iw_{i+1}w_{i+2}\cdots w_l)$ is a partition for each $i \in[l]$.
If $w$ is a word and $A$ is a set then let $w|_{A}$ be the subword formed from $w$ by omitting all letters not in $A$.

It is evident that $w(S)$ is a reverse lattice word if and only if the condition in Lemma~\ref{M-lem}
holds for all $i$. Thus, we recover the following observation from \cite{MT}:

\begin{lemma}[\cite{MT}]
\label{sv-highest-lem}
Assume $i \in [n-1]$.
 Then $S\in \SS_n^{\otimes m}$ is $[i]$-highest weight
if and only if $w(S)|_{[i+1]}$ is a reverse lattice word.
\end{lemma}

We say that $i\in[n]$ \defn{appears} in 
an element $b$ of a $\sqqn$-crystal if $\langle \weight(b), \e_i\rangle\neq 0$.
For $S \in \SS_n^{\otimes m}$ this occurs if and only if $i \in S_k$ for some $k \in [m]$.

\begin{corollary}
Let $i \in [n-1]$ and suppose $S\in \SS_n^{\otimes m}$ is $[i]$-highest weight.
If $ j \in [i+1]$ appears in $S$, then every number less than $j$ also appears in $S$ 
and there exists an increasing $j$-tuple
\[ \init_j(S) := (p_j, \dots , p_3,p_2,p_1) \in [m]^j\]
satisfying 
\ben
\item[(a)] $p_j = \min\{ t \in [m] : j \in S_t\}$, and 
\item[(b)] $p_{k-1} = \min\{ t \in [m] : t > p_k \text{ and }k-1 \in S_t\}$ for each $1<k\leq j$.
\een
\end{corollary}

 We refer to $\init_j(S)$ as  the \defn{initial $j$-sequence} of $S$.
This is the natural extension of \cite[Def.~2.8]{GHPS}.

\begin{proof}
Assume $j \in [i+1]$ appears in $S$. Then the set whose minimum gives $p_j$ is nonempty.
As $w(S)|_{[j]}$ is a reverse lattice word, 
it follows by induction   that the set whose minimum gives $p_k$ is nonempty for all $1\leq k\leq j$.
Thus every $k \in [j]$ appears in $S$ and $\init_j(S)$ is well-defined.
\end{proof}

 For the rest of this section, we assume the following hypotheses:
 \be
 \label{hyp-eq}
 i \in [n-1],\qquad \text{$S$ is $[i]$-highest weight},\qquand \text{$i+1$ appears in $S$}.
 \ee
Then we may define both initial sequences
\[
\init_{i+1}(S) = (q_{i+1} < q_i <\dots < q_3<q_2<q_1)
\quand
\init_{i}(S) = ( p_i <\dots < p_3<p_2<p_1).
\]
For each $j \in [i]$, we either have $p_j \leq q_{j+1}<q_j$ or $p_j=q_j > q_{i+1}$.
Moreover, if any $p_j=q_j$ then 
\[p_{j}=q_{j}<p_{j-1} = q_{j-1} < \dots < p_3=q_3 < p_2=q_2< p_1=q_1.\]
Thus, we have  $p_1 \leq q_2$ if and only if $p_j \neq q_{j}$ for all $j \in [i]$.

\begin{proposition}\label{main-prop}
Suppose \eqref{hyp-eq} holds
and $e_{\bar i}S = \zero$. Then $p_1 < q_2$, and consequently
\[
 p_j \neq q_j \text{ for all }j \in [i].
 \]
\end{proposition}

Before proving this result, it is useful to compare it with a similar statement in \cite{GHPS}.

\begin{proposition}[{\cite{GHPS}}] If  \eqref{hyp-eq} holds and all $|S_k|=1$,
then the following are equivalent:
\ben
\item[(a)] $e_{\bar i}S =\zero$.
\item[(b)]  $p_1 < q_2$.
\item[(c)] $p_j\neq q_j$ for all $j \in[i]$.
\een
\end{proposition}

\begin{proof}
If all $|S_k|=1$ then we never have $p_j=q_{j+1}$,
so parts (b) and (c) are equivalent. 
By Corollary~\ref{comparison-cor}, \cite[Prop.~2.9(a)]{GHPS} asserts that (a) and (c) are equivalent.
\end{proof}

In view of this property, it is natural to ask whether the converse 
 $p_1 < q_2$ $\Rightarrow$ $ e_{\bar i}S = \zero$ to Proposition~\ref{main-prop} holds when $S$ satisfies \eqref{hyp-eq}
 but has non-singleton entries.
 This is not the case.
 
\begin{example}
Let  $S = \{1\}\otimes \{1,2,3\}\otimes \{1\}\otimes\{2\}\otimes \{1\}$.
One has $e_{\bar 1} S=e_1S=e_2S = \zero$. However, 
\[ \init_2(S) = (p_2,p_1)= (2,3)\quand \init_{3}(S) = (2,4,5)\]
so for $i=2$ we have $ (p_2,p_1)= (2,3)$ and $ (q_3,q_2,q_1)=(2,4,5)$, and in particular $p_1<q_2$. But 
\[
\ba
e_{\bar 2}S &=  \sigma_1\sigma_2 e_{\bar 1}\sigma_2\sigma_1 \( \{1\}\otimes \{1,2,3\}\otimes \{1\}\otimes\{2\}\otimes \{1\}\) 
\\
&=  \sigma_1\sigma_2 e_{\bar 1}\sigma_2 \(\{2\}\otimes \{2,3\}\otimes \{1,2\}\otimes\{2\}\otimes \{1\}\)
\\
&=  \sigma_1\sigma_2 e_{\bar 1} \(\{3\}\otimes \{3\}\otimes \{1,2,3\}\otimes\{3\}\otimes \{1\}\)
\\
&=  \sigma_1\sigma_2   \(\{3\}\otimes \{3\}\otimes \{1,3\}\otimes\{3\}\otimes \{1\}\)
\\
&=  \sigma_1   \(\{2\}\otimes \{2\}\otimes \{1,2\}\otimes\{2\}\otimes \{1\}\)
=     \{1\}\otimes \{1,2\}\otimes \{1\}\otimes\{2\}\otimes \{1\} \neq \zero.
\ea
\]
 \end{example}

\begin{proof}[Proof of Proposition~\ref{main-prop}]
First assume $i=1$, so that $1$ and $2$ both appear in $S$.
Let $j \in [m]$ be minimal with $\{1,2\}\cap S_j\neq \varnothing$.
Since $e_{\bar 1}S=\zero$,  Proposition~\ref{e1-prop} 
implies that $2 \notin S_j$.
We therefore have $p_1 = j<q_2$ as desired.
 
Suppose $i>1$. Let $\tilde S = \sigma_{i} \sigma_{i-1} S$.  
By  Lemma~\ref{sigma-sigma-lem}, this element is $[i-1]$-highest weight and 
\[
\langle \weight(\tilde S), \e_i \rangle = \langle s_i s_{i-1} \weight(S),\e_i \rangle = \langle \weight(S),\e_{i+1}\rangle>0
\] so $i$ appears in $\tilde S$.  The initial $i$- and ($i-1$)-sequences of $\tilde S$ are therefore well-defined.
  We claim that there are integers $r_i<\dots<r_2<r_1$ such that 
  \be\label{main-claim}
  \init_{i-1}(\tilde S) = (p_{i-1},\dots,p_2,p_1), \quad
  \init_i(\tilde S) = (r_i, \dots,r_2,r_1),
\quand r_j \leq q_j\text{ for all }j\in[i].
  \ee
If we can prove this claim, then we may deduce the proposition as follows.
Since \[e_{\bar i} = \sigma_{i-1} \sigma_{i} e_{\overline{i-1}} \sigma_{i} \sigma_{i-1},\]
we have $e_{\overline{i-1}} \tilde S = \sigma_{i} \sigma_{i-1} e_{\bar i} S = \zero$.
As the hypotheses \eqref{hyp-eq} still hold when $S$ is replaced by $\tilde S$ and $i$ is replaced by $i-1$,
we may assume by induction on $i$ that $p_1 < r_2$. Then  $p_1 < q_2$ holds since $r_2\leq q_2$.
 
 To prove \eqref{main-claim},
 first observe that $\init_{i-1}(\tilde S) = \init_{i-1}(\sigma_{i-1}S)$ since applying $\sigma_i$ to $\sigma_{i-1}S$
 only acts to remove $i$ from certain tensor factors and add $i+1$ to others.
 Furthermore, it is clear from Lemma~\ref{ab-lem} that the index of the first tensor factor in $\sigma_{i-1}S$ that 
 contains $i-1$ is the same as the index of the first tensor factor in $S$ that both contains $i-1$
 and comes after a tensor factor containing $i$. Thus the first entry of $\init_{i-1}(\sigma_{i-1}S)$ is equal to $p_{i-1}$.
 Since the factors of $\sigma_{i-1}S$ and $S$ at any given position have the same intersections with $[i-2]$,
 we conclude that $\init_{i-1}(\tilde S) = \init_{i-1}(\sigma_{i-1}S) = (p_{i-1},\dots,p_2,p_1)$ as claimed.
 
 For the rest of \eqref{main-claim}, recall from Lemma~\ref{ab-lem}
 that $\sigma_{i-1}S$ is formed from $S$ by removing each $i-1$ that contributes an unpaired `` $\}$ '' to the $(i-1)$-word of $S$
 and then adding $i$ to certain tensor factors. 
 Thus, if we write $\init_{i+1}(\sigma_{i-1}S) = (\tilde q_{i+1}, \dots,\tilde q_2, \tilde q_1)$,
 then $\tilde q_{i+1} = q_{i+1}$ and $\tilde q_{i} \leq q_i$.
 Since the $i-1$ in position $q_{i-1}$ is not removed when $\sigma_{i-1}$ is applied to $S$
 as it contributes a paired `` $\}$ '' to the $(i-1)$-word,
 we also have $\tilde q_{i-1} \leq q_{i-1}$. Hence $\tilde q_j \leq q_j$ for all $j \in[i]$
 as the indices of tensor factors containing numbers less than $i-1$ are the same in $\sigma_{i-1}S$ and $S$ (and also in $\tilde S$).
   In particular, this shows that the sequence $\init_{i+1}(\sigma_{i-1}S)$ is well-defined although $\sigma_{i-1}S$ is not necessarily $[i]$-highest weight.
  
Similarly, we know that $\tilde S =\sigma_i\sigma_{i-1}S$ is formed from $\sigma_{i-1}S$
 by removing each $i$ that contributes an unpaired `` $\}$ '' to the $i$-word of $\sigma_{i-1}S$ and then adding $i+1$ to certain factors.
 The tensor factors of $\sigma_{i-1}S$ from which $i$ is removed cannot include the one at index $\tilde q_i$ as the `` $\}$ '' contributed by that factor is paired in the $i$-word  of $\sigma_{i-1}S$; on the other hand, these tensor factors must include all of the ones containing $i$ that are weakly before position $\tilde q_{i+1}$.
 Therefore,
  in $\tilde S$, the index $r_i$ of the first tensor factor containing $i$ must be equal to $\tilde q_i$. As the locations of all numbers 
  less than $i$ are the same in $\tilde S$ and $\sigma_{i-1}S$, we conclude that
 $r_j = \tilde q_j \leq q_j$ for all $j \in [i]$ as claimed. This completes the proof of \eqref{main-claim} and also of the proposition.
\end{proof}

\subsection{Decomposition tableaux}\label{dtab-sect}

The \defn{shifted diagram} of a strict partition $\lambda \in \NN^n$ is the set  
\[ 
\SD_\lambda = \{ (i,j) \in [n]\times \PP : i \leq j < \lambda_i + i\}.
\]
A \defn{shifted tableau} of shape $\lambda$ 
is a map $T : \SD_\lambda \to \PP$, written $(i,j)\mapsto T_{ij}$. 

Suppose $T$ is a shifted tableau whose rows read left-to-right 
are \defn{hook words}, meaning positive integer sequences $w_1w_2\cdots w_N$ 
with $ w_1 \geq w_2 \geq \dots \geq w_m < w_{m+1} < w_{m+2} <\dots <w_N$ for some $1\leq m \leq N$.
Let $\rho_i$ be row $i$ of $T$, and suppose there are exactly $k$ rows.
Following \cite{GJKKK,MT}, we define $T$ to be a   \defn{decomposition tableau} if for all $i \in [k-1]$, there is no subword of $\rho_{i+1} \rho_i$ longer than $\rho_i$ that is a hook word. Here, subwords do not need to be consecutive. Equivalently \cite[Prop.~2.3]{GJKKK}, a shifted tableau $T$ is a decomposition tableau precisely when
 none of the patterns 
\be\label{patterns-eq0}
 \ba \ytabb{\cdots & x & \cdots & y & \cdots & x & \cdots} \\[-12pt]\\
 \ytabb{\cdots & x & \cdots & y & \cdots & y & \cdots}
\ea
 \quad
 \ba
 \ytabb{\cdots & x &\cdots & z & \cdots &  y & \cdots}
 \\[-12pt]\\
 \ytabb{\cdots & y &\cdots & z & \cdots &  x & \cdots}
 \ea\quad\text{for }x<y<z
\ee
occur in a single row (as then the row is not a hook word)
and
 none of the patterns  
\be\label{patterns-eq1}
\ba \ytabb{
  \none & \none & \cdots & y \\
 \none & x  & \cdots & \   
 }
\quad
 \ytabb{
 \none & \cdots  & z & \cdots & y  \\
\ & \cdots & x & \cdots & \  \\
 }
 &\quad\text{for $x\leq y\leq z$}
 \ea
\ee
or
\be\label{patterns-eq2}
\ba
 \ytabb{
  \none & \cdots  &x \\
y & \cdots & z      
 }
 \quad
 \ytabb{
  \none & \cdots  &  & \cdots & x \\
\ & \cdots & y & \cdots & z  
 }&\quad\text{for }x<y<z
 \ea
\ee
occur in consecutive rows.
These tableaux are drawn in French notation,
so that row indices increase bottom-to-top and column indices increase left-to-right. The leftmost boxes are on the main diagonal and the boxes $\ytabb{\cdots}$ with ellipses indicate zero or more intervening columns.
Let 
\[
\DTab_n(\lambda)=\Bigl\{\text{decomposition tableaux of shape $\lambda$ with all entries in $[n]$}\Bigr\}
\]
and define $\DTab(\lambda) = \bigcup_{n\geq 1} \DTab_n(\lambda)$.

 A \defn{set-valued decomposition tableau} of shape $\lambda$ is a map from $\SD_\lambda$ to finite nonempty subsets of $\PP$ whose distributions are all decomposition tableaux. 
 In this context, a \defn{distribution} means any shifted tableau formed by replacing each set assigned to a box in $\SD_\lambda$ by any of its elements.
 An example of a set-valued decomposition tableau of shape $\lambda=(3,2)$ for $n=5$ is
 \[
 \ytableausetup{boxsize = 0.75cm}
T=\begin{ytableau}
\none & 12 & 3 \\
45 & 3 & 234  
\end{ytableau},
\quad\text{whose 12 distributions include}\quad
\begin{ytableau}
\none & 1 & 3 \\
5 & 3 & 4  
\end{ytableau}
\quand
\begin{ytableau}
\none & 2 & 3 \\
4 & 3 & 2  
\end{ytableau}.
 \]
 Define 
\[
\SetDTab(\lambda)=\Bigl\{\text{set-valued decomposition tableaux of shape $\lambda$}\Bigr\}.
\]
Then let $\SetDTab_n(\lambda)$ be the set of $T \in \SetDTab(\lambda)$
whose entries are all subsets of $[n]$.
 This finite set has an interesting regular $\sqqn$-crystal structure first studied in \cite{MT}. That work left open a few basic questions about these crystals, which we wish to resolve here.
 
 First, let us explain how to define the crystal.
The \defn{reverse row reading word} 
of $T\in \SetDTab_n(\lambda)$
is the tensor product  
$\revrow(T) = S_1 \otimes S_2 \otimes \cdots \otimes S_{|\lambda|} \in \SS_n^{\otimes |\lambda|}$
where $S_1,S_2,\dots,S_{|\lambda|}$ is the sequence of sets obtained
by reading the rows of $T$ from right to left, starting with the bottom row in French notation.
Also let $\weight(T) \in \ZZ\oplus \ZZ^n$ be the vector
\be\label{t-weight-eq}\textstyle
\weight(T) = |\lambda| \e_0+ \sum_{i=1}^n w_i (\e_i - \e_0)
\ee
when $T$ has shape $\lambda$,
where
 $w_i$ is the number of boxes of $T$ containing $i$.
 Our example has 
 \[\revrow(T) = \{2,3,4\}\otimes \{3\}\otimes \{4,5\}\otimes \{3\}\otimes \{1,2\}
\] and $ \weight(T) = \e_1 + 2 \e_2 + 3\e_3 +2\e_4 + \e_5 - 4\e_0.
 $

\begin{theorem}[{\cite[Thm.~4.18]{MT}}]
Let $\lambda \in \NN^n$ be a strict partition.
Then there is a unique $\sqqn$-crystal structure on $\SetDTab_n(\lambda)$ for which $\revrow : \SetDTab_n(\lambda) \to \SS_n^{\otimes|\lambda|}$ is a strict embedding.
This crystal is regular and its weight function has the formula \eqref{t-weight-eq}.
\end{theorem}

We identify $\DTab_n(\lambda)$ with $\sqF_0(\SetDTab_n(\lambda))$.
This $\q_n$-crystal of decomposition tableaux was first constructed in \cite[Thm.~2.5]{GJKKK}. Notice that the ordinary row reading word is used in the cited result rather than $\revrow$, since \cite{GJKKK} adopts the ``Kashiwara convention'' for tensor products, which flips the order of factors compared to Definition~\ref{tensor-def}.

The result \cite[Prop.~4.23]{MT} identifies a particular  highest weight element  $\Thighest_\lambda\in \SetDTab_n(\lambda)$.
This tableau is known \cite[Thm.~2.5(b)]{GJKKK} to be the unique highest weight element of $\DTab_n(\lambda)$ and our goal here is to show that this property extends to $\SetDTab_n(\lambda)$. By Theorem~\ref{sn-thm}, this will imply that 
the $\sqqn$-crystal $\SetDTab_n(\lambda)$ is connected.
 It may be helpful to see an example of $\Thighest_\lambda$ before considering the formal definition.
 
 \begin{example}If $\lambda = (6,4,2,1)$ and $n\geq 4$ then
\[\Thighest_{\lambda} = \ytab{
\none & \none & \none & 1 \\
\none & \none & 2 & 1 \\ 
\none & 3 & 2 & 1 & 1 \\
4 & 3 & 2 & 2 & 1 & 1
}
.\]
Left-justifying the rows gives the (unshifted) tableau
\[
\ytab{
1 \\
 2 & 1 \\ 
 3 & 2 & 1 & 1 \\
4 & 3 & 2 & 2 & 1 & 1
}
\]
in which the entry in position $(i,j)$ is just the number of boxes weakly above row $i$ in column $j$,
or equivalently the number of parts of the truncated partition $(\lambda_i,\lambda_{i+1}, \lambda_{i+2},\dots)$ that are at least $j$.
\end{example}

Now for the precise definition: if $\lambda$ is a strict partition, then 
$\Thighest_\lambda$ is the set-valued decomposition tableau of shape $\lambda$ 
that, for each $i\geq 1$, has entry $\{i\}$ in all boxes in its $i$th border strip
\be
\SD_\lambda^{(i)} := \Bigl\{ (x,y)  : (x+i,y+i)\notin \SD_\lambda\text{ but }(x+j,y+j) \in \SD_\lambda\text{ for all }0\leq j <i\Bigr\}.
\ee
This set is nonempty if and only if $i \in [k]$ where $k$ is the number of  parts in $\lambda$, and then
\[
\SD_\lambda = \SD_\lambda^{(1)} \sqcup \SD_\lambda^{(2)} \sqcup \cdots \sqcup \SD_\lambda^{(k)}.
\]
We note the following observation for future reference:

\begin{proposition}\label{highest-entry-prop}
Let $ \lambda$ be a strict partition with $k$   parts. 
The number of positions in the $j$th row of $\SD_\lambda^{(i)}$ is $\lambda_{i+j-1} - \lambda_{i+j}$.
Suppose $1\leq i \leq k$ and $1\leq j \leq \lambda_i$.
Then the unique entry in position $(i,i+j-1)$ of $\Thighest_{\lambda}$ is 
the number of parts of $(\lambda_i,\lambda_{i+1}, \lambda_{i+2},\dots)$ that are at least $j$.
\end{proposition}

Assume $\lambda $  is nonempty 
and $T \in \SetDTab_n(\lambda)$ is $[n-1]$-highest weight.
Let 
\[S = \revrow(T) \in \SS_n^{\otimes|\lambda|}.\]
Then $w( S)$ is a reverse lattice word so if $i \in [n-1]$ and $i+1$ appears in $T$, then $i$ must also appear.
As any sequence of numbers
chosen from successive entries on the main diagonal of $T$ is strictly decreasing, 
the numbers appearing in $T$ are exactly $1,2,3,\dots,N$ for some $0<\ell(\lambda)\leq N \leq n$.
Let \[p_j^{(i)} \in \{1,2,\dots,|\lambda|\}
\quad\text{for $1\leq j\leq i \leq N$}
\]  be the numbers in the initial sequences
\be\label{init-T-eq}
\init_i( S ) = \init_i(\revrow(T)) = \( p_i^{(i)} < p_{i-1}^{(i)} < \dots < p_2^{(i)} < p_1^{(i)}\).
\ee

\begin{lemma}\label{last-lem}
Let $0\neq \lambda \in \NN^n$ be a strict partition and suppose $T \in \SetDTab_n(\lambda)$ is $[n-1]$-highest weight with largest entry $N$. 
Assume, in terms of the notation \eqref{init-T-eq}, that $p_1^{(i)} < p_2^{(i+1)}$ for all $i \in [N-1]$. Then $T = \Thighest_\lambda.$
\end{lemma}

\begin{proof}
 If $N=1$ then the set-valued decomposition tableau $T$ has all entries equal to $\{1\}$. This is only possible if $\SD_\lambda$ has just one row, and then $T= \Thighest_\lambda$. Thus, we may also assume $N>1$.

Recall that having $p_1^{(i)} < p_2^{(i+1)}$ for all $i \in [N-1]$ implies that $p_j^{(i)} \neq p_j^{(i+1)}$ for all $1\leq j \leq i < N$.
Thus, the first tensor factor of $S = \revrow(T)$ containing some $i \in [N-1]$ can never 
occur after the first tensor factor containing $i+1$, as then we would have $p_i^{(i)}  = p_i^{(i+1)}$.

It follows that $1 \in S_1$. As $p_1^{(1)} < p_2^{(2)}$, we 
then must have $2 \notin S_1$, and it follows in turn that no number greater than $2$ can occur in $S_1$ either. 
Thus $S_1 = \{1\}$.
For finite nonempty sets $A,B\subset \ZZ$, we write $A\preceq B$ to indicate that $\max(A) \leq \min(B)$.
Since every distribution of the first row of $T$ is a hook word,
we must therefore have  $ S_1 \preceq S_2 \preceq \dots \preceq S_{\lambda_1}$.
Any number in a diagonal box of $T$ is a strict upper bound for all numbers appearing in any later rows,
so we must also have $N \in S_{\lambda_1}$. Then, reusing the observation at the end of the previous paragraph,
we deduce that each of $1,2,\dots,N$ must appear in $S_j$ for some $j \in [\lambda_1]$.

In view of these observations, if $\ell(\lambda)=1$ then $w(\revrow(T))=w(S)$ can only be a reverse lattice word 
if every set $S_k = \{1\}$, in which case $T = \Thighest_\lambda$ as desired.
Assume $\ell(\lambda)>1$, let $\mu = (\lambda_2,\lambda_3,\dots)$, and form $U \in \SetDTab_n(\mu)$ from $T$ by deleting the first row.
Then $w(\revrow(U))$ is a suffix of $w(\revrow(T))$ so $U$ is $[n-1]$-highest weight by Lemma~\ref{sv-highest-lem}.
The largest number in $U$ must be $N-1$, since this number is strictly less than $N$ but also not less than $N-1$ as $w(\revrow(T))$ is a reverse lattice word.
Define $q_j^{(i)}$ 
such that \[\init_i(\revrow(U)) = (q_i^{(i)} < \dots < q_2^{(i)} < q_1^{(i)}).\]  Then the conclusions of the previous paragraph imply that 
\[
q_j^{(i)} =  p_j^{(i+1)} - \lambda_1\quad \text{for all }1\leq j \leq i \leq N-1.
\]
Therefore $q_1^{(i)} < q_2^{(i+1)}$ for all $i \in [N-2]$ so we may assume by induction on $\ell(\lambda)$ that 
$U = \Thighest_\mu$. This implies that $N-1 = \ell(\mu)$, so $N = \ell(\lambda)$.

It remains only to show that $T$ has the same first row as $\Thighest_\lambda$.
Recall that every distribution of the first row of $T$ is weakly decreasing. Because 
the distributions of a set-valued decomposition tableau cannot have consecutive rows with the pattern
 \[
 \ytabb{
 \none & \cdots  & c & \cdots & b  \\
\ & \cdots & a & \cdots & \ 
 }
 \]
 where $a \leq b \leq c$,
 it follows that
 \ben
 \item[(a)] the positions in the first row of $T$ containing  $i \in [\ell(\lambda)]$
must be a consecutive subset of \[\SD_\lambda^{(i)}\sqcup\cdots \sqcup  \SD_\lambda^{(2)}\sqcup \SD_\lambda^{(1)}.\]
 \een
 On the other hand, for $w(\revrow(T))$ to be a reverse lattice word,
 \ben
 \item[(b)] each number $1 < i\leq  \ell(\lambda)$ must appear in at most $\lambda_{i}-\lambda_{i+1}$ boxes in the first row of $T$,
 \een
 since $i-1$ and $i$ respectively appear exactly $\lambda_{i}=\mu_{i-1}$ and $\lambda_{i+1}=\mu_i$ times in $U=\Thighest_\mu$.

 Let $\ell = \ell(\lambda)$. 
 Property (a) implies that the boxes in the first row of $T$ that are in the border strip $\SD_\lambda^{(\ell)}$ must all 
 have set-valued entry $\{\ell\}$,
 as smaller numbers are forbidden from appearing in these positions.
 By Proposition~\ref{highest-entry-prop}, the number of such boxes is $\lambda_{\ell}-\lambda_{\ell+1} = \lambda_\ell$,
 so by property (b) there are no other boxes in the first row of $T$ containing $\ell$.

Replacing $\ell$ by $\ell-1$ and  repeating the preceding argument shows that the next $\lambda_{\ell-1} - \lambda_\ell$
boxes in the first row of $T$ (which are the positions of $\SD_\lambda^{(\ell-1)}$ in the first row) all have set-valued entry $\{\ell - 1\}$
and are the only boxes in the first row containing $\ell-1$.
Continuing in this way, we conclude that the first row of $T$ has set-valued entry $\{i\}$ in each box of $\SD^{(i)}_\lambda$ for all $i$,
so $T = \Thighest_\lambda$.
\end{proof}

The following theorem resolves \cite[Conjs.~4.21 and 4.24]{MT}.

\begin{theorem}
\label{connected-thm}
 Let $\lambda$ be a strict partition with at most $n$ nonzero parts. 
\ben
\item[(a)] The $\sqqn$-crystal $\SetDTab_n(\lambda)$ is connected. 
\item[(b)]  $\Thighest_\lambda$
is the unique highest weight element of $\SetDTab_n(\lambda)$ in the sense of Definition~\ref{hw-def}.
\een
\end{theorem}

\begin{proof}
The result holds trivially if $\lambda$ is the empty partition.
Assume otherwise.
By Theorem~\ref{sn-thm}, each connected component of $\SetDTab_n(\lambda)$ has a 
 highest weight element $T$.
By Proposition~\ref{main-prop}, any such $T$ satisfies the hypotheses of Lemma~\ref{last-lem},
so  $T=\Thighest_\lambda$.
\end{proof}

\subsection{Marked shifted tableaux}\label{marked-sect}

Let $\lambda \in \NN^n$ be a strict partition. The character of $\SetDTab_n(\lambda)$ is 
\[
\textstyle
\ch(\SetDTab_n(\lambda)) = \sum_{T \in\SetDTab_n(\lambda)} \beta^{|T|-|\lambda|}x^T
\]
where if $a_i$ is the number of boxes of $T$ containing  $i$  then $x^T = \prod_{i=1}^n x_i^{a_i}$ and $|T| = \sum_{i=1}^n a_i$. Theorem~\ref{sn-char-thm} implies this is an element of the ring of $K$-supersymmetric polynomials $\Gamma_\beta$
as $\SetDTab_n(\lambda)$ is a finite regular $\sqqn$-crystal.

The ring $\Gamma_\beta$
has a distinguished basis of \defn{$K$-theoretic Schur $P$-polynomials} $\GP_\lambda(x_1,x_2,\dots,x_n)$
that are also indexed by strict partitions $\lambda \in \NN^n$ \cite[Thm.~3.1]{IK}.
The goal of this section is to prove that these
coincide with the characters $\ch(\SetDTab_n(\lambda))$, as predicted by Cho--Ikeda \cite[Conj.~3.2]{MT}.
We begin by reviewing a combinatorial definition of $\GP_\lambda$ from \cite{IK}.

For each $ i \in \PP$ we let $i' = i-\frac{1}{2}$ and refer to 
the non-integer elements of $\frac{1}{2}\PP=\{1'<1<2'<2<\dots\}$ as \defn{primed numbers}.
Conveniently, this notation gives 
\[ (i+1)' = i +1 - \tfrac{1}{2}  = i +\tfrac{1}{2} = i+1'.\]
A \defn{(semistandard) marked shifted tableau} of strict partition shape $\lambda$
is a map $ \SD_\lambda \to \frac{1}{2}\PP$
whose rows and columns are weakly increasing (left-to-right and bottom-to-top in French notation) such that no primed number is repeated in a row or present on the main diagonal and no unprimed number is repeated in a column.

 A \defn{set-valued marked shifted tableau} of shape $\lambda$ is a map from $\SD_\lambda$ to nonempty finite subsets of $\frac{1}{2}\PP $ whose distributions are all marked shifted tableaux. 
 An example of such a tableau with shape $\lambda=(3,2)$ for $n=5$ is
 \[
 \ytableausetup{boxsize = 0.75cm}
T=\begin{ytableau}
\none & 23 & 4'4 \\
1 & 12' & 3'4'  
\end{ytableau},
\quad\text{whose 16 distributions include}\quad
\begin{ytableau}
\none & 2 & 4' \\
1 & 2' & 4'  
\end{ytableau}
\quand
\begin{ytableau}
\none & 3 & 4 \\
1 & 1 & 3'  
\end{ytableau}.
 \]
 Let $\SetShTab_n(\lambda)$ be the family of all set-valued marked shifted tableaux of shape $\lambda$ with entries contained in $\{1'<1<\dots<n'<n\}$, and define $\SetShTab(\lambda) = \bigcup_{n\geq 1}\SetShTab_n(\lambda)$.
 
 \begin{definition}[{see \cite[Thm.~9.1]{IK}}]
 For each strict partition $\lambda$ let 
\[\textstyle
\GP_\lambda(x_1,x_2,\dots,x_n)=\sum_{T \in \SetShTab_n(\lambda)} \beta^{|T|-|\lambda|} x^T\quand
\GP_\lambda=\sum_{T \in \SetShTab(\lambda)} \beta^{|T|-|\lambda|} x^T
\]
where if $T \in \SetShTab(\lambda)$ then we set $x^T = \prod_{i\geq 1} x_i^{a_i+b_i}$ and $|T| = \sum_{i\geq 1}(a_i+b_i)$  with $a_i$ and $b_i$ counting the boxes of $T$ that contain $i$ and $i'$.
 \end{definition}
 
 \begin{example}
If $\lambda=(2)$ then $\SetShTab(\lambda)$ consists of all set-valued tableaux of the form $\ytab{A &B}$ for finite nonempty sets
$A\subset \PP$ and $B\subset \frac{1}{2}\PP$ with $\max(A) \leq \min(B)$. The set $\SetDTab(\lambda)$ consists of the tableaux $\ytab{A &B}$
where $A,B\subset \PP$ are arbitrary finite nonempty sets.
Constructing a weight-preserving bijection between these two families of set-valued tableaux is not a trivial exercise.
However, if we set $\GPdec_\lambda=\sum_{T\in \SetDTab(\lambda)} \beta^{|T|-|\lambda|} x^T$, then it is clear that
\[\GPdec_{(1)}=\GP_{(1)} \quand 
\GPdec_{(1)}\GPdec_{(1)}=\GPdec_{(2)}.
\]
It is known that $\GP_{(1)}\GP_{(1)} = \GP_{(2)}$ so we have $\GPdec_{(2)}= \GP_{(2)}$.
See \cite[Ex.~1.14]{MTY} for a crystal-theoretic proof that $\GPdec_{(m)}= \GP_{(m)}$ for all $m \in \PP$. \end{example}

 To prove that $\ch(\SetDTab_n(\lambda)) =\GP_\lambda(x_1,x_2,\dots,x_n)$, we will define a bijection \[\SetDTab(\lambda) \to \SetShTab(\lambda)\]
 that is weight-preserving in the sense that if $T \mapsto T'$ then $x^T = x^{T'}$. In fact, such a bijection is essentially given by the \defn{shifted Hecke insertion} algorithm from \cite{PP}, which is called \defn{orthogonal Hecke insertion} in \cite{Mins}.  
The reader can find a detailed description of this map in either reference. For our applications, it suffices just to recall  the map's key properties.
To state these, we need to review a few standard definitions.

A shifted tableau is \defn{increasing} if its rows and columns are strictly increasing and all of its entries are integers.
If $T$ is any shifted tableau then its \defn{row reading word} $\row(T)$ is the integer sequence formed by reading the rows of $T$ left-to-right, starting with the top row in French notation.

A {set-valued marked shifted tableau} $T$ is \defn{standard} if it is semistandard with
$x^T = x_1x_2\cdots x_{|T|}$.
If $T$ is such a tableau and $N=|T|$, then an integer $i \in [N-1]$ is a \defn{descent} of $T$ if either 
\ben
\item[(a)] $i$ and $i+1'$ both appear in $T$;
\item[(b)] $i$ and $i+1$ both appear in $T$ with $i$ in a strictly lower row (i.e., below $i+1$); or
\item[(c)] $i'$ and $i+1'$ both appear in $T$ with $i'$ in a strictly lower column (i.e., to the left of $i+1'$).
\een
Let $\Des(T) \subseteq [N-1]$ be the set of descents of $T$.
A \defn{standard marked shifted tableau} means a standard set-valued marked shifted tableau whose entries all have size one. A  \defn{standard shifted tableau}, finally, is a standard marked shifted tableau in which no primed numbers appear.

 \begin{example}
 We have $\row\left(\,\ytabc{0.6cm}{
\none & 3 & 4 \\
1 & 2 & 3 
}\,\right)= 34123$
and
 $\Des\left(\,\ytabc{0.6cm}{
\none & 56 & 8'9 \\
1 & 23' & 4'7'  
}\,\right)= \{2,3,6 \}$.
 \end{example}

Throughout this section, 
a \defn{word} means a finite sequence of positive integers $w=w_1w_2\cdots w_N$. Let $\ell(w) = N$. 
An integer $i \in [N-1]$ is a \defn{descent} of $w$ if $w_i>w_{i+1}$.
Let $\Des(w)$ be the set of descents of $w$.
A word $w$ with $\ell(w)=N$ is a \defn{permutation} if $\{w_1,w_2,\dots,w_N\} = [N]$. In this case, let $w^{-1}(i)$ be the index $j \in [N]$ with $w_j = i$ and define the inverse word $w^{-1} =  w^{-1}(1)w^{-1}(2)\cdots w^{-1}(N)$.
We identify the set of all $N$-letter permutations with the symmetric group $S_N$.

If $A$ is any set, then let $w|_A$ be the subword of $w$ formed by removing all letters not in $A$.
Similarly, when $T$ is a (set-valued/marked) shifted tableau and $k \in \NN$, let $T_{\leq k}$ be the tableau formed from $T$ by removing all numbers greater than $k$ and then deleting any empty boxes.

Write $\ssim$ for the equivalence relation on words generated by 
\be\label{approx-eq1}
\ba
ab\cdots &\ssim ba\cdots, \\
\phantom{\cdots}\ea
\qquad
\ba
\cdots bab \cdots &\ssim \cdots aba \cdots, \\
\phantom{\cdots}\ea
\qquad
\ba
 \cdots cab \cdots &\ssim \cdots acb \cdots,\\
 \cdots bca \cdots &\ssim \cdots bac \cdots,
 \ea
 \ee
 for any letters $a<b<c$. 
 Going across the first relation swaps the first two letters of a word.  The other relations alter 3 consecutive letters while leaving the rest of each word unchanged.
 Then let $\sapprox$ be the relation on words generated by $\ssim$ and the extra relation
 \be\label{approx-eq2}
 \cdots a \cdots  \sapprox \cdots aa \cdots
 \ee
that doubles any single letter $a$.
 These relations are denoted $\overset{\mathsf{O}}\sim$ and $\overset{\mathsf{O}}\approx$ in \cite[\S4.2]{Mins}. The second relation $\sapprox$ is called \defn{weak $K$-Knuth equivalence} in \cite{HKPWZZ}.

\begin{theorem}[\cite{HKPWZZ,Mins,Mbumps,PP}] 
\label{hecke-thm}
The shifted Hecke insertion algorithm $w \mapsto (\PSH(w),\QSH(w))$ specified in \cite[\S5.3]{PP} 
is 
a bijection from words to pairs $(P,Q)$,
where $P$ is an increasing shifted tableau and $Q$ is a standard set-valued marked shifted tableau of the same shape, such that 
\[ w\sapprox\row(P),\qquad   \ell(w) = |Q|,
\qquand \Des(w) = \Des(Q).\] This map has the following additional properties when $w$ is any word:
\ben
\item[(a)]  If $k \in [\ell(w)]$ then $\QSH(w_1w_2\cdots w_k) = \QSH(w)_{\leq k}$.

 \item[(b)] If $w$ has all distinct letters then 
 $w\ssim \row(\PSH(w))$ and 
 $\PSH(w|_{[k]}) = \PSH(w)_{\leq k}$ for all $k \in \NN$.
 
\item[(c)] If $v$ and $w$ are permutations then $v\ssim w$ if and only if
 $\PSH(v)=\PSH(w)$.

\item[(d)]  If $T$  is a standard shifted tableau then $\PSH(\row(T)) = T$.

\item[(e)] If $w$ is a permutation then $\PSH(w) = \QHM(w^{-1})$ and $\QSH(w) = \PHM(w^{-1})$ for the \defn{mixed insertion and recording tableaux} $\PHM$ and $\QHM$ specified in \cite[Def.~1.2]{Serrano}.
In this case $\PSH(w)$ and $\QSH(w)$ are both standard with $\PSH(w)$ unmarked. 

\een
\end{theorem}

\begin{proof}
The initial claims outside (a)-(e) are contained in 
\cite[Thm.~5.18]{PP} and \cite[Cor.~2.18 and Prop.~2.24]{HKPWZZ}
(see also \cite[Cors.~4.11, 4.14, and 4.15]{Mins}). 

Part (a) is clear from the definition of shifted Hecke insertion in \cite[\S5.3]{PP}.
For part (b), assume $w$ has all distinct letters.
Then $w$ is an \defn{involution word}
in the sense of \cite[Thm.~2.2]{Mins}, so
$w \ssim \row(\PSH(w))$ holds by \cite[Cor. 4.12]{Mins}.
The other claim that 
$\PSH(w|_{[k]}) = \PSH(w)_{\leq k}$ is clear by induction on 
$\ell(w)$ from the definition of  shifted Hecke insertion as a bumping process, where numbers are inserted into rows or columns in order to bump weakly larger numbers that are inserted into the next row or column. When $w$ has distinct letters, each inserted number replaces the number it bumps, which is always strictly larger.

Part (c) holds by  \cite[Thm.~3.31]{Mbumps}.
To prove (d), suppose $T$ is a standard shifted tableau. Then $T= \PSH(w)=\QSH(w)$ for some word $w$ of length $|T|$
since shifted Hecke insertion is a bijection. As $w\sapprox \row(T)$,
the word $w$ has the same letters as $\row(T)$, so both are permutations.  Therefore $w\ssim \row(T)$ by part (b), so $T=\PSH(w) = \PSH(\row(T))$ by part (c).
Part (e) is \cite[Lem.~5.2(c)]{Mbumps}.
\end{proof}

A \defn{decreasing biword} is a pair $(w,A)$ of words 
$w=w_1w_2\cdots w_N$ and $A=A_1A_2\cdots A_N$ of the same length,
such that $A_1\leq A_2 \leq \dots \leq A_N$ and $w_j > w_{j+1}$ for all $j \in [N-1]$ with $A_j=A_{j+1}$.
Given a biword $(w,A)$, define 
$\PSH(w,A) = \PSH(w)$
and then form $\wQSH(w,A)$ by the following procedure:
\ben
\item[(a)] For each $i \in [N]$, replace whichever of $i$ or $i'$ appears in $\QSH(w)$ by $A_i$ or $A_i'$, respectively.
\item[(b)] In the resulting tableau, reverse the primes on all numbers in boxes $(i,j)$ with $i\neq j$.
\een

\begin{example}\label{bij-ex1}
It holds that 
\[
\PSH(151542 53 3) = \ytabc{0.85cm}{\none & 4 & 5  \\ 1 & 2& 3}
\quand
\QSH(151542 53 3) = \ytabc{0.85cm}{\none & 5 & 89  \\ 1 & 23'4& 6'7}
\]
so we have
\[
\wQSH(151542 53 3,122 333 44 5) =
\ytabc{0.85cm}{\none & 3 & 4'5'  \\ 1 & 2'23'& 34'}.
\]
\end{example}

Finally, define $x^A = x_{A_1}x_{A_2}\cdots x_{A_N}$ when $(w,A)$ is a decreasing biword.

\begin{corollary} 
\label{psh-cor}
The map $(w,A) \mapsto (\PSH(w,A),\wQSH(w,A))$ 
is a bijection from decreasing biwords to pairs $(P,Q)$, where $P$ is an increasing shifted tableau and $Q$ is a semistandard set-valued marked shifted tableau
of the same shape, such that $x^Q = x^A$.
\end{corollary}

\begin{proof}
Suppose we have a bijective insertion algorithm $w\mapsto (P,Q)$ 
from words to shifted tableau pairs with $Q$ standard, 
such that  $w\mapsto Q$ is length- and descent-preserving. For the bijection in Theorem~\ref{hecke-thm}, 
the map in the corollary is a natural way of converting $w\mapsto (P,Q)$  to
a bijection 
from decreasing biwords to shifted tableau pairs in which the recording tableaux are semistandard. Below is a detailed explanation.

Fix $1\leq i\leq A_N$ and suppose $A_j =i$ precisely when $p<j \leq r$ for some $0\leq p \leq r \leq N$.
Set $Q_{i-1}= \QSH(w_1w_2\dots w_p)$ and $Q_i=\QSH(w_1w_2\dots w_r)$.
Theorem~\ref{hecke-thm} implies that $j \in \Des(Q_i)$ for all $p<j< r$, so there must exist $q$ with $p\leq q\leq r$ such that the  numbers $p+1,p+2,\dots,q,q+1',q+2',\dots, r'$ appear in $Q_i$,
and the rows (respectively, columns) containing the successive unprimed (respectively, primed) numbers must be strictly increasing.

Let $V_i$ be the set of $q-p$ boxes containing $p+1,p+2,\dots,q$ and let $H_i$ be the set of $r-q$ boxes containing $q+1',q+2',\dots,r'$ in $Q_i$.
We deduce from property (a) in Theorem~\ref{hecke-thm} that
\ben
\item[(a)] the set $V_i$ is a \defn{vertical strip} 
such that $V_i\cap \mathsf{shape}(Q_{i-1})$ is a subset of corner boxes in $Q_{i-1}$ and $V_i \cup \mathsf{shape}(Q_{i-1})$ is the shifted diagram of a strict partition $\mu$; and

 \item[(b)] the set $H_i$ is a \defn{horizontal strip} 
 disjoint from the main diagonal, such that $H_i\cap \SD_\mu$ is a subset of corner boxes in $\SD_\mu$ and $H_i \cup \SD_\mu=\text{shape}(Q_i)$.

\een
If $V_i$ has a box $(k,k)$ on the main diagonal, then let $\widetilde V_i = V_i \setminus\{(k,k)\}$ and $\widetilde H_i = H_i \sqcup\{(k,k)\}$.
Otherwise, set $\widetilde V_i = V_i$ and $\widetilde H_i = H_i$.
Then $\wQSH(w,A)$ is formed by placing $i'$ in each box of $\widetilde V_i$ and $i$ in each box of $\widetilde H_i$ for each $i=1,2,\dots,A_N$.

The resulting set-valued marked shifted tableau is evidently semistandard.
Moreover, one recovers $\QSH(w)$ from $\wQSH(w,A)$
by priming all diagonal entries, replacing all values of $i'$ from bottom to top by $p+1,p+2,\dots,q$, and then replacing all values of $i$ from left to right by $q+1',q+2',\dots,r'$, with $p,q,r$ depending on $i \in [A_N]$. 
This \defn{standardization} operation can be applied to any semistandard set-valued marked shifted tableau,
and it is easy to see that all such tableaux with standardization $\QSH(w)$
arise as $\wQSH(w,A)$ for some choice of $A$ that makes $(w,A)$ a decreasing biword. 
By Theorem~\ref{hecke-thm}, the described map is surjective.
Finally, it is clear that $x^{\wQSH(w,A)} = x^A$ so $\wQSH(w,A)$ uniquely determines $A$. The map is therefore also injective given Theorem~\ref{hecke-thm}.
\end{proof}

Fix a strict partition $\lambda$ and let $m=|\lambda|$.
Let $(i_1,j_1),(i_2,j_2),\dots,(i_m,j_m)$ be the positions of $\SD_\lambda$
listed in the row reading word order. For example, if $\lambda=(3,2)$ then we have 
\[
\barr{lllll} && (i_1,j_1)=(2,2), && (i_2,j_2) = (2,3), \\
(i_3,j_3)=(1,1),& & (i_4,j_4)=(1,2),& & (i_5,j_5)=(1,3),
\earr
\qquad\leftrightarrow\qquad
\SD_\lambda=\ytabb{\none & 1 & 2 \\ 3 &4& 5}.
\]
Given any set-valued shifted tableau $T$ of shape $\lambda$
(meaning a map from $\SD_\lambda$ to finite, nonempty subsets of positive integers), let 
$\word(T) = w^{(1)} w^{(2)} w^{(3)}\cdots 
$ and 
$\index(T) = 1^{\ell_1}2^{\ell_2}3^{\ell_3} \cdots
$
where \[
w^{(a)} = \sort_>\bigl( k \in [m] : a \in T_{i_kj_k}\bigr)
\qquand \ell_a = \ell\bigl(w^{(a)}\bigr)\qquad\text{for each $a \in \PP$.}\]
Notice that $\word(T)$ is a word of length $|T|$ whose letter set is exactly $[m]$. This word is a permutation if and only if all entries of $T$ have size one. Also, we have $x^T = x^{\index(T)}$.

This notation is sufficient to state this section's main result, though more is needed to prove it.

\begin{theorem}\label{gp-thm}
For all strict partitions $\lambda$, 
the map \[T \mapsto \wQSH(\word(T),\index(T))\] is a weight-preserving
bijection $\SetDTab(\lambda) \to \SetShTab(\lambda)$.
\end{theorem}

\begin{example}
For the shifted tableau of shape $\lambda=(3,2)$ given by\[
T = \ytabc{0.85cm}{
\none & 12 & 3 \\
45 & 3 & 234  
}
\quad\text{we have}\quad \word(T) = 1\ 51\ 542\ 53\ 3\quand \index(T) = 1\ 22\ 333\ 44\ 5.\]
Using Example~\ref{bij-ex1}, we see that 
\[
 \ytabc{0.85cm}{
\none & 12 & 3 \\
45 & 3 & 234  
} \mapsto \wQSH(151542 53 3,122 333 44 5) = \ytabc{0.85cm}{\none & 3 & 4'5'  \\ 1 & 2'23'& 34'}.
\]
The starting tableau is in $ \SetDTab_5(\lambda)$ and the result is in $\SetShTab_5(\lambda)$ for $\lambda=(3,2)$.
\end{example}

To prove the theorem, we will show that there is a standard shifted tableau $U_\lambda$ 
such that the set-valued shifted tableaux of shape $\lambda$ with  $\PSH(\word(T)) = U_\lambda$ are precisely those  $T \in \SetDTab(\lambda)$.
 The tableau $U_\lambda$ will turn out to be 
the \defn{special recording tableau} of shape $\lambda$
introduced by Serrano \cite[Def.~2.2]{Serrano}.

We require a few lemmas to accomplish this.
A \defn{permutation subword} of a word is a (not necessarily consecutive) subword that is itself a permutation.
If $w\in S_m $ for $m=|\lambda|$  then let $\tab_\lambda(w)$ be the shifted tableau with $a$ in box $(i_{w_a}, j_{w_a})$ for each $a \in [m]$. For example:
\[
\SD_\lambda=\ytabb{\none & 1 & 2 \\ 3 &4& 5} \quad\Rightarrow\quad
\tab_{(3,2)}(15423) = \ytabb{ \none & 1 & 4  \\ 5 & 3 & 2}.
\]
Notice that
$\tab_\lambda(w)$ is both the unique shifted tableau of shape $\lambda$ with 
$\row(\tab_\lambda(w)) = w^{-1}$, and the unique shifted tableau of shape $\lambda$ with
$\row(\tab_\lambda(w)) \in S_m$ and
 $ \word(\tab_\lambda(w)) = w$.

\begin{lemma}\label{cL-lem}
A set-valued shifted tableau $T$ of strict partition shape $\lambda$ 
belongs to $\SetDTab(\lambda)$ if and only if $\tab_\lambda(w) \in \DTab(\lambda)$ for all permutation subwords $w \in S_m$ of $\word(T)$ for $m=|\lambda|$.
\end{lemma}

\begin{proof}
The \defn{decomposition standardization} of a shifted tableau $T$ that has $a_i$ copies of $i$ is formed by replacing all $1$'s in the reverse reading word order by $1,2,\dots,a_1$, then all $2$'s in the reverse reading word order by $a_1+1,a_1+2,\dots,a_1+a_2$, and so on, so that all $i$'s are replaced in the reverse reading word order by $(a_1+\dots +a_{i-1}) +j$ for $j=1,2,\dots,a_i$. For example, this transforms
\[
\ytabb{ \none & 1 & 3  \\ 5 & 3 & 3}\mapsto \ytabb{ \none & 1 & 4  \\ 5 & 3 & 2}.\]
It is straightforward to check that $T$ is a decomposition tableau if and only if its decomposition standardization is as well. As $w$ ranges over all $m$-letter permutation subwords of $\word(T)$,
 $\tab_\lambda(w)$ ranges over the decomposition standardizations of all distributions of $T$, so the result follows.
\end{proof}

This suggests the following definition.

\begin{definition}
Given a strict partition $\lambda$ with $m=|\lambda|$,
let $\cL(\lambda) $ be the set of words  
with letter set $[m]$ 
whose permutation subwords $w \in S_m$  all have
 $\tab_\lambda(w) \in \DTab(\lambda)$.
\end{definition}

Since the words occurring as $\word(T)$ for some set-valued shifted tableau of shape $\lambda$ are precisely those with letter set $[m]$ for $m=|\lambda|$,
Lemma~\ref{cL-lem} implies the following.

\begin{corollary}
If $\lambda$ is a strict partition then $\cL(\lambda) = \{ \word(T) : T\in \SetDTab(\lambda)\}$.
\end{corollary}

If $u \in \cL(\lambda)$ is a permutation then necessarily $u \in S_m$ since its letter set is $[m]$. In this case, the only permutation subword $w \in S_m$ of $u$ is $w=u$ itself, so
\be\label{ppp-eq}
\cL(\lambda) \cap S_m = 
\bigl\{ w \in S_m : \tab_\lambda(w) \in \DTab(\lambda)\bigr\} 
.
\ee

\begin{lemma}[\cite{Serrano}] \label{U-lem}
Assume $\lambda$ is a strict partition with $m=|\lambda|$.
Then there is a standard shifted tableau $U_\lambda$ of shape $\lambda$ 
such that $\cL(\lambda) \cap S_m = \bigl\{ w \in S_m : \PSH(w) = U_\lambda \bigr\}$.
\end{lemma}

We attribute this key lemma
to Serrano as it is essentially a reformulation of results in \cite[\S2]{Serrano}.

\begin{proof}
For each strict partition $\lambda$, Serrano \cite[Def.~2.2]{Serrano}
introduces a \defn{special recording tableau} of shape $\lambda$, which is a standard shifted tableau that we denote as $U_\lambda$.
 The definition of a decomposition tableau in \cite{Serrano}
 differs from ours in how the hook word rows are specified: in \cite{Serrano} each row must be a strictly decreasing sequence followed by a weakly increasing sequence. 
 Combining \cite[Defs.~2.2, 2.4, and 2.7]{Serrano} with
\cite[Thm.~2.9 and Prop.~2.10]{Serrano} shows that an arbitrary word $w$ has $\QHM(w)=U_\lambda$ if and only if $w$ is the row reading word of a decomposition tableau (in this modified sense) of shape $\lambda$.
As the two versions of decomposition tableaux are equivalent when the entries are all distinct, we conclude by Theorem~\ref{hecke-thm}(e) that if $w$ is a permutation,
then $w^{-1}$ is the row reading word of a decomposition tableau of shape $\lambda$
if and only if $\PSH(w) = \QHM(w^{-1})=U_\lambda$.

Now assume $w \in S_m$ is a permutation. In
one direction, if $\PSH(w)= U_\lambda$ 
then   $\tab_\lambda(w)$  gives the unique shifted tableau of shape $\lambda$ with row reading word $w^{-1}$, so it must hold that $\tab_\lambda(w) \in \DTab(\lambda)$, whence   $w=\word(\tab_\lambda(w)) \in \cL(\lambda)$.
Conversely, if $w \in \cL(\lambda)$ then  $\tab_\lambda(w) \in \DTab(\lambda) $ by \eqref{ppp-eq}, so it must follow that $\PSH(w) = U_\lambda$ as $w^{-1} =\row(\tab_\lambda(w))$.
\end{proof}

\begin{remark}
Our applications do not require any precise description of $U_\lambda$.
For completeness, we include an example that illustrates the idea for this. When $\lambda = (12,8,7,5,3,2)$, one has
\[
U_\lambda=
\begin{ytableau}
\none&\none&\none&\none&\none&*(gray!25) {31}& *(gray!25){32}\\
\none&\none&\none&\none&22&23&*(gray!25){30}\\
\none&\none&\none&*(gray!25)14&*(gray!25)15&21&*(gray!25){29}&*(gray!25){33}\\
\none&\none&8&9&*(gray!25)13&20&24&*(gray!25){28}&*(gray!25){34}\\
\none&*(gray!25)4&*(gray!25)5&7&*(gray!25)12&*(gray!25)16&19&25&*(gray!25){27}\\
1&2&*(gray!25)3&6&10&*(gray!25)11&*(gray!25)17&18&*(gray!25){26}&*(gray!25){35} &*(gray!25){36}&*(gray!25){37}
\end{ytableau}.
\]
The white and gray colors divide the tableau into successive border strips. Within each strip, a sequence of consecutive numbers labels the leftmost cells from bottom to top, and then the remaining cells in row reading order. Numbering all cells in $\SD_\lambda$ from $1$ to $m=|\lambda|$ in this way, proceeding one border strip at a time from left-to-right, gives $U_\lambda$. Compare with \cite[Def.~2.2]{Serrano}.
\end{remark}

The following lemma 
is the most difficult technical step in our argument.

\begin{lemma}\label{approx-lem}
If $u,v$ are words with $u\sapprox v$ then $u \in \cL(\lambda)$ if and only if $v \in \cL(\lambda)$.
\end{lemma}

\begin{proof}
We may assume that $u$ and $v$ both have letter set $[m]$ and are connected by one of the five generating relations in \eqref{approx-eq1} or \eqref{approx-eq2}. 
Suppose $w\in S_m$ is a subword of $u$ with $\PSH(w) \neq U_\lambda$. We wish to find a subword $\tilde w \in S_m$ of $v$ that also has $\PSH(\tilde w) \neq U_\lambda$.
Notice that any permutation subword $\tilde w$ of $v$ with $w\ssim\tilde w$ has the desired property
by Theorem~\ref{hecke-thm}(c). If we can carry out this strategy, then it will follow from Lemma~\ref{U-lem} that  $v\notin \cL(\lambda)$ whenever $u \notin \cL(\lambda)$. The converse holds by symmetry.

If $w$ is also a subword of $v$ then there is nothing more to show.
Hence, we may assume that there are no choices of $w$ that give subwords of $v$.
This means that 
 $u$ and $v$ cannot be related by $\cdots aba\cdots \sapprox \cdots bab \cdots$ or $\cdots a\cdots \sapprox \cdots aa \cdots$ as then $u$ and $v$ have the same set of permutation subwords.
In turn, 
if $u$ and $v$ are related by an initial relation $ab\cdots \sapprox ba \cdots$
then we must have 
 $w_1w_2=u_1u_2$, in which case $\tilde w: =  w_2w_1w_3w_4\cdots w_m $ is a permutation subword of $v$ with  $w\ssim \tilde w$.
 
Finally, suppose $u$ and $v$ are related by one of the Knuth relations 
\be\label{knu-eq}
\cdots cab \cdots \sapprox \cdots acb \cdots\qquord
 \cdots bca \cdots \sapprox \cdots bac \cdots
 \ee
 for some $a<b<c$.
 Then $w$ must contain the instances of $a$ and $c$ swapped by the relation, and $\tab_\lambda(w)$ is not a decomposition tableau.

Let $\sigma \in S_m$ be the permutation subword of $u$ obtained from $w$ by moving its copy of $b$ to the relevant position displayed in \eqref{knu-eq}.
Then
 form $\tilde w$ and $\tilde \sigma$ by swapping $a$ and $c$ in $w$ and $\sigma$, respectively. These are both permutation subwords of $v$ with $\sigma \ssim \tilde \sigma$.
 It suffices to show that either $\tab_\lambda(\sigma) \notin \DTab(\lambda)$ or $\tab_\lambda(\tilde w) \notin \DTab(\lambda)$,
 as then either $\PSH(\tilde \sigma) = \PSH(\sigma) \neq U_\lambda$
 or $\PSH(\tilde w) \neq U_\lambda$ by Lemma~\ref{U-lem}.
 
Observe that  $\tab_\lambda(\tilde w)$ is formed 
 from $\tab_\lambda(w)$ by swapping the numbers in boxes $(i_a,j_a)$ and $(i_c,j_c)$ of $\SD_\lambda$, labeled in row reading order. The swapped numbers are consecutive integers. Thus, the relative order of the entries in any two boxes of $\tab_\lambda(\tilde w)$ is the same as in $\tab_\lambda(w)$, except if these boxes are $(i_a,j_a)$ and $(i_c,j_c)$.
 
 Since $\tab_\lambda(w)$ is not a decomposition tableau,
 it must contain one of the patterns in \eqref{patterns-eq0}, \eqref{patterns-eq1}, or \eqref{patterns-eq2}. 
 The two patterns on the left in \eqref{patterns-eq0} cannot occur since the entries of $\tab_\lambda(w)$ are all distinct. For the same reason, if a pattern from \eqref{patterns-eq1} occurs then the inequalities $x\leq y \leq z$ must all be strict.
 If the boxes with displayed entries in the relevant pattern do not include 
 both $(i_a,j_a)$ and $(i_c,j_c)$, then the observations in the previous paragraph imply that the same pattern (with possibly different values of $x,y,z$) occurs in $\tab_\lambda(\tilde w)$, so the latter tableau is not in $ \DTab(\lambda)$.
 Assume these boxes do include both $(i_a,j_a)$ and $(i_c,j_c)$.
Then $(i_a,j_a)$ and $(i_c,j_c)$ must be the positions of the numbers labeled $x$ and $y$
 or $y$ and $z$ in \eqref{patterns-eq0}-\eqref{patterns-eq2}, as the numbers in these boxes are consecutive. 
 
 If the relevant pattern is in a single row and $(i_a,j_a)$ and $(i_c,j_c)$ contain $x$ and $y$,
then the other one-row pattern in \eqref{patterns-eq0}
 occurs in $\tab_\lambda(\tilde w)$, so this tableau is not in $\DTab(\lambda)$ as desired.
 If $(i_a,j_a)$ and $(i_c,j_c)$ are the positions of $y$ and $z$, then 
 the same one-row pattern (with possibly different values of $x,y,z$) occurs in $\tab_\lambda(\sigma)$, since $(i_b,j_b)$
 is between $(i_a,j_a)$ and $(i_c,j_c)$ in row reading order so is not a displayed position in \eqref{patterns-eq0}.
 In this case $\tab_\lambda(\sigma) \notin \DTab(\lambda)$ as needed.

The situation is simpler if the relevant pattern occupies two rows, 
 as then $(i_b,j_b)$ cannot also be a displayed position in \eqref{patterns-eq1} or \eqref{patterns-eq2}, since if 
 $(i_a,j_a)$ and $(i_c,j_c)$ are the positions of $x$ and $y$ or of $y$ and $z$ in these patterns then the remaining box is not between the others in row reading order.
 Therefore the same two-row pattern (with possibly different values of $x,y,z$) occurs in $\tab_\lambda(\sigma)$ so again  $\tab_\lambda(\sigma) \notin \DTab(\lambda)$. This case analysis completes the proof.
 \end{proof}

We need just one more lemma, which is independent of the previous result.

\begin{lemma}\label{ois-lem}
The only increasing shifted tableau $T$ with $\row(T) \in \cL(\lambda)$ is  $T = U_\lambda$.
\end{lemma}

\begin{proof}
To start, we notice that the shifted tableau $U_\lambda$ is increasing since it is standard,
which means that $\PSH(\row(U_\lambda)) = U_\lambda$ by Theorem~\ref{hecke-thm}(d). As $\row(U_\lambda) \in S_m$,
it follows from Lemma~\ref{U-lem} that $\row(U_\lambda) \in \cL(\lambda)$.

Now suppose $T$ is an increasing shifted tableau
with $\row(T) \in \cL(\lambda)$. Then the numbers  in $T$ 
are exactly $1,2,3,\dots,m=|\lambda|$. 
Assume $T$   is not standard.
Then there is a minimal entry $q$ appearing in multiple boxes of $T$.
One can therefore form two   distinct  standard shifted tableaux  $V$ and $W$  from $T_{\leq q}$ by omitting all but one box containing $q$,
since all such boxes are removable corners as $T$ is increasing.

Likewise, one can form two distinct permutation subwords $v,w \in S_m$ of $\row(T)$
with  $v|_{[q]} = \row(V)$ and $w|_{[q]} = \row(W)$
in the following way.
For $v$ (respectively $w$), start with $\row(T)$ and remove all instances of $q$ that correspond to boxes outside $V$ (respectively, $W$),
and then remove all but one instance of every other repeated letter (each of which is greater than $q$).

As $\row(T) \in \cL(\lambda)$,  both $\tab_\lambda(v)$ and $\tab_\lambda(w)$ are in $\DTab(\lambda)$.
Therefore $v,w \in \cL(\lambda)\cap S_m$ by \eqref{ppp-eq},
so $\PSH(v)=\PSH(w) = U_\lambda$ by Lemma~\ref{U-lem}.
However, the properties in Theorem~\ref{hecke-thm} imply that \[
V = \PSH(\row(V)) = \PSH(v|_{[q]}) = \PSH(v)_{\leq q} = (U_\lambda)_{\leq q}
\] and likewise that $ W = (U_\lambda)_{\leq q}$.
 This contradicts $V\neq W$, so $T$ can have no repeated entries.
 Therefore  $\row(T) \in \cL(\lambda) \cap S_m$ so
 $T=\PSH(\row(T)) = U_\lambda$ by Lemma~\ref{U-lem}.
\end{proof}

The following upgrades Lemma~\ref{U-lem} from permutations to arbitrary words.

\begin{proposition}\label{gp-prop}
If $\lambda$ is a strict partition then 
$\cL(\lambda)=\{\text{words $w$ with $\PSH(w) = U_\lambda$}\}$.
\end{proposition}

\begin{proof}
If $\PSH(w) = U_\lambda$ then $w\sapprox \row(U_\lambda) \in \cL(\lambda)$ by Theorem~\ref{hecke-thm} and Lemma~\ref{ois-lem}, so Lemma~\ref{approx-lem} implies  $w \in \cL(\lambda)$.
Conversely, if $w \in \cL(\lambda)$ then $ \row(\PSH(w)) \in \cL(\lambda)$ by Theorem~\ref{hecke-thm} and Lemma~\ref{approx-lem},
so Lemma~\ref{ois-lem} implies  $\PSH(w) = U_\lambda$.
\end{proof}

We may now prove Theorem~\ref{gp-thm}.

\begin{proof}[Proof of Theorem~\ref{gp-thm}]
By construction, the map $T \mapsto (\word(T),\index(T))$ is a bijection 
from all set-valued shifted tableaux of shape $\lambda$
to all decreasing biwords $(w,A)$ in which $w$ has letter set $[m]$ for $m=|\lambda|$.
By Lemma~\ref{cL-lem}, this map restricts to a bijection from $\SetDTab(\lambda)$ to 
\[\mathsf{Biwords}(\lambda):= \{\text{decreasing biwords $(w,A)$ with $w \in \cL(\lambda)$}\}.
\]
Corollary~\ref{psh-cor} and Proposition~\ref{gp-prop} imply that $(w,A) \mapsto \wQSH(w,A)$
is a bijection $\mathsf{Biwords}(\lambda)\to\SetShTab(\lambda)$.
The map in the theorem is the composition of these bijections. The map is therefore itself a bijection, which
 preserves weights since $x^T = x^{\index(T)}=x^{\wQSH(\word(T),\index(T))}$.
\end{proof}

We may now resolve the conjecture of Cho--Ikeda stated as \cite[Conj.~3.2]{MT}. Combined with \cite[Cor.~1.13]{MTY}, this result also proves
\cite[Conjs.~4.38 and 4.39]{MT}.

\begin{corollary}
If $\lambda$ is any strict partition then $\GP_\lambda = \sum_{T \in \SetDTab(\lambda)} \beta^{|T|-|\lambda|} x^T$.
\end{corollary}


\begin{corollary}\label{gp-char-cor}
If $\lambda\in \NN^n$ is a strict partition then $\ch(\SetDTab_n(\lambda)) = \GP_\lambda(x_1,x_2,\dots,x_n)$.
\end{corollary}

Both corollaries are immediate from Theorem~\ref{gp-thm} since the  map described there 
must restrict to a bijection $\SetDTab_n(\lambda)\to\SetShTab_n(\lambda)$ for each $n$ as it is weight-preserving.

Weight-preservation also implies that the map in Theorem~\ref{gp-thm}
restricts to a bijection \[\DTab_n(\lambda) \to \ShTab_n(\lambda),\]
where $\ShTab_n(\lambda)$
is the set of $T \in \SetShTab_n(\lambda)$ whose set-valued entries are all singletons.
It is interesting to note that this recovers the ``classical'' bijection
from decomposition tableaux to marked shifted tableaux
identified in \cite[Prop.~3.32]{MT1}. 
Let $\ShTab(\lambda) = \bigcup_{n\geq 1} \ShTab_n(\lambda)$.

\begin{proposition}
If $T \in \DTab(\lambda)$ then $\wQSH(\word(T),\index(T)) = \PHM(\revrow(T)) \in \ShTab(\lambda)$.
\end{proposition}

The similar formula $T \mapsto \PHM(\row(T))$
gives a bijection from Serrano's alternate version of decomposition tableaux of shape $\lambda$ to $\ShTab(\lambda) $; see \cite[Def.~2.14 and Thm.~2.17]{Serrano}.

\begin{proof}
Write $\std$ for the usual \defn{standardization} operation
$w_1w_2\cdots w_m \mapsto \pi_1\pi_2\cdots \pi_m$ from words to permutations, in which $w_i \leq w_j$ $\Leftrightarrow$ $\pi_i < \pi_j$ for $1\leq i<j\leq m$. 
Serrano \cite[Def.~3.1]{Serrano} defines a standardization operation on marked shifted tableaux that we denote by the same symbol.
Also let $\reverse$ be the operation that reverses the order of the letters in a permutation.
For example $\std(1123121) = 1257364$.
%

Now suppose $T \in \DTab_n(\lambda)$.
Then $\word(T)$ is a permutation satisfying 
\[
\word(T)^{-1} = \reverse(\std(\revrow(T))).
\]
Checking this identity is left as an exercise.
For example, 
if
\[
T=\ytab{
 \none  & \none & 1\\
 \none & 2 & 1 \\
3 & 2 & 1 & 1}
 \qquand
 \SD_\lambda =
 \ytab{
 \none  & \none & 1\\
 \none & 2 & 3 \\
4 & 5 & 6 & 7}
 \]
 then $\word(T) = 7631524$ and $ \word(T)^{-1} = 4637521$ while
 \[
 \revrow(T) = 1123121,\quad \std(\revrow(T)) = 1257364,
\quand
\reverse(\std(\revrow(T))) = 4637521.
\]
Let $\toggle$ be the operation on standard marked shifted tableaux that reverses the primes on all entries off the main diagonal.
Then $\PHM\circ \reverse = \toggle\circ \PHM$ by \cite[Prop.~8.8]{HaimanMixed} when applied to permutation inputs, 
while $\PHM\circ \std = \std\circ \PHM$ by \cite[Lem.~3.6]{Serrano}.
Thus, Theorem~\ref{hecke-thm}(e) gives
\be\label{toggle-eq}\ba
\toggle(\QSH(\word(T)))  &
= \toggle(\PHM(\word(T)^{-1}))\\
&=\toggle(\PHM(\reverse(\std(\revrow(T)))))
\\
&=\PHM(\std(\revrow(T)))
=\std(\PHM(\revrow(T))).
\ea
\ee
Now, $\PHM(\revrow(T))$ is a marked shifted tableau with $x^{\PHM(\revrow(T))} = x^T$.
As such, by consulting \cite[Def.~3.1]{Serrano} one sees that \eqref{toggle-eq} holds precisely when 
$\wQSH(\word(T),\index(T)) = \PHM(\revrow(T))$.
\end{proof}

\begin{remark}
For each strict partition $\lambda \in \NN^n$, the set $\ShTab_n(\lambda)$ has a regular $\q_n$-crystal structure
\cite{AssafOguz,HPS,Hiroshima2018}.
The preceding result plus \cite[Prop.~3.32]{MT1} shows that the bijection in Theorem~\ref{gp-thm}
restricts to the unique $\q_n$-crystal isomorphism 
$\DTab_n(\lambda)\xrightarrow{\sim} \ShTab_n(\lambda)$.

One can transfer a regular $\sqqn$-crystal structure to $\SetShTab_n(\lambda)$
by requiring the full bijection to be a crystal isomorphism.
However, the crystal operators and statistics for this object are not very well-behaved. For example, when $n=7$ and $\lambda =(7,6,5,4,3,2)$, the following is a sequence of
$2$-arrows in the crystal graph of $\SetDTab_n(\lambda)$:
\[
\ytab{
\none & \none & \none & \none & \none & 1 & 1 \\
\none & \none & \none & \none & 3 & *(gray!25) 2 & 1 \\
\none & \none & \none & 4 & 4 & 2 & 1 \\
\none & \none & 5 & 5 & 4 & 2 & 1\\
\none & 6 & 6 & 5 & 4 &2 & 1 \\
7 & 7& 6 & 5 & 4 &2 & 1}
\xrightarrow{\ \ f_2\ \ }
\ytab{
\none & \none & \none & \none & \none & 1 & 1 \\
\none & \none & \none & \none & 3 & *(gray!25) 23 & 1 \\
\none & \none & \none & 4 & 4 & 2 & 1 \\
\none & \none & 5 & 5 & 4 & 2 & 1\\
\none & 6 & 6 & 5 & 4 &2 & 1 \\
7 & 7& 6 & 5 & 4 &2 & 1}
\xrightarrow{\ \ f_2\ \ }
\ytab{
\none & \none & \none & \none & \none & 1 & 1 \\
\none & \none & \none & \none & 3 & *(gray!25) 3 & 1 \\
\none & \none & \none & 4 & 4 & 2 & 1 \\
\none & \none & 5 & 5 & 4 & 2 & 1\\
\none & 6 & 6 & 5 & 4 &2 & 1 \\
7 & 7& 6 & 5 & 4 &2 & 1}.
\]
Under the bijection in Theorem~\ref{gp-thm}, this chain becomes the following path in $\SetShTab_n(\lambda)$:
\[
\ytab{
\none & \none & \none & \none & \none & *(orange!25) 7 & 7 \\
\none & \none & \none & \none & *(orange!25)6 & *(orange!25) 6 & *(orange!25)6 \\
\none & \none & \none & *(orange!25)5 &*(orange!25) 5 & 5 &*(orange!25) 5 \\
\none & \none & *(orange!25)4 & *(orange!25)4 & 4 & 4 & *(orange!25)4\\
\none & 2 & 2 & 2 & 2 &*(gray!25) 2 &*(orange!25) 3 \\
1 & 1& 1 & 1 & 1 &1 & *(orange!25)1}
\xrightarrow{\ \ f_2\ \ }
\ytab{
\none & \none & \none & \none & \none & *(orange!25)6 & 7 \\
\none & \none & \none & \none & *(orange!25)5 & *(orange!25)6' & *(orange!25)7' \\
\none & \none & \none & *(orange!25)4 & *(orange!25)5' & 5 & *(orange!25)6 \\
\none & \none & *(orange!25)3 & *(orange!25)4' & 4 & 4 & *(orange!25)5\\
\none & 2 & 2 & 2 & 2 &*(gray!25) 2 & *(orange!25)4 \\
1 & 1& 1 & 1 & 1 &1 & *(orange!25)13}
\xrightarrow{\ \ f_2\ \ }
\ytab{
\none & \none & \none & \none & \none & *(orange!25)7 & 7 \\
\none & \none & \none & \none & *(orange!25)6 & *(orange!25)6 & *(orange!25)6 \\
\none & \none & \none & *(orange!25)5 & *(orange!25)5 & 5 & *(orange!25)5 \\
\none & \none & *(orange!25)4 & *(orange!25)4 & 4 & 4 & *(orange!25)4\\
\none & 2 & 2 & 2 & 2 &*(gray!25) 3 &*(orange!25) 3 \\
1 & 1& 1 & 1 & 1 &1 & *(orange!25)1}.
\]
It would be interesting to know if there is a more natural regular $\sqqn$-crystal structure on $\SetShTab_n(\lambda)$
whose image under $\sqF_0$ gives the known $\q_n$-crystal $\ShTab_n(\lambda)$.
\end{remark}


 \subsection{Direct limits}\label{dir-sect}

In this final section, we explain how the $\sqqn$-crystals $\SetDTab_n(\lambda)$ can be used to construct
a direct limit object $\SetDTab_n(-\infty)$. This infinite $\sqqn$-crystal
will provide a square root version of the main construction in \cite{SalScr}, and a decomposition tableau analogue of the direct limit studied in \cite[\S3.4]{MS}. All of these objects are variations of Kashiwara's $\cB(\infty)$-crystal from \cite{Kas91,Kas93}.

 Let $\SPar(n)$ be the set of strict partitions in $\NN^n$, viewed as a poset with  $\mu\leq \lambda$
if $\lambda-\mu \in \SPar(n)$.
 Fix two elements $\lambda,\mu \in \SPar(n)$.
Given $T\in\SetDTab_n(\lambda)$,
let $\insert^{(n)}_{\mu}(T)$ denote the set-valued shifted tableau of shape $\lambda+\mu$
with value $\{n+1-i\}$ in each box $(i,j) \in \SD_\mu$ and value $T_{i,j-\mu_i}$ in each box $(i,j) \in \SD_{\lambda+\mu}\setminus\SD_\mu$.  
For example, if $\mu =(4,3,2)$ then
\[
\insert_\mu^{(4)}\left(\,
\ytabc{0.65cm}{
\none &   \none &   \none &     1 \\
\none &   \none &   2 &    1  & 1\\
\none &   3  & 23  & 2&   12      \\ 
4   & 4 &   34 &  3  & 3    & 123  & 14
}\,
\right)
=
\ytabc{0.65cm}{
\none &   \none &   \none &     1 \\
\none &   \none & *(gray!25) 2 & *(gray!25) 2 &   2 &    1  & 1\\
\none & *(gray!25) 3 & *(gray!25) 3 & *(gray!25) 3 &  3  & 23  & 2&   12      \\ 
*(gray!25) 4 & *(gray!25) 4 & *(gray!25) 4 & *(gray!25) 4 & 4   & 4 &   34 &  3  & 3    & 123  & 14
}.
\]

\begin{lemma}\label{phi-lem}
If $\lambda,\mu \in \SPar(n)$ and $ T \in \SetDTab_n(\lambda)$ then $\insert^{(n)}_{\mu}(T) \in \SetDTab_n(\lambda+\mu)$.
\end{lemma}

\begin{proof}
The first forbidden pattern in \eqref{patterns-eq1}
shows that every number appearing in row $i$ of $T$ 
is at most $n+1-i$. Thus the rows of $\insert^{(n)}_{\mu}(T) $ are all hook words. 
Choose a distribution of $\insert^{(n)}_{\mu}(T) $ and write $\rho_i$ for its $i$th row. Let $\tilde \rho_i$ be $\rho_i$ with its first $\mu_i$ entries removed. Then the words $\tilde \rho_i$ are the rows of a distribution of $T$, and we have \[\rho_{i+1} \rho_i = (n-i)^{\mu_{i+1}} \tilde \rho_{i+1} (n+1-i)^{\mu_i} \tilde \rho_i.\]
Any hook subword of $\rho_{i+1} \rho_i $ that uses a letter from $\rho_{i+1}$ (which is at most $n-i$) and at least one
 $n+1-i$ from the first $\mu_i$ letters of $\rho_i$ 
 cannot use any letters from $\tilde \rho_i$ (which are at most $n+1-i)$.
  Thus, such hook subwords have length at most $\ell(\rho_{i+1}) +1$, which is at most $\ell(\rho_i)$ since in this case $\rho_i$ is nonempty so $\ell(\rho_{i+1})<\ell(\rho_i)$.
  
  Alternatively,
  consider a hook subword of $\rho_{i+1} \rho_i $ that uses a letter from $\rho_{i+1}$ and none of the first $\mu_i$ letters of $\rho_i$.
  Assume this word uses $k$ of the first $\mu_{i+1}$ letters of $\rho_{i+1}$.
  Removing these letters gives a hook subword of $\tilde \rho_{i+1}\tilde \rho_i$, which has length at most $\ell(\tilde \rho_i)= \ell(\rho_i) - \mu_i$.
  Thus, the length of the entire word is at most $\ell(\rho_i) - \mu_i +k\leq 
  \ell(\rho_i) - \mu_{i}+\mu_{i+1} \leq \ell(\rho_i)$. 
  
Finally, a hook subword of $\rho_{i+1}\rho_i$ that uses no letters from
$\rho_{i+1}$ clearly has length at most $\ell(\rho_i)$. 
Therefore $\rho_i$ is a hook subword of maximal length in $\rho_{i+1}\rho_i$. This analysis applies to an arbitrary distribution of
$\insert^{(n)}_{\mu}(T) $, so this set-valued shifted tableau is in $\SetDTab_n(\lambda+\mu)$.
\end{proof}

Let the symmetric group $S_n$ act on $\ZZ\oplus\ZZ^n$ by permuting coordinates in the $\ZZ^n$ summand, and write $w_0 =n\cdots 321$ for the reverse permutation. Then, for any $\nu_0,\nu_1,\nu_2,\dots,\nu_n\in\ZZ$, we have 
\[w_0(\nu_0 \e_0+ \nu_1 \e_1  +\nu_2 \e_2 + \dots + \nu_n \e_n)
=\nu_0 \e_0+ \nu_n \e_1  + \dots +\nu_2\e_{n-1} + \nu_1 \e_n.
\]
Recall the definition of $\cT_\lambda$ from Example~\ref{qc-ex2},
 and consider the map
\be\label{Theta-eq}
\Phi^{(n)}_{\lambda,\lambda+\mu} : \SetDTab_n(\lambda) \otimes \cT_{-w_0\lambda}
\to
 \SetDTab_n(\lambda+\mu) \otimes \cT_{-w_0(\lambda+\mu)}
 \ee 
with the formula
\be
 \Phi^{(n)}_{\lambda,\lambda+\mu}(T\otimes t_{-w_0\lambda}) = \insert^{(n)}_{\mu}(T) \otimes t_{-w_0(\lambda+\mu)}
 \qquad\text{for }T \in \SetDTab_n(\lambda).
\ee
 The following result is a queer analogue of \cite[Thm.~3.31]{MS}.

\begin{theorem}\label{dir-thm}
For all   $\lambda,\mu\in \SPar(n)$, the  map 
\eqref{Theta-eq}
defines an embedding of $\sqqn$-crystals.
These embeddings form a directed system in the sense that 
\[
\Phi^{(n)}_{\lambda,\lambda}=\id
\qquand 
\Phi^{(n)}_{\mu,\nu}\circ \Phi^{(n)}_{\lambda,\mu} = \Phi^{(n)}_{\lambda,\nu}
\quad\text{for all $\lambda,\mu,\nu \in \SPar(n)$ with $\lambda \leq \mu \leq \nu$.}\]
\end{theorem}

\begin{proof}
The directed system identities are obvious, so we just need to check that 
\eqref{Theta-eq} is a $\sqqn$-crystal morphism.
Lemma~\ref{phi-lem} shows that $\Phi^{(n)}_{\lambda,\lambda+\mu}$ 
has the desired codomain. This map is weight-preserving
and injective, so
axioms (M4) and (M5) in Definition~\ref{sq-crystal-def}
hold automatically.

Fix $ T \in \SetDTab_n(\lambda)$ 
and let $U = \insert_\mu^{(n)}(T)$. 
First suppose  $T$ has a box containing $1$ or $2$,
and let $(i,j)$ be the first such box in reverse row reading order.
Considering the first forbidden pattern in \eqref{patterns-eq1}
shows that $i<n$, so the first box of $U$ containing $1$ or $2$ 
 in reverse row reading order is $(i,j+\mu_i)$.
 
 We conclude from Proposition~\ref{e1-prop} that $e_{\bar 1}$ and $f_{\bar 1}$ commute with $\insert_\mu^{(n)}$ when they do not send $T$ to zero. We also see from \eqref{tf-eq1}, \eqref{tf-eq2}, and Proposition~\ref{e1-prop2} that 
 \[\varepsilon_{\bar 1}(U\otimes t_{-w_0(\lambda+\mu)})
 = \varepsilon_{\bar 1}(U) -\mu_{n-1}-\mu_n + \bigl\langle w_0\lambda,\alpha^\vee_{\bar 1}\bigr\rangle 
 =
  \varepsilon_{\bar 1}(T)  + \bigl\langle w_0\lambda,\alpha^\vee_{\bar 1}\bigr\rangle 
  = \varepsilon_{\bar 1}(T\otimes t_{-w_0\lambda})
 \]
 and also
 \[\varphi_{\bar 1}(U\otimes t_{-w_0(\lambda+\mu)}) = \varphi_{\bar 1}(U) = 0 = \varphi_{\bar 1}(T) =  \varphi_{\bar 1}(T\otimes t_{-w_0\lambda})
 .\] Thus all morphism conditions in Definition~\ref{morphism-def} indexed by $i=\bar 1$ hold for $\Phi^{(n)}_{\lambda,\lambda+\mu}$.
 
 Now let $i \in \Ieven$. 
  Again considering \eqref{patterns-eq1} shows that $i+1$ cannot appear in $T$ above row $n-i$ and $i$ cannot appear above row $n+1-i$.
  Suppose that $i$ appears $k$ times in row $n-i+1$ of $T$.
The entries in row $n-i$ are at most $i+1$. Form 
 a distribution of $T$ that picks $i$ in every available box in row $n+1-i$ but  picks $i+1$ only from boxes with no other entry in row $n-i$. 
 Write $\rho_j$ for its $j$th row.
  If $\rho_{n-i}$ starts with $j$ letters equal to $i+1$, then replacing these letters with $k$ letters equal to $i$ would give a hook subword of $\rho_{n-i+1}\rho_{n-i} $ of length $\lambda_{n-i} + k-j$. Since this length must be at most $\lambda_{n-i}$ for $T$ to be a decomposition tableau, we must have $j\geq k$. Hence, the first $k$ boxes in row $n-i$ of $T$ must all have entry $\{i+1\}$.
  
It follows that the $i$-words of $\revrow(T)$ and $\revrow(U)$ have the form
 \be\label{forms-eq}
 w \underbrace{\ \{ \ \{ \ \{ \ \cdots \ \{ \ }_{k}\ \underbrace{\ \} \ \} \ \} \ \cdots \ \} \  }_{k}
 \qquand
 w \underbrace{\ \{ \ \{ \ \{ \ \cdots \ \{ \ }_{k+\mu_{n-i}}\  \underbrace{\ \} \ \} \ \} \ \cdots \ \} \  }_{k + \mu_{n+1-i}}
 \ee for some word $w$.
Therefore, if $L$, $R$, and $C$ are the numbers of left, right, and combined forms in the $i$-word of $\revrow(T)$, then the corresponding 
counts for $\revrow(U)$ are respectively
\[L + \mu_{n-i}-\mu_{n+1-i} = L -\bigl\langle w_0\mu,\alpha^\vee_{i}\bigr\rangle,\quad R, \quad C.\]
Moreover, the locations of the  
start of the first left form,  the
end of the last right form, and  the start and end of the unique combined form,
when these exist in the $i$-word of $\revrow(T)$, are the same in both $i$-words.
Consulting Propositions~\ref{sv-e-def} and \ref{sv-f-def}, we conclude that 
$e_{i}$ and $f_{i}$ commute with $\insert_\mu^{(n)}$ when they do not send $T$ to zero, and we have
 \[\varepsilon_{i}(U\otimes t_{-w_0(\lambda+\mu)})
 = \varepsilon_{i}(U)  + \bigl\langle w_0\mu,\alpha^\vee_{i}\bigr\rangle + \bigl\langle w_0\lambda,\alpha^\vee_{i}\bigr\rangle 
 =
 L + \tfrac{1}{2}C + \bigl\langle w_0\lambda,\alpha^\vee_{i}\bigr\rangle = 
 \varepsilon_{i}(T\otimes t_{-w_0\lambda})
 \]
 and
  \[\varphi_{i}(U\otimes t_{-w_0(\lambda+\mu)})
 = \varphi_{i}(U) 
 =
 R + \tfrac{1}{2}C  = 
 \varphi_{i}(T\otimes t_{-w_0\lambda}).
 \]
Thus all morphism conditions  hold for $\Phi^{(n)}_{\lambda,\lambda+\mu}$. This completes the proof.
\end{proof}

Denote the direct limit of the system in Theorem~\ref{dir-thm} by
\be\label{limit-eq}
\SetDTab_n(-\infty) =  \varinjlim_{\lambda \in \SPar(n)} \Bigl(  \SetDTab_n(\lambda) \otimes \cT_{-w_0\lambda}\Bigr).
\ee
This is a $\sqqn$-crystal whose elements are equivalence classes in 
\[
\bigsqcup_{\lambda \in \SPar(n)}  \SetDTab_n(\lambda)\otimes  \cT_{-w_0\lambda}
\]
under the equivalence relation $  T\otimes t_{-w_0\lambda} \sim U \otimes t_{-w_0\mu}$ if and only if there exists $\nu \in \SPar(n)$ with 
\[\lambda\leq \nu\quand \mu\leq \nu
\quand \Phi^{(n)}_{\lambda,\nu}( T\otimes t_{-w_0\lambda}) = \Phi^{(n)}_{\mu,\nu}(  U \otimes t_{-w_0\mu}).\] These conditions 
are equivalent to the simpler property
\[
\Phi^{(n)}_{\lambda,\lambda+\mu}( T\otimes t_{-w_0\lambda}) = \Phi^{(n)}_{\mu,\lambda+\mu}(  U \otimes t_{-w_0\mu}).
\]
We write $[T] \in \SetDTab_n(-\infty)$ for the equivalence class  of $T\otimes t_{-w_0\lambda}$ when $T \in \SetDTab_n(\lambda)$.
Then the $\sqqn$-crystal structure on $\SetDTab_n(-\infty)$ has the following description.
We have
\be\label{bracket-eq}
\weight([T]) = \weight(T)-w_0\lambda, 
\qquad
\varepsilon_i([T]) = \varepsilon_i(T)+
\bigl\langle w_0\lambda, \alpha^\vee_i\bigr\rangle,
\qquand
\varphi_i([T]) = \varphi_i(T).
\ee
When $i=\bar1$, since the numbers appearing in rows $n-1$ and $n$ of $T$ are all $1$ or $2$, it follows that 
\be\label{bracket-eq2}
 \varepsilon_{\bar 1}([T]) = \#\bigl\{ (i,j) : i \leq n-2 \text{ and }T_{ij}\cap\{1,2\}\neq\varnothing\bigr\}
\quand\varphi_{\bar 1}([T]) = 0.
\ee
 Then, for each $i\in I$ we have the crystal operators
\[
\ba
e_i[T] &= \begin{cases} 
[e_iU]&\text{if there exists some $U \otimes t_{-w_0\mu}\sim  T \otimes t_{-w_0\lambda}$ with $e_i U\neq \zero$}, \\
\zero&\text{otherwise},
\end{cases}
\\
f_i[T] &= \begin{cases} 
[f_iU]&\text{if there exists some 
$ U \otimes t_{-w_0\mu}\sim  T \otimes t_{-w_0\lambda}$ with $f_i U\neq \zero$}, \\
\zero&\text{otherwise}.
\end{cases}
\ea
\]
These crystal operator formulas can be simplified.

\begin{proposition}\label{raising-limit-prop}
The $\sqqn$-crystal $\SetDTab_n(-\infty)$ is connected and lower regular, such that:
\ben
\item[(a)] If $i \in I$ and $T \in \SetDTab_n(\lambda)$ then $f_i[T] = [f_i T]$,  setting $[\zero] = \zero$.

\item[(b)] If $i \in I$ and $T \in \SetDTab_n(\lambda)$ then $e_i[T] = [e_i T]$ whenever $e_iT\neq \zero$.

\item[(c)] If $T \in \SetDTab_n(\lambda)$ has $\varepsilon_{\bar1}(T)>0$ then $e_{\bar 1}[T] = [e_{\bar 1} T]$. 
\een
\end{proposition}

\begin{proof}
Fix some $T \in \SetDTab_n(\lambda)$ and let $U=\insert^{(n)}_\mu(T)$ for some $\mu \in \SPar(n)$.
To prove (a), we need to check that 
if $f_iT = \zero$ for some $i \in I$ then
$f_i U = \zero$.
When $i=\bar1$, this holds because if $T$ has a box containing $1$ or $2$,
then (as noted in the proof of Theorem~\ref{dir-thm}) the entries of the first such box in reverse row reading order
are the same in $T$ and $U$, and if there is no such box then there
is either also no such box in $U$, or the first such box in $U$ in reverse row reading order contains $2$ but not $1$.

When $i \in \Ieven$, having $f_i T = \zero$ means  
that the $i$-word of $\revrow(T)$ has no right or combined forms, 
in which case 
\eqref{forms-eq} and the surrounding discussion show that the 
same is true of the $i$-word of $\revrow(U)$ so
$f_iU = \zero$.

Part (b) holds automatically and to prove part (c)
 we need to check that if 
 $e_{\bar 1}T = \zero$ and $\varepsilon_{\bar 1}(T) >0$ then $e_{\bar 1}U = \zero$. This is because the two conditions mean that
$T$ has a box that contains $1$ or $2$,
but the first such box in reverse row reading order contains $1$ but not $2$. 
By the discussion in the proof of Theorem~\ref{dir-thm}, the same property holds for $U$ so
$e_{\bar 1}U = \zero$.

The crystal  $\SetDTab_n(\lambda)\otimes \cT_{-w_0\lambda}$ has the same crystal graph as  
$\SetDTab_n(\lambda)$, which is weakly connected by Theorem~\ref{connected-thm}. It follows that the direct limit is connected.
We deduce from \eqref{bracket-eq} 
and
\eqref{bracket-eq2} that $\varphi_{\bar 1}([T])= 0 \leq \varepsilon_{\bar1}([T])$ and  
$\defect([T]) = \defect(T)$ 
while
\[
\gap([T]) = -\bigl\langle \weight([T]),\alpha_{\bar1}^\vee\bigr\rangle-
\varepsilon_{\bar1}([T]) =
\gap(T)+\bigl\langle w_0\lambda,\alpha_{\bar1}^\vee\bigr\rangle - \bigl\langle w_0\lambda,\alpha_{\bar1}^\vee\bigr\rangle=\gap(T).
\]
Every $\bar1$-string in $\SetDTab_n(-\infty)$ has length two,
so the conditions defining quasi-regularity in Definition~\ref{quasi-regular-def} hold for $\SetDTab_n(-\infty)$.

For $i \in \Ieven$ we have $\varphi_i([T])=\varphi_i(T) \geq0$ with equality if and only if $f_i T =\zero$ by the  regularity of $\SetDTab_n(\lambda)$. By part (a), this occurs precisely when
$f_i[T]=\zero$.
Since row $n$ of $T$ does not contain any $2$'s, we have
\[\ba
\langle \weight([T]),\e_2 \rangle 
&= 
\langle\weight(T),\e_2\rangle - \lambda_{n-1}
\\
&= \#\bigl\{ (i,j) : i \leq n-1\text{ and }T_{ij} \cap\{2\} \neq \varnothing\bigr\} - \lambda_{n-1}
\\  &\leq \#\bigl\{ (i,j) : i \leq n-2\text{ and }T_{ij} \cap\{2\} \neq \varnothing\bigr\}.
\ea
\]
The last quantity is at most $\varepsilon_{\bar1}([T])$ by \eqref{bracket-eq2}.
Thus, the conditions defining lower regularity in Definition~\ref{sn-def} also hold for $\SetDTab_n(-\infty)$.
\end{proof}

One can uniquely represent the elements of $\SetDTab_n(-\infty)$
using the following
 set-valued generalization of 
\defn{dual marginally large tableaux} from \cite{SalScr}.

\begin{definition}
\label{def:marginally_large}
Fix a strict partition $\lambda \in \SPar(n)$.
A tableau $T \in \SetDTab_n(\lambda)$   is \defn{dual marginally large} if for all $i \in [n]$, it holds that:
\ben
\item[(a)] $T_{ii} =\{n+1-i\}$, and 
\item[(b)] the number of leftmost boxes of $T$ with entry $\{n+1-i\}$ in row $i$ is $1+\lambda_{i+1}$.
 \een
 In particular, such a tableau must have $n$ rows and exactly one box in row $n$.
\end{definition}

\begin{example}
When $n=8$,  the set-valued decomposition tableau
\[
\ytableausetup{boxsize=0.65cm}
\ytableaushort{%
  \none\none\none\none\none\none\none 1,%
  \none\none\none\none\none\none 221,%
  \none\none\none\none\none 3333,%
  \none\none\none\none 44444,%
  \none\none\none 555555{15}1,%
  \none\none 666666666,%
  \none 7777777777664{{123}}1,%
  8888888888888888{{578}}44{24}%
} *[*(gray!25)]{7+1,6+2,5+4,4+5,3+6,2+9,1+10,16}
\]
is dual marginally large. The shaded boxes show the positions with entry $\{n+1-i\}$ in row $i$.
Notice that every entry in row $i$ is a subset of $[n+1-i]$ by \eqref{patterns-eq1}.
\end{example}

\begin{proposition}\label{mala-lem}
Each element of $\SetDTab_n(-\infty)$ may be expressed as $[T]$ for a unique dual marginally large tableau $T$. 
For this tableau, it holds that 
\[e_i[T] = [e_iT] \quad\text{for all $i \in I$}
\qquand 
e_i[T]\neq \zero\quad\text{for all $i \in \Ieven$.}
\]
\end{proposition}

\begin{proof}
These observations are straightforward from the signature rules 
in Section~\ref{svw-sect}.
\end{proof}

For each $\lambda \in \SPar(n)$ let $L^\lambda \in \SetDTab_n(\lambda)$ be the shifted tableau of shape $\lambda$ with all entries in row $i$ given by $\{n+1-i\}$. 
When $n=4$ and $\lambda=(6,3,1)$ this tableau is 
\[ L^\lambda= \ytabb{ 
\none & \none  & 2 \\
\none & 3 & 3 & 3 \\
4 & 4 & 4 & 4  &4 & 4 }.\]
 The elements $L^\lambda \otimes t_{-w_0\lambda}$
form a single equivalence class under $\sim$,
 which we denote   as \[L^{-\infty} \in \SetDTab_n(-\infty).\]
This element's unique dual marginally large representative is 
$L^\delta$ for $\delta=(n,\dots,3,2,1)$.

\begin{figure}
\[
\begin{tikzpicture}[
  x=1pt,y=1pt,>=latex,
  dmltab/.style={scale=.74,inner sep=3.2pt,outer sep=0pt},
  dmlnext/.style={inner sep=3pt,outer sep=0pt,font=\normalsize,text height=10pt,text depth=0pt},
  dmllabel/.style={midway,font=\footnotesize,inner sep=3.2pt,outer sep=0pt},
  one/.style={draw=blue!85!black,text=blue!85!black,line width=.78pt},
  two/.style={draw=red!85!black,text=red!85!black,line width=.78pt},
  odd/.style={draw=teal!82!black,text=teal!82!black,line width=.85pt,
              dash pattern=on 3.2pt off 1.65pt}
]

\node[dmltab] (L) at (   0,   0) {\DMLtable{3}{}{}};

\node[dmltab] (A) at (-105, -82) {\DMLtable{4}{12}{}};
\node[dmltab] (B) at ( 105, -82) {\DMLtable{3}{}{23}};

\node[dmltab] (C) at (-165,-164) {\DMLtable{4}{1}{}};
\node[dmltab] (D) at ( -31,-164) {\DMLtable{4}{12}{23}};
\node[dmltab] (E) at (  81,-164) {\DMLtable{3}{}{123}};
\node[dmltab] (F) at ( 174,-164) {\DMLtable{3}{}{2}};

\node[dmltab] (G) at (-201,-246) {\DMLtable{5}{12,1}{}};
\node[dmltab] (H) at (-131,-246) {\DMLtable{4}{1}{23}};
\node[dmltab] (J) at ( -61,-246) {\DMLtable{4}{12}{2}};
\node[dmltab] (I) at (   9,-246) {\DMLtable{4}{12}{123}};
\node[dmltab] (K) at (  78,-246) {\DMLtable{3}{}{13}};
\node[dmltab] (M) at ( 141,-246) {\DMLtable{3}{}{12}};
\node[dmltab] (N) at ( 204,-246) {\DMLtable{3}{}{23,2}};

\node[dmlnext] (a) at (-225,-312) {$\vdots$};
\node[dmlnext] (b) at (-198,-312) {$\vdots$};
\node[dmlnext] (c) at (-164,-312) {$\vdots$};
\node[dmlnext] (d) at (-132,-312) {$\vdots$};
\node[dmlnext] (e) at ( -100,-312) {$\vdots$};
\node[dmlnext] (h) at ( -72,-312) {$\vdots$};
\node[dmlnext] (g) at ( -27,-312) {$\vdots$};
\node[dmlnext] (gg) at ( 7,-312) {$\vdots$};
\node[dmlnext] (f) at (  41,-312) {$\vdots$};
\node[dmlnext] (i) at ( 111,-312) {$\vdots$};
\node[dmlnext] (j) at ( 169,-312) {$\vdots$};
\node[dmlnext] (k) at ( 217,-312) {$\vdots$};

\draw[one,<-] ([xshift=-11pt]L.south) -- node[dmllabel,above left,inner sep=1.35pt] {$1$} (A.north);
\draw[odd,<-] (L.south) -- node[dmllabel,below right,inner sep=1.35pt] {$\overline{1}$} ([xshift=11pt]A.north);
\draw[two,<-] ([xshift=10pt]L.south) -- node[dmllabel,above right,inner sep=1.35pt] {$2$} ([xshift=5pt]B.north);

\draw[one,<-] ([xshift=-14pt]A.south) -- node[dmllabel,above left,inner sep=1.35pt] {$1$} ([xshift=1pt]C.north);
\draw[odd,<-] ([xshift=-5pt]A.south) -- node[dmllabel,below right,inner sep=1.35pt] {$\overline{1}$} ([xshift=10pt]C.north);
\draw[two,<-] ([xshift=11pt]A.south) -- node[dmllabel,above right,inner sep=1.35pt] {$2$} (D.north);
\draw[one,<-] ([xshift=-13pt]B.south) -- node[dmllabel,left] {$1$} ([xshift=2pt]E.north);
\draw[odd,<-] ([xshift=-5pt]B.south) -- node[dmllabel,right] {$\overline{1}$} ([xshift=10pt]E.north);
\draw[two,<-] ([xshift=11pt]B.south) -- node[dmllabel,above right,inner sep=1.35pt] {$2$} ([xshift=5pt]F.north);

\draw[one,<-] ([xshift=-10pt]C.south) -- node[dmllabel,left,inner sep=4.75pt] {$1$} (G.north);
\draw[two,<-] ([xshift=10pt]C.south) -- node[dmllabel,right,inner sep=4.75pt] {$2$} (H.north);
\draw[two,<-] ([xshift=-12pt]D.south) -- node[dmllabel,left] {$2$} (J.north);
\draw[one,<-] ([xshift=6pt]D.south) -- node[dmllabel,below left,inner sep=1.35pt] {$1$} ([xshift=-4pt]I.north);
\draw[odd,<-] ([xshift=14pt]D.south) -- node[dmllabel,above right,inner sep=1.35pt] {$\overline{1}$} ([xshift=4pt]I.north);
\draw[one,<-] ([xshift=-6pt]E.south) -- node[dmllabel,left] {$1$} ([xshift=-3pt]K.north);
\draw[odd,<-] ([xshift=2pt]E.south) -- node[dmllabel,fill=white,inner sep=.65pt] {$\overline{1}$} ([xshift=5pt]K.north);
\draw[two,->] ([xshift=10pt]E.south) -- node[dmllabel,right] {$2$} ([xshift=13pt]K.north);
\draw[two,<-] ([xshift=17pt]E.south) -- node[dmllabel,above right,inner sep=1.35pt] {$2$} ([xshift=-4pt]M.north);
\draw[one,<-] ([xshift=-15pt]F.south) -- node[dmllabel,left,inner sep=4.75pt] {$1$} ([xshift=1pt]M.north);
\draw[odd,<-] ([xshift=-7pt]F.south) -- node[dmllabel,right,inner sep=4.75pt] {$\overline{1}$} ([xshift=9pt]M.north);
\draw[two,<-] ([xshift=10pt]F.south) -- node[dmllabel,right,inner sep=4.75pt] {$2$} (N.north);

\draw[odd,->] ([xshift=-17pt]G.south) -- node[dmllabel,left] {$\overline{1}$} (a.north);
\draw[one,<-] (G.south) -- node[dmllabel,left] {$1$} (b.north);
\draw[two,<-] ([xshift=17pt]G.south) -- node[dmllabel,left,inner sep=4.75pt] {$2$} ([xshift=-2pt]c.north);
\draw[one,<-] ([xshift=-17pt]H.south) -- node[dmllabel,right,inner sep=4.75pt] {$1$} ([xshift=2pt]c.north);
\draw[two,<-] ([xshift=-3pt]H.south) -- node[dmllabel,right] {$2$} (d.north);
\draw[odd,<-] ([xshift=15pt]H.south) -- node[dmllabel,right] {$\overline{1}$} (e.north);
\draw[two,<-] ([xshift=-12pt]J.south) -- node[dmllabel,left] {$2$} (h.north);
\draw[one,<-] ([xshift=3pt]J.south) -- node[dmllabel,left,inner sep=4.75pt] {$1$} ([xshift=-6pt]g.north);
\draw[odd,<-] ([xshift=10pt]J.south) -- node[dmllabel,right,inner sep=4.75pt] {$\overline{1}$} ([xshift=1pt]g.north);
\draw[two,<-] ([xshift=-21pt]I.south) -- node[dmllabel,right] {$2$} ([xshift=6pt]g.north);
\draw[one,<-] ([xshift=-7pt]I.south) -- node[dmllabel,right] {$1$} ([xshift=0pt]gg.north);
\draw[odd,<-] ([xshift=7pt]I.south) -- node[dmllabel,left,inner sep=4.75pt] {$\overline{1}$} ([xshift=-6pt]f.north);
\draw[two,->] ([xshift=14pt]I.south) -- node[dmllabel,right,inner sep=4.75pt] {$2$} ([xshift=1pt]f.north);
\draw[one,<-] ([xshift=-7pt]K.south) -- node[dmllabel,right,inner sep=4.75pt] {$1$} ([xshift=6pt]f.north);
\draw[one,<-] ([xshift=-14pt]M.south) -- node[dmllabel,left,inner sep=4.75pt] {$1$} ([xshift=-3pt]i.north);
\draw[odd,<-] ([xshift=-7pt]M.south) -- node[dmllabel,right,inner sep=4.75pt] {$\overline{1}$} ([xshift=4pt]i.north);
\draw[two,<-] ([xshift=7pt]M.south) -- node[dmllabel,left,inner sep=4.75pt] {$2$} ([xshift=-6pt]j.north);
\draw[one,<-] ([xshift=-14pt]N.south) -- node[dmllabel,left,inner sep=4.75pt] {$1$} ([xshift=-1pt]j.north);
\draw[odd,<-] ([xshift=-7pt]N.south) -- node[dmllabel,right,inner sep=4.75pt] {$\overline{1}$} ([xshift=6pt]j.north);
\draw[two,<-] ([xshift=14pt]N.south) -- node[dmllabel,right] {$2$} (k.north);
\end{tikzpicture}
\]
\caption{The $\sqrt{\q_3}$-crystal $\SetDTab_3(-\infty)$ up to depth at least 3 with the elements written as dual marginally large (set-valued decomposition) tableaux.
Compare with \cite[Fig.~3.1]{SalScr}.
}
\label{fig:q3dmlt}
\end{figure}
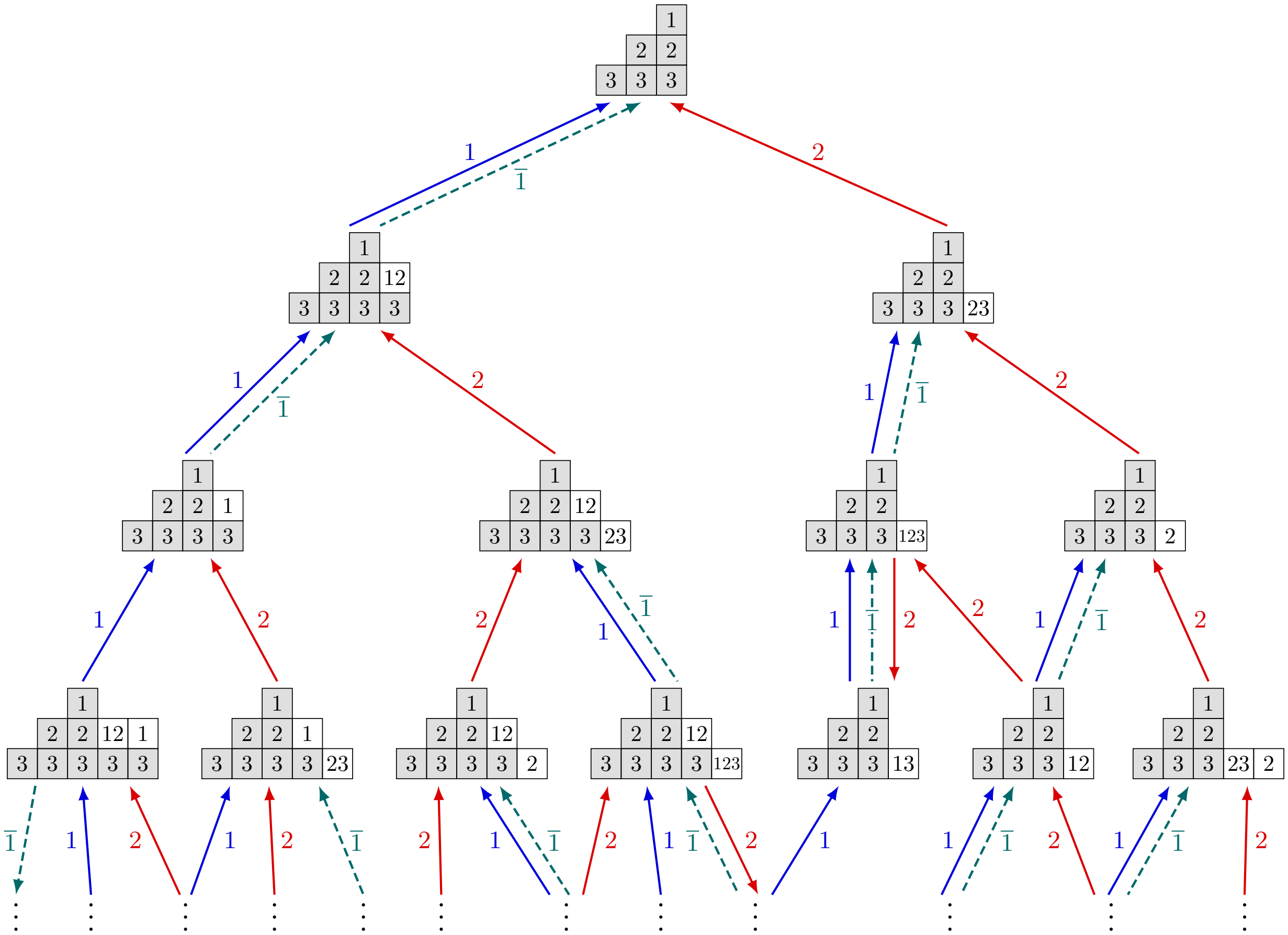

By Propositions~\ref{raising-limit-prop} and \ref{mala-lem}, one can specify the crystal structure on $\SetDTab_n(-\infty)$ by describing how the crystal operators act  on dual marginally large tableaux.
In this model,  we first have $e_i$ and $ f_i$ act by the   formulas in Proposition~\ref{raising-limit-prop},
and then we change the result to the unique dual marginally large tableau in the relevant equivalence class.
In the terminology of \cite[\S3.2]{SalScr}, this last step \defn{pushes in} or \defn{pushes out} a \defn{trivial column} 
of an appropriate size (which may be empty).
See Figure~\ref{fig:q3dmlt} for an example of $\SetDTab_n(-\infty)$ represented in this model.

We conclude with two interesting results about $\SetDTab_n(-\infty)$.
First, Theorem~\ref{connected-thm} lets us recover the finite $\sqqn$-crystals
$\SetDTab_n(\lambda)$ from 
the direct limit by restricting to a connected component of a certain tensor product. 
This phenomenon is a queer version of \cite[Cor.~3.35]{MS} and a square root generalization of \cite[Thm.~3.21]{SalScr}.
For classical crystals, the analogous result is
\cite[Thm.~3.1]{Nakashima99} (see also \cite[Thm.~5]{Kas91}).

In detail,
for each $\lambda \in \SPar(n)$, let $\cD^{\nicefrac{1}{2}}_\lambda$ be the connected component
of $L^{-\infty}\otimes r^\vee_{w_0\lambda}$ in the tensor product  $\SetDTab_n(-\infty) \otimes \cR^\vee_{w_0\lambda}$
with $\cR^\vee_{w_0\lambda} = \{ r^\vee_{w_0\lambda}\}\cong \cT_{w_0\lambda}\otimes \One$  as in Example~\ref{R-ex}.

\begin{theorem}\label{recovery-thm}
For each $\lambda \in \SPar(n)$ it holds that $\cD^{\nicefrac{1}{2}}_\lambda \cong  \SetDTab_n(\lambda)$ as $\sqqn$-crystals.
\end{theorem}

\begin{proof}
The map $T \mapsto T\otimes t_{-w_0\lambda} \otimes r^\vee_{w_0\lambda}$  is an
 isomorphism of $\sqqn$-crystals 
 \be\label{ghi-eq}
 \SetDTab_n(\lambda)\xrightarrow{\sim} \SetDTab_n(\lambda) \otimes \cT_{-w_0\lambda}\otimes \cR^\vee_{w_0\lambda}\ee
 since the right side is isomorphic to
 \[
\SetDTab_n(\lambda) \otimes \cT_{-w_0\lambda}\otimes \cT_{w_0\lambda}  \otimes \One \cong 
\SetDTab_n(\lambda) \otimes \cT_{0}  \otimes \One
\]
and all regular queer crystals $\cB$ have $\cB \otimes \cT_{0}  \otimes \One \cong \cB\otimes \One \cong \cB$.
The map \[\SetDTab_n(\lambda)\otimes \cT_{-w_0\lambda} \to \SetDTab_n(-\infty)\] sending $T\otimes t_{-w_0\lambda} \mapsto [T]$
is an embedding of $\sqqn$-crystals by the definition of the direct limit.
Tensoring with the identity morphism and composing with \eqref{ghi-eq} gives an embedding
\[
\SetDTab_n(\lambda)   \to \SetDTab_n(-\infty) \otimes \cR^\vee_{w_0\lambda}
\]
 with the formula $T \mapsto [T]\otimes r^\vee_{w_0\lambda}$.
 This embedding sends $L^\lambda \in \SetDTab_n(\lambda)$
 to $L^{-\infty} \otimes r^\vee_{w_0\lambda}$, so it suffices by Theorem~\ref{connected-thm} to show that the embedding is strict.
 
Working out the formulas for $e_i([T]\otimes r^\vee_{w_0\lambda})$ and $f_i([T]\otimes r^\vee_{w_0\lambda})$ in Definition~\ref{tensor-def}, using \eqref{bracket-eq} and the fact that $\SetDTab_n(\lambda)$ is regular,
shows that 
if $T \in \SetDTab_n(\lambda)$ and $i \in \Ieven$ then
\[
\ba 
e_i([T]\otimes r^\vee_{w_0\lambda}) &=\begin{cases} 
 e_i[T] \otimes r^\vee_{w_0\lambda} &\text{if }\varepsilon_i(T) > 0, \\
\zero &\text{if }\varepsilon_i(T) \leq 0,\end{cases}
\\[-12pt]\\
f_i([T]\otimes r^\vee_{w_0\lambda}) &=\begin{cases} 
 f_i[ T] \otimes r^\vee_{w_0\lambda} &\text{if }\varepsilon_i(T) \geq 0, \\
\zero &\text{if }\varepsilon_i(T) < 0,
\end{cases}\ea
\qquad
\ba
e_{\bar1}([T]\otimes r^\vee_{w_0\lambda}) &=\begin{cases} 
 e_{\bar1}[T] \otimes r^\vee_{w_0\lambda} &\text{if }\varepsilon_{\bar1}(T) > 0, \\
\zero &\text{if }\varepsilon_{\bar1}(T) \leq 0,\end{cases}
\\[-12pt]\\
f_{\bar 1}([T]\otimes r^\vee_{w_0\lambda}) &=\begin{cases} 
 f_{\bar 1}[T] \otimes  r^\vee_{w_0\lambda} &\text{if }\varepsilon_{\bar 1}(T) > 0, \\
\zero &\text{if }\varepsilon_{\bar 1}(T) \leq 0.
\end{cases}
\ea
\]
Since  we never have $\varepsilon_i(T) <0$,
and since $e_{\bar 1}T = f_{\bar 1}T =\zero$ if $\varepsilon_{\bar 1}(T) \leq 0$ by Propositions~\ref{e1-prop} and \ref{e1-prop2},
it follows from Proposition~\ref{raising-limit-prop} that
$
e_i([T]\otimes r^\vee_{w_0\lambda}) = [e_iT]\otimes r^\vee_{w_0\lambda}
$
and
$
f_i([T]\otimes r^\vee_{w_0\lambda})=[f_iT]\otimes r^\vee_{w_0\lambda}
$
for all $i \in I$ and $T \in \SetDTab_n(\lambda)$. Thus, our embedding is strict as needed.
\end{proof}

We can also prove an intriguing character formula for $\SetDTab_n(-\infty)$, which is the natural ``$K$-theoretic'' generalization of \cite[Prop.~3.15]{SalScr}.
Let  $x\oplus y = x + y +\beta xy$ and $x\ominus y = \frac{x-y}{1+\beta y}$.
\begin{theorem}\label{ch-thm}
It holds that 
$\displaystyle
\ch \bigl(\SetDTab_n(-\infty)\bigr)= \prod_{1\leq b <a\leq n} \frac{x_a\oplus x_b}{x_a\ominus x_b} 
$.
\end{theorem}

This formula is interpreted as a power series by expanding 
\[ 
\frac{x_a\oplus x_b}{x_a\ominus x_b}=
\textstyle\bigl(1+ \beta x_b\bigr)\bigl(1+\beta x_b +x_a^{-1} x_b\bigr)\sum_{i=0}^\infty x_a^{-i} x_b^i
\qquad\text{when }a>b.\]
\begin{proof}
We rely on Corollary~\ref{gp-char-cor} and 
Ikeda and Naruse's original definition of $\GP_\lambda$ in \cite{IK}. 
Let $\delta = (n,\dots,3,2,1) $ and 
 $m\delta = (nm,\dots,3m,2m,m) \in \SPar(n)$ for $m \in \PP$.
Then each strict partition $\lambda \in \SPar(n)$ has $\lambda \leq m\delta$ for all sufficiently large $m$.
The character of the direct limit $\SetDTab_n(-\infty)$ is therefore the formal power series limit 
\[
\lim_{m\to \infty} \ch\Bigl(\SetDTab_n(m\delta)\otimes \cT_{-w_0(m\delta)}\Bigr) = \lim_{m\to \infty} x^{-mw_0\delta}\GP_{m\delta}(x_1,x_2,\dots,x_n).
\]
By \cite[Def.~2.1 and Thm.~9.1]{IK}, we have 
\be\label{gpsumprod-eq}
x^{-m w_0\delta}\GP_{m\delta}(x_1,x_2,\dots,x_n)
= \sum_{w \in S_n} \Bigl(x^{w\delta - w_0\delta}\Bigr)^m \prod_{1\leq a<b\leq n} \frac{x_{w(a)}\oplus x_{w(b)}}{x_{w(a)} \ominus x_{w(b)}}.
\ee
We expand each term  of the form
$\frac{x_{a}\oplus x_{b}}{x_{a} \ominus x_{b}}$
 as a power series in $x_{a}^{-1}x_{b}$ 
when $b < a$,
as indicated before the start of the proof, or else
as the power series in $x_{a}x_{b}^{-1}$ given by
\[\textstyle
-\bigl(1+\beta x_b\bigr)\bigl(1+\beta x_a + x_ax_b^{-1}\bigr)\sum_{i=0}^\infty x_a^ix_b^{-i}.
\]
If we adopt the unusual degree convention that $\deg \beta=0$ and $\deg x_{n+1-i} = i$, then 
all terms in these power series have nonnegative degrees.
On the other hand,
under the same convention the degree of $x^{w\delta - w_0\delta}$ is 
\[
\ba
\deg x^{w\delta - w_0\delta} &
\textstyle= \sum_{i=1}^n \Bigl(\delta_{w^{-1}(i)} -\delta_{w_0^{-1}(i)}\Bigr)(n+1-i)
\textstyle=
\sum_{i=1}^n \bigl(n + 1 - w^{-1}(i) - i\bigr)(n+1-i)
\\&
\textstyle=
\sum_{i=1}^n \bigl(i - w^{-1}w_0(i)\bigr)i
= \langle \alpha,\alpha\rangle-\langle w^{-1}w_0 \alpha ,\alpha\rangle 
\ea
\]
where in the last expression we set
 $\alpha = \e_1 + 2\e_2 + 3\e_3 + \dots +n \e_n \in \ZZ^n$.
 By the strict rearrangement inequality, this degree is positive if $w\neq w_0$ and zero otherwise. Thus, terms in \eqref{gpsumprod-eq}
 indexed by $w_0\neq w \in S_n$ have degree at least $m$,
 so vanish in the power series limit as $m\to \infty$. Therefore
 \[
  \lim_{m\to \infty} x^{-mw_0\delta}\GP_{m\delta}(x_1,x_2,\dots,x_n)
  =\Bigl(x^{w_0\delta - w_0\delta}\Bigr)^m \prod_{1\leq a<b\leq n} \frac{x_{w_0(a)}\oplus x_{w_0(b)}}{x_{w_0(a)} \ominus x_{w_0(b)}}
  =
  \prod_{1\leq b <a\leq n} \frac{x_a\oplus x_b}{x_a\ominus x_b}.
  \]
This is the desired formula for $\ch\bigl(\SetDTab_n(-\infty)\bigr)$.
In particular, it is straightforward to check that the product expression stabilizes to a well-defined power series limit.
\end{proof}


 Using the squaring functor $\sqF_0$ from Section~\ref{squaring-sect}, we may define 
 \[
 \DTab_n(-\infty) = \sqF_0(\SetDTab_n(-\infty)).
 \]
 This lower regular $\q_n$-crystal 
recovers the candidate for a $\q_n$-version of the  crystal $\cB(-\infty)$ defined in \cite{SalScr}. 
  Indeed,
the elements of $\DTab_n(-\infty)$ are equivalence classes $[T]$ 
where $T$ ranges over all dual marginally large tableaux
whose set-valued entries are all singletons---in other words, precisely
the dual marginally large semistandard decomposition tableaux specified in \cite[Def.~3.5]{SalScr}.

The definition of a $\q_n$-crystal in \cite{SalScr} is slightly different from ours: in \cite{SalScr}, the statistics $\varepsilon_{\bar 1}$ and $\varphi_{\bar 1}$ are undefined and the corresponding tensor product 
is equivalent to Definition~\ref{tensor-def} for regular $\q_n$-crystals but diverges outside this case.
(There is also an extra weight condition in \cite[Def.~2.2(1)]{SalScr}, but this appears to have been included by mistake, as it would imply that if a connected $\q_n$-crystal has an element of weight zero then it has no other elements.)

The lack of $\varepsilon_{\bar 1}$ and $\varphi_{\bar 1}$ in \cite{SalScr} is immaterial 
for quasi-regular $\q_n$-crystals like $\DTab_n(-\infty)$, 
as then the statistics are determined by the weight function.
We believe that our tensor product is a more natural 
way of generalizing the queer tensor product rule introduced in \cite{GJKKK15}.
One upshot of our convention is that we can strengthen the following result from \cite{SalScr}.

\begin{corollary}[{\cite[Thm.~3.21]{SalScr}}]
Let $\lambda \in \SPar(n)$
and define $\cD_\lambda$ to be the connected component
of $L^{-\infty}\otimes r^\vee_{w_0\lambda}$ in the tensor product  $\DTab_n(-\infty) \otimes \cR^\vee_{w_0\lambda}$. Then 
$
\cD_\lambda \cong \DTab_n(\lambda).$
\end{corollary}

The cited result requires $\ell(\lambda)\geq n-1$,
which is necessary when $\otimes$ is the tensor product in \cite{SalScr}.

\begin{proof}
By Proposition~\ref{tensor-prop} we have 
\[\DTab_n(-\infty) \otimes \cR^\vee_{w_0\lambda} = \sqF_0(\SetDTab_n(-\infty)) \otimes \sqF_0(\cR^\vee_{w_0\lambda}) = 
\sqF_0(\SetDTab_n(-\infty)\otimes \cR^\vee_{w_0\lambda}).\] 
Thus, $\cD_\lambda$
is the connected component of $L^{-\infty}\otimes r^\vee_{w_0\lambda}$ in
$ \sqF_0(\cD^{\nicefrac{1}{2}}_\lambda)$.
The latter crystal is isomorphic to the $\q_n$-crystal 
$ \DTab_n(\lambda)$ by Theorem~\ref{recovery-thm},
which is connected by \cite[Thm. 2.5]{GJKKK}.
\end{proof}

We also recover a character formula from \cite{SalScr}.

\begin{corollary}[{\cite[Prop.~3.15]{SalScr}}]
\label{ch-cor}
It holds that
$\displaystyle
\ch \bigl(\DTab_n(-\infty)\bigr)= \prod_{1\leq b <a\leq n} \frac{x_a+ x_b}{x_a- x_b} 
$.
\end{corollary}

We interpret this as a power series in $\ZZ\bigl\llbracket x_a^{-1}x_b : 1\leq b < a \leq n\bigr\rrbracket$ as in Theorem~\ref{ch-thm}.

\begin{proof}
The result follows from Theorem~\ref{ch-thm} since $\ch(\sqF_0(\cB)) = \ch(\cB)|_{\beta=0}$ if $\ch(\cB)$ is defined and the elements of $\cB$ all have nonnegative defects.
\end{proof}

\end{document}

%% file: preamble.tex
\usepackage{latexsym}
\usepackage{amssymb}
\usepackage{amsthm}
\usepackage{amscd}
\usepackage{amsmath}
\usepackage{mathrsfs}
\usepackage{graphicx}
\usepackage{hyperref}
\usepackage{shuffle}
\usepackage{ytableau}
\usepackage{stmaryrd}

\usepackage{bbm}

\usepackage[colorinlistoftodos]{todonotes}
\usetikzlibrary{chains,scopes,decorations.markings}

\usepackage{mathdots}

\theoremstyle{definition}
\newtheorem* {theorem*}{Theorem}
\newtheorem* {conjecture*}{Conjecture}
\newtheorem{theorem}{Theorem}[section]

\theoremstyle{definition}

\newtheorem* {example*}{Example}

\newtheorem{lemma}[theorem]{Lemma}
\theoremstyle{definition}
\newtheorem{definition}[theorem]{Definition}
\theoremstyle{definition}

\newtheorem{proposition}[theorem]{Proposition}
\newtheorem{corollary}[theorem]{Corollary}

\newtheorem*{remark*}{Remark}
\theoremstyle{definition}
\newtheorem{remark}[theorem]{Remark}
\theoremstyle{definition}
\newtheorem {example}[theorem]{Example}
\theoremstyle{definition}

\theoremstyle{definition}

\theoremstyle{definition}

\theoremstyle{definition}

\newcommand{\ytabc}[2]{
\ytableausetup{boxsize = #1,aligntableaux=center}
{\begin{ytableau}  #2  \end{ytableau}}
}

\newcommand{\ytabb}[1]{
\ytableausetup{boxsize = .5cm,aligntableaux=center}
{\begin{ytableau}  #1  \end{ytableau}}
}

\newcommand{\ytab}[1]{
\ytableausetup{boxsize = .5cm,aligntableaux=center}
{\begin{ytableau}  #1  \end{ytableau}}
}

\def\modu{\ (\mathrm{mod}\ }

\def\({\left(}
\def\){\right)}

\newcommand{\cR}{\mathcal{R}}

\newcommand{\cC}{\mathcal{C}}
\newcommand{\cD}{\mathcal{D}}

\def\cX{\mathcal{X}}

\def\cY{\mathcal{Y}}
\def\NN{\mathbb{N}}

\def\ZZ{\mathbb{Z}}

\def\ch{\mathsf{ch}}

\def\sh{\mathrm{sh}}

\newcommand{\cL}{\mathcal{L}}

\newcommand{\one}{\mathbbm{1}}
\newcommand{\One}{\one}

\def\barr{\begin{array}}
\def\earr{\end{array}}
\def\ba{\begin{aligned}}
\def\ea{\end{aligned}}
\def\be{\begin{equation}}
\def\ee{\end{equation}}

\def\qquand{\qquad\text{and}\qquad}
\def\quand{\quad\text{and}\quad}
\def\qquord{\qquad\text{or}\qquad}

\newcommand{\gl}{\mathfrak{gl}}

\def\id{\mathrm{id}}
\def\PP{\mathbb{P}}

\def\ben{\begin{enumerate}}
\def\een{\end{enumerate}}

\def\bei{\begin{itemize}}
\def\eei{\end{itemize}}

\def\cT{\mathscr{T}}

\def\Des{\operatorname{Des}}

\def\a{\textbf{a}}
\def\b{\textbf{b}}

\def\e{\textbf{e}}

\newcommand{\xRightarrow}[2][]{\ext@arrow 0359\Rightarrowfill@{#1}{#2}}

\newcommand{\std}{\operatorname{std}}

\newcommand{\cB}{\mathcal{B}}

\def\sort{\operatorname{sort}}

\def\bar{\overline}

\definecolor{darkred}{rgb}{0.7,0,0} 
\newcommand{\defn}[1]{{\color{darkred}\emph{#1}}} 

\newcommand{\weight}{\operatorname{wt}}
\def\BB{\mathbb{B}}
\def\q{\mathfrak{q}}

 \def\Iodd{I_{\mathsf{odd}}}
 \def\Ieven{I_{\mathsf{even}}}

 \def\PP{\ZZ_{>0}}

\def\row{\mathsf{row}}
\def\revrow{\mathsf{revrow}}
\def\col{\mathsf{col}}

\def\SD{\mathsf{SD}}

\def\SetShTab{\mathsf{SetShTab}}
\def\SetDTab{\mathsf{SetDecTab}}
\def\DTab{\mathsf{DecTab}}

\def\GP{G\hspace{-0.5mm}P}

\def\Thighest{T^{\mathsf{highest}}}

\def\height{\mathrm{height}}

\def\PHM{P_{\textsf{HM}}}

\def\sqgln{\sqrt{\gl_n}}
\def\sqqn{\sqrt{\q_n}}

\def\SS{\mathbb{S}}

\usepackage{comment}
\numberwithin{equation}{section}
\allowdisplaybreaks[1]

\newcommand{\DMLtable}[3]{%
  \begin{tikzpicture}[x=14.66pt,y=14.66pt,baseline=0pt,
      every node/.style={inner sep=0pt,outer sep=0pt},
      line width=.43pt,draw=black]
    \fill[gray!25] (0,0) -- (#1,0) -- (#1,1) -- (3,1) -- (3,3)
                       -- (2,3) -- (2,2) -- (1,2) -- (1,1) -- (0,1) -- cycle;
    \foreach \row/\a/\b/\digit in {0/1/#1/3,1/2/3/2,2/3/3/1}{
      \foreach \col in {\a,...,\b}{
        \draw (\col-1,\row) rectangle ++(1,1);
        \node at (\col-.5,\row+.5) {$\digit$};
      }
    }
    \if\relax\detokenize{#2}\relax\else
      \foreach \v [count=\j from 0] in {#2}{
        \draw (3+\j,1) rectangle ++(1,1);
        \node at (3.5+\j,1.5) {$\v$};
      }
    \fi
    \if\relax\detokenize{#3}\relax\else
      \foreach \v [count=\j from 0] in {#3}{
        \draw (#1+\j,0) rectangle ++(1,1);
        \node at (#1+.5+\j,.5) {\ifnum\v>99\scalebox{.8}{$\v$}\else$\v$\fi};
      }
    \fi
  \end{tikzpicture}%
}

\usepackage{nicefrac}
\usetikzlibrary{arrows.meta}

 \newcommand{\reverse}{\mathsf{reverse}}
  \newcommand{\toggle}{\mathsf{toggle}}
 \newcommand{\ShTab}{\mathsf{ShTab}}
\newcommand{\GPdec}{\GP^{[\mathrm{dec}]}}
\newcommand{\strE}{\varepsilon^{\mathrm{string}}}
\newcommand{\strF}{\varphi^{\mathrm{string}}}
\newcommand{\gap}{\mathrm{gap}}
\newcommand{\ssim}{\overset{\mathsf{sh}}\sim}
\newcommand{\sapprox}{\overset{\mathsf{sh}}\approx}
\newcommand{\wQSH}{\widetilde Q_{\mathsf{sh}}}
\newcommand{\tab}{\mathsf{tab}}
\renewcommand{\insert}{\mathsf{insert}}
\renewcommand{\cL}{\mathsf{SDTWords}}
\newcommand{\PSH}{P_{\mathsf{sh}}}
\newcommand{\QSH}{Q_{\mathsf{sh}}}
\newcommand{\QHM}{Q_{\mathsf{mix}}}
\renewcommand{\PHM}{P_{\mathsf{mix}}}
\newcommand{\word}{\textsf{word}}
\renewcommand{\index}{\textsf{index}}
\renewcommand{\cT}{\mathcal{T}}

\newcommand{\SPar}{\mathrm{SPar}}
\newcommand{\sqF}{{\tt F}^{(2)}}
\newcommand{\defect}{\mathrm{defect}}
\newcommand{\zero}{\mathbf{0}}
\newcommand{\init}{\mathrm{init}}
\newcommand{\weightindex}[1]{\weight_{#1}}

%% file: sqrt-qn-draft1.bbl
\begin{thebibliography}{99}


%
%
\bibitem{AssafOguz} S. Assaf and E. K. Oguz.
``Toward a Local Characterization of Crystals for the Quantum Queer Superalgebra''. In: \emph{Ann. Comb.} 24 (2020), pp. 3--46.
%
\bibitem{BKK} G. Benkart, S.-J. Kang, and M. Kashiwara. ``Crystal bases for the quantum superalgebra $U_q(\gl(m,n))$''. In: \emph{J. Amer. Math. Soc.} 13 (2000), no. 2, pp. 295--331.



\bibitem{BumpSchilling} D. Bump and A. Schilling, Crystal bases: representations and combinatorics, World Scientific, Singapore, 2017.
%
%
%
%
%
%
%
\bibitem{GHPS} M. Gillespie, G. Hawkes, W. Poh, and A. Schilling.
``Characterization of queer supercrystals''. In: \emph{J. Combin. Theory Ser. A} 173 (2020), 105235.
%
\bibitem{GJKK10} D. Grantcharov, J. H. Jung, S.-J. Kang, and M. Kim. ``Highest weight modules over quantum queer superalgebra $U_q(\mathfrak{q}(n))$''. In: \emph{Comm. Math. Phys.} 296.3 (2010), pp. 827--860.
%
\bibitem{GJKKK} D. Grantcharov, J. H. Jung, S.-J. Kang, M. Kashiwara, and M. Kim. ``Crystal bases for the quantum queer superalgebra and semistandard decomposition tableaux''. In: \emph{Trans. Amer. Math. Soc.} 366.1 (2014), pp. 457--489.
%
%
\bibitem{GJKKK15} D. Grantcharov, J. H. Jung, S.-J. Kang, M. Kashiwara, and M. Kim. ``Crystal bases for the quantum queer superalgebra''. In: \emph{J. Eur. Math. Soc.} 17.7 (2015), pp. 1593--1627.
%
\bibitem{HaimanMixed} M. D. Haiman. ``On Mixed Insertion, Symmetry, and Shifted Young Tableaux''. In: \emph{J. Combin. Theory Ser. A} 50 (1989), pp. 196--225.
%

\bibitem{HKPWZZ} Z. Hamaker, A. Keilthy, R. Patrias, L. Webster, Y. Zhang, and S. Zhou. ``Shifted Hecke insertion
and the $K$-theory of OG$(n, 2n + 1)$''. In: \emph{J. Combin. Theory Ser. A} 151 (2017), 207--240.

%
%
%
%
\bibitem{HPS} G. Hawkes, K. Paramonov, and A. Schilling.
``Crystal Analysis of type C Stanley Symmetric Functions''. In: \emph{Electron. J. Combin.} 24.3 (2017), P3.51.
%
%
%
\bibitem{Hiroshima2018} T. Hiroshima.
``$\mathfrak{q}$-crystal structure on primed tableaux and on signed unimodal factorizations of reduced words of type B''. In: \emph{Publ. RIMS Kyoto Univ.} {55} (2019), pp. 369--399.
%
%
%
\bibitem{IK} T. Ikeda and H. Naruse. ``$K$-theoretic analogues of factorial Schur $P$- and $Q$-functions''. In: \emph{Adv. Math.} 243 (2013), pp. 22--66.
%
%
%
\bibitem{Kas91} M. Kashiwara. ``On crystal bases of the $Q$-analogue of universal enveloping algebras''. In: \emph{Duke Math. J.} 63.2 (1991), pp. 465--516.

\bibitem{Kas93} M. Kashiwara. ``The crystal base and Littelmann's refined Demazure character formula''. In: \emph{Duke Math. J.} 71.3 (1993), 839--858.
%
%
%
%
%
%
\bibitem{Mins} E. Marberg. ``A symplectic refinement of shifted Hecke insertion''. In: \emph{J. Combin. Theory Ser. A} 173 (2020), 105216.
\bibitem{Mbumps} E. Marberg. ``Bumping operators and insertion algorithms for queer supercrystals''. In: \emph{Sel. Math. New Ser.} 28 (2022), Article 36.
%
%
%

\bibitem{MS0} E. Marberg and T. Scrimshaw. ``Crystals for shifted key polynomials''. In: \emph{Algebras and Representation Theory}, 28 (2025), pp. 921--979.

\bibitem{MS} E. Marberg and T. Scrimshaw. ``Square root crystals and the square root of $B(\infty)$''. Preprint (2026), {\tt arXiv:2608.11009}.

\bibitem{MT0} E. Marberg and K. H. Tong. ``Highest weight crystals for Schur $Q$-functions''. In: \emph{Combinatorial Theory},
3 (2023), no. 2, \#6.

\bibitem{MT1} E. Marberg and K. H. Tong. ``Primed decomposition tableaux and extended queer crystals''. In: \emph{Algebras and Representation Theory},
28 (2025), pp. 445--482.

\bibitem{MT} E. Marberg and K. H. Tong. ``Crystals for set-valued decomposition tableaux''. In: \emph{Algebraic Combinatorics},
Volume 8 (2025), no. 4, pp. 857--896.

\bibitem{MTY} E. Marberg, K. H. Tong, and T. Yu. ``Grothendieck positivity for normal square root crystals''. 
In: \emph{Advances in Mathematics} {501} (2026), 111118.


%

\bibitem{Nakashima99} T. Nakashima. ``Polyhedral realizations of crystal bases for integrable highest weight
modules''. In: \emph{J. Algebra} 219 (1999), no. 2, pp. 571--597.

%
\bibitem{PP} R. Patrias and P. Pylyavskyy. ``Dual filtered graphs''. In: \emph{Algebraic Combinatorics} 1 (2018), pp. 441--500.
%


%
%

\bibitem{SalScr} B. Salisbury and T. Scrimshaw. ``Candidate for the crystal $B(-\infty)$ for the queer Lie superalgebra''. In: \emph{Kyoto J. Math.} 62 (2022), no. 2, pp. 377--401.

\bibitem{Serrano} L. Serrano. ``The shifted plactic monoid''. In: \emph{Math. Z.} 266 (2010), no. 2, pp. 363--392.
%
%
%
%


\bibitem{Yu} T. Yu. ``Set-valued tableaux rule for Lascoux polynomials''. In: \emph{Combinatorial Theory} 3 (2023), no. 1., \#13.
\end{thebibliography}
